\documentclass[reqno,10pt]{amsart}

\usepackage{amsmath,mathrsfs}
\usepackage{amssymb}
\usepackage{graphicx}
\usepackage{float}
\usepackage{xcolor}
\usepackage[colorlinks,
linkcolor=red,
urlcolor=red,
anchorcolor=blue,
citecolor=green
]{hyperref}
\usepackage{colonequals}
\usepackage{upgreek}

\usepackage{enumerate}
\usepackage[normalem]{ulem}

\newtheorem{defi}{Definition}[section]
\newtheorem{thm}{Theorem}[section]
\newtheorem{lem}{Lemma}[section]
\newtheorem{rmk}{Remark}[section]

\newtheorem{prop}{Proposition}[section]
\numberwithin{equation}{section}

\newcommand{\R}{\mathbb R}

\newcommand{\Sph}{\mathbb S}
\newcommand{\pa}{\partial}
\newcommand{\na}{\nabla}
\newcommand{\lr}[1]{\langle #1\rangle}
\newcommand{\mM}{\mathscr M_{\mathrm{tp}}}
\newcommand{\dd}{\,\mathrm d}
\newcommand{\eps}{\varepsilon}
\newcommand{\Rr}{R_r}
\newcommand{\Sr}{S_r}

\begin{document}
\raggedbottom

\title[Stability of time-periodic Maxwell--Boltzmann distributions]{Nonlinear stability of time-periodic Maxwell--Boltzmann distributions for the Boltzmann equation}

\author{Ling-Bing He}
\address[Ling-Bing He]{Department of Mathematical Sciences, Tsinghua University, Beijing, 100084, P.R. China.}
\email{hlb@tsinghua.edu.cn}

\author{Jie Ji}
\address[Jie Ji]{School of Mathematics, Nanjing University of Aeronautics and Astronautics, Nanjing, 211106, P.R. China.}
\email{jij\_24@nuaa.edu.cn}


\begin{abstract}
This paper continues the program initiated for the Landau equation with harmonic potential and, to our knowledge, gives the first nonlinear stability proof for the time-periodic Maxwell--Boltzmann distributions of the cutoff Boltzmann equation with harmonic confinement. For angular-cutoff potentials with $-3<\gamma\leq1$, nonnegative initial data sufficiently close to a prescribed periodic distribution and sharing its thirteen conserved quantities yield a global mild solution. Uniqueness holds among characteristic mild solutions bounded on each finite time interval in the prescribed time-dependent Gaussian-weighted $L^\infty$ norm. The solution converges algebraically to the periodic distribution with a loss of Gaussian weight. The proof combines linear decay estimates, based on the collision frequency averaged along harmonic trajectories, with a nonlinear Duhamel estimate.
\end{abstract}

\maketitle

\begingroup
\color{red}
\hypersetup{linkcolor=red,linktoc=all}
\setcounter{tocdepth}{1}
\tableofcontents
\endgroup
\vspace{-4pt}

\section{Introduction}

In his 1876 paper ``\"Uber die Aufstellung und Integration der Gleichungen, welche die Molekularbewegung in Gasen bestimmen'' \cite{Boltzmann1876}, Boltzmann studied the approach to equilibrium for gases under external forces. The $H$-theorem identifies local Maxwellians as states with vanishing entropy production, but their evolution also depends on transport. In particular, as Boltzmann observed, the harmonic potential $|X|^2/2$ admits time-periodic Maxwellian solutions with persistent macroscopic motion. This raises the question of whether nearby solutions converge to these periodic states and at what rate.

We study this problem for the Boltzmann equation with harmonic confinement
\begin{equation}\label{eq:physicalproblem}
\pa_tF+V\cdot\na_XF-X\cdot\na_VF=Q(F,F),
\qquad F|_{t=0}=F_0\geq0,
\end{equation}
on $\R^3_X\times\R^3_V$, where $F=F(t,X,V)$ is the particle distribution function. We call the original position and velocity coordinates $(X,V)$ the \emph{physical variables}, to distinguish them from the normalized variables $(x,v)$ introduced in Section~\ref{sec:periodic}. We specify the collision operator and assumptions below.

\noindent$\bullet$ The collision operator acts only on the velocity variable and is given by
\begin{equation}\label{eq:collision}
Q(F_1,F_2)(V)=\int_{\R^3\times\Sph^2}
|V-V_*|^\gamma b_0(\widehat{V-V_*}\cdot\vartheta)
\{F_1(V_*')F_2(V')-F_1(V_*)F_2(V)\}\dd\vartheta\dd V_*,
\end{equation}
where $\vartheta\in\Sph^2$ and the post-collisional velocities are
\[
V'=\frac{V+V_*}{2}+\frac{|V-V_*|}{2}\vartheta,
\qquad
V_*'=\frac{V+V_*}{2}-\frac{|V-V_*|}{2}\vartheta.
\]

\noindent$\bullet$ We assume that the collision kernel has the angular-cutoff form $B(u,\vartheta)=|u|^\gamma b_0(\widehat u\cdot\vartheta)$, where $\widehat u=u/|u|$ for $u\neq0$, with
\begin{equation}\label{eq:kernelassumptions}
-3<\gamma\leq1,\qquad
0<b_*\leq b_0(s)\leq b^*<\infty\quad\text{for a.e. }s\in[-1,1].
\end{equation}
The case $\gamma=1$ with $b_0$ a positive constant corresponds to the hard-sphere model.

\subsection{Entropy-invariant solutions}\label{subsec:entropyinvariant}

For a positive solution $F$ of \eqref{eq:physicalproblem}, the entropy and entropy dissipation are
\[
\mathcal H(F(t)):=\int_{\R^6}F(t,X,V)\log F(t,X,V)\,\dd X\dd V
\]
and
\[
\begin{aligned}
\mathcal D(F(t))
&:=-\int_{\R^6}Q(F,F)\log F\,\dd X\dd V\\
&=\frac14\int_{\R^3_X}\int_{\R^3_V\times\R^3_{V_*}\times\Sph^2}
B(V-V_*,\vartheta)(F'F_*'-FF_*)
\log\frac{F'F_*'}{FF_*}\,
\dd\vartheta\dd V_*\dd V\dd X\geq0,
\end{aligned}
\]
where $F_*=F(t,X,V_*)$, $F'=F(t,X,V')$, and $F_*'=F(t,X,V_*')$. For regular solutions with finite mass, second moments, and entropy, and sufficient decay to justify integration by parts, the entropy identity reads
\[
\mathcal H(F(t))+\int_0^t\mathcal D(F(s))\,\dd s=\mathcal H(F(0)).
\]
Since the integrand in $\mathcal D$ is nonnegative, $\mathcal H(F(t))$ is nonincreasing. Consequently, for a solution of \eqref{eq:physicalproblem} in this class,
\[
\mathcal H(F(t))=\mathcal H(F(0))\ \text{for all }t
\quad\Longleftrightarrow\quad
\mathcal D(F(t))=0\ \text{for a.e. }t
\quad\Longleftrightarrow\quad
Q(F,F)=0\ \text{a.e.}
\]
 This equivalence, proved in Subsection~\ref{subsec:classificationcomparison}, motivates the following definition.

\begin{defi}[Entropy-invariant solutions]\label{def:entropyinvariant}
A positive function $M=M(t,X,V)$ is an entropy-invariant solution of \eqref{eq:physicalproblem} if
\[
\int_{\R^6}(1+|X|^2+|V|^2)M(t,X,V)\,\dd X\dd V<\infty
\qquad(t\ge0),
\]
and it satisfies
\[
\partial_tM+V\cdot\nabla_XM-X\cdot\nabla_VM=0=Q(M,M).
\]
\end{defi}

\begin{rmk}
The integrability condition ensures that the thirteen moments below are finite. For regular positive solutions with finite entropy, Definition~\ref{def:entropyinvariant} is equivalent to constancy of the entropy, by the preceding identities. The transport equation may equivalently be read along harmonic characteristics.
\end{rmk}

\begin{rmk} Harmonic confinement permits nonstationary collision equilibria: the free flow is $2\pi$-periodic, and the Gaussian functions in \eqref{eq:periodicM} satisfy both equations, with a centre and covariance that are $2\pi$-periodic; see Proposition~\ref{thm:classification}. Consequently, the asymptotic state need not be stationary. For instance, taking $(\mathfrak a,\mathfrak b,\mathfrak c,R_M)=(1,0,1,0)$ and $(X_0,V_0)\ne0$ in \eqref{eq:periodicM} gives a Gaussian whose centre moves periodically in phase space.
\end{rmk}

%\begin{rmk}  For the harmonic potential, these solutions are exactly the time-periodic Maxwell--Boltzmann distributions \eqref{eq:periodicM} (Proposition~\ref{thm:classification}).  We show that if $F_0\ge0$ is sufficiently close to $M(0)$ in $X_A[M(0)]$ and has the same thirteen conserved quantities, then the solution exists globally and converges to $M$ algebraically in $X_a[M(t)]$, at a rate $(1+t)^{-q}$ with $q>1/2$.
%\end{rmk}

\subsection{Harmonic characteristics, conserved quantities, and classification}

The \emph{physical transport} refers to the harmonic transport operator $V\cdot\na_X-X\cdot\na_V$ in the original coordinates. Its characteristic flow is
\begin{equation}\label{eq:flow}
\Phi_s^0(X,V):=(X\cos s+V\sin s,-X\sin s+V\cos s),
\qquad (X_{-t},V_{-t}):=\Phi_{-t}^0(X,V).
\end{equation}
Thus $(X_{-t},V_{-t})$ is the initial point of the physical trajectory passing through $(X,V)$ at time $t$. Let
\begin{equation}\label{eq:Pspace}
\boldsymbol p(X,V):=\bigl(1,X,V,|X|^2,X\cdot V,|V|^2,
(X_iV_j-X_jV_i)_{i<j}\bigr)^{\mathsf T}=(p_1,\cdots,p_{13})^{\mathsf T},
\quad \mathscr P:=\operatorname{span}\{p_1,\ldots,p_{13}\}.
\end{equation}
The harmonic geometry leads to the same thirteen conservation laws, classification of entropy-invariant solutions, and bijective moment map as in the Landau case \cite{CHJLandau}. We state these results below and give their proofs in Section~\ref{sec:structuralproofs}.

\begin{lem}[Thirteen conservation laws]\label{lem:thirteenconservation}
Let $F\geq0$ be a regular solution of \eqref{eq:physicalproblem}, where \emph{regular} means sufficiently smooth and decaying to justify the computations below. Then its conserved-moment map satisfies, with $\Phi^0$ the flow in \eqref{eq:flow},
\begin{equation}\label{eq:physicalconservedmap}
\Psi_t(F):=\int_{\R^6}F(t,X,V)\boldsymbol p(\Phi_{-t}^0(X,V))\dd X\dd V
=\Psi_0(F_0).
\end{equation}
It contains $1+3+3+1+1+1+3=13$ scalar quantities: mass, the two vectors determining the centre-of-mass motion, three scalar second moments, and angular momentum. The same identities hold for the characteristic mild solutions constructed below, by the argument of Theorem~\ref{thm:localwellposedness}.
\end{lem}

The entropy-invariant solutions are classified as follows.

\begin{prop}[Classification of entropy-invariant solutions]\label{thm:classification}
Assume \eqref{eq:kernelassumptions}. The admissible parameters $(\mathfrak a,\mathfrak b,\mathfrak c,R_M)\in \R^+\times\R\times\R^+\times\R^{3\times3}$ satisfy
\begin{equation}\label{eq:tpMBdomain}
\begin{gathered}
\mathfrak a\mathfrak c-\mathfrak b^2>0,\qquad
R_M^{\mathsf T}=-R_M,\qquad
\mathrm{tr}(|R_M|)<2\sqrt{\mathfrak a\mathfrak c-\mathfrak b^2},
\end{gathered}
\end{equation}
where $|R_M|:=\sqrt{R_M^{\mathsf T}R_M}$. A function $M$ is an entropy-invariant solution of \eqref{eq:physicalproblem} if and only if it can be written as
\begin{equation}\label{eq:periodicM}
\begin{aligned}
M(t,X,V)=\frac{m\sqrt{\det((\mathfrak a\mathfrak c-\mathfrak b^2) I+{R_M}^2)}}{(2\pi)^3}
\exp\bigg\{&-\frac12\big[\mathfrak a|X_{-t}-X_0|^2
+2\mathfrak b(X_{-t}-X_0)\cdot(V_{-t}-V_0)\\
&+\mathfrak c|V_{-t}-V_0|^2
+2(X_{-t}-X_0)^{\mathsf T}{R_M}(V_{-t}-V_0)\big]\bigg\},
\end{aligned}
\end{equation}
where $(X_{-t},V_{-t})=(X\cos t-V\sin t,X\sin t+V\cos t)$, $(m,X_0,V_0)\in \R^+\times\R^3\times\R^3 $. Every such distribution has mass $m$ and is $2\pi$-periodic. We call these entropy-invariant solutions Maxwell--Boltzmann distributions and denote their family by $\mM$.
\end{prop}
\begin{rmk}
The family in \eqref{eq:periodicM} has $1+6+3+3=13$ degrees of freedom: $m$ fixes the mass, $(X_0,V_0)$ determines the centre motion, and $(\mathfrak a,\mathfrak b,\mathfrak c)$ and $R_M$ describe pulsation and rotation, respectively. In particular, taking $(m,X_0,V_0,\mathfrak a,\mathfrak b,\mathfrak c,R_M)=(1,0,0,1,0,1,0)$ recovers the normalized Maxwellian $\mathcal M$ in \eqref{eq:Maxwellians}. The restriction on $R_M$ in \eqref{eq:tpMBdomain} is equivalently $r(M)<1$, where the normalized rotation parameter is defined by
\begin{equation}\label{eq:rotationparameter}
r=r(M):=\frac{\mathrm{tr}(|R_M|)}{2\sqrt{\mathfrak a\mathfrak c-\mathfrak b^2}}\in[0,1).
\end{equation}
\end{rmk}

We next establish a one-to-one correspondence between the thirteen parameters of a periodic Maxwell--Boltzmann distribution and the admissible values of its thirteen conserved quantities.

\begin{prop}\label{prop:momentmap} Let $\Psi_t$ be the conserved-moment map defined in \eqref{eq:physicalconservedmap}. Define the set of admissible moment vectors by
\[
\mathscr I:=\left\{\Psi_0(F_0):F_0\geq0,\quad
0<\int_{\R^6}F_0(1+|X|^2+|V|^2)\dd X\dd V<\infty\right\}.
\]
 The map
\[
\mM\longrightarrow\mathscr I,\qquad
M\longmapsto\Psi_0(M(0))
\]
is a bijection. Denote its inverse by $\mathscr F:\mathscr I\to\mM$. Then
\[
\Psi_t(\mathscr F(\boldsymbol q))=\boldsymbol q
\quad(t\geq0,\ \boldsymbol q\in\mathscr I),
\qquad
\mathscr F(\Psi_0(M(0)))=M\quad(M\in\mM).
\]
In particular, the thirteen conserved quantities of $F_0$ determine exactly one member $\mathscr F(\Psi_0(F_0))$ of $\mM$.
\end{prop}

Together, Lemma~\ref{lem:thirteenconservation} and Propositions~\ref{thm:classification} and~\ref{prop:momentmap} show that each admissible set of thirteen conserved quantities determines a unique entropy-invariant distribution $M\in\mM$. The natural question is then whether solutions starting close to $M$ and sharing these conserved quantities converge to it. Cao, He, and Ji \cite{CHJLandau} answered this question for the Landau equation with harmonic potential. Here we treat the cutoff Boltzmann equation and establish, to our knowledge, the first nonlinear asymptotic stability result for its time-periodic Maxwell--Boltzmann distributions, for the velocity-exponent range $-3<\gamma\leq1$.

\subsection{Notation}\label{subsec:notation}

We collect the elementary notation and function spaces used throughout the paper.

$(i)$ We write $\R^+:=(0,\infty)$ for the set of positive real numbers. For a scalar or vector $y$, set $\lr y:=(1+|y|^2)^{1/2}$, where $|\cdot|$ is the Euclidean norm. We write \begin{equation}\label{Ez} z:=(x,v)\in\R^6,\quad \dd z:=\dd x\dd v, \quad  \mathcal{E}(z):=|x|^2+|v|^2.\end{equation} The symbol $\mathbf 1_A$ denotes the indicator of a measurable set $A$. Throughout the paper we fix the collision kernel $B$ satisfying \eqref{eq:kernelassumptions}. The constants $c,C>0$ may change from line to line and may depend on $\gamma,b_*,b^*$. We suppress this dependence in subscripts and indicate other parameters when needed. For nonnegative quantities, $A\lesssim B$ means $A\leq CB$, and $A\sim B$ means $cB\leq A\leq CB$. The constants are independent of the variables over which the stated estimate is uniform.

$(ii)$ We use the Lebesgue spaces $L^p_{x,v}=L^p(\R^6,\dd x\dd v)$ and $L^p_v=L^p(\R^3,\dd v)$. Unless another domain is indicated, $\|f\|_{L^2}$ and $\|f\|_{L^\infty}$ denote norms over the full phase space. Norms taken only in velocity are written as $\|f\|_{L^2_v}$ and $\|f\|_{L^\infty_v}$, with any other variables held fixed. We write
\[
\langle f,g\rangle_{L^2_{x,v}}=\int_{\R^6}f\overline g\,\dd x\dd v,
\qquad
\langle f,g\rangle_{L^2_v}=\int_{\R^3}f\overline g\,\dd v,
\]
and omit the subscript when the underlying space is clear. Orthogonality and orthogonal complements are always taken in the indicated $L^2$ space.

$(iii)$ We write $\R^{3\times3}$ for the space of real $3\times3$ matrices. The symbols $I$ and $B^{\mathsf T}$ denote the identity matrix and the transpose of a real matrix $B$. For a bounded linear operator $B$ on a normed space $Y$, we write
\[
\|B\|_{\rm op}:=\sup_{u\in Y\setminus\{0\}}\frac{\|Bu\|_Y}{\|u\|_Y}.
\]
The underlying space will be specified whenever necessary. We also write $u\wedge v:=uv^{\mathsf T}-vu^{\mathsf T}$. 

$(iv)$ \textit{Gaussian-weighted phase-space norms.}
For $0<a<1$, we use the energy in \eqref{Ez} to define the Gaussian weight and weighted supremum spaces by
\begin{equation}\label{eq:Xa}
\begin{gathered}
w_a(z):=e^{a\mathcal E(z)/2},\qquad \|f\|_{X_a}:=\|w_af\|_{L^\infty_z},\\
X_a:=\{f\text{ measurable}:\|f\|_{X_a}<\infty\},\qquad
X_{a,r}^0:=\{f\in X_a:\text{\eqref{eq:zeromoments} holds}\}.
\end{gathered}
\end{equation}
The moment-polynomial space $\mathscr P_r$ and the corresponding zero-moment condition are specified in \eqref{eq:twistedmoments}--\eqref{eq:zeromoments} below.

For nonlinear stability we use the time-dependent Gaussian weight
\begin{equation}\label{eq:movingweight}
a(\tau):=a+d(1+\tau)^{-\varsigma},\qquad
w_{a(\tau)}(z)=e^{a(\tau)\mathcal E(z)/2},\qquad d,\varsigma>0.
\end{equation}
The use of a decreasing exponential weight follows Duan, Yang, and Zhao \cite{DYZ2013} and Liu and Yang \cite{LY}. Here we adapt it to the conserved harmonic energy $\mathcal E$.
The constants $d,\varsigma$ will be chosen in \eqref{eq:movingparameters}. Here $\tau$ denotes normalized time; in physical variables, the corresponding index is $a(\tau(t))$.

For $M\in\mM$, define
\begin{equation}\label{eq:physicalweightdefinition}
\|\phi\|_{X_a[M(t)]}
:=(2\pi)^{-3}\|M(t)\|_{L^\infty}^{a-1}\|M(t)^{-a}\phi\|_{L^\infty}.
\end{equation}
This is the physical Gaussian-weighted norm associated with the time-periodic Maxwell--Boltzmann distribution $M$. Section~\ref{sec:periodic} identifies it with $X_a$ after normalization.

\subsection{Reduction from physical variables to normalized coordinates}\label{subsec:reduction}

We write $z=(x,v)$ for the normalized coordinates introduced in Section~\ref{sec:periodic} and $(X,V)$ for the physical variables. The normalized time, initially denoted by $\tau$, is subsequently relabelled $t$, while equations for $F$ and $M$ always use physical time. This normalization sends a general $M\in\mM$ to the fixed Gaussian
\begin{equation}\label{eq:Maxwellians}
\begin{gathered}
\mathcal M(x,v):=(2\pi)^{-3}e^{-(|x|^2+|v|^2)/2}
=\rho(x)\mu(v),\\
\rho(x):=(2\pi)^{-3/2}e^{-|x|^2/2},\qquad
\mu(v):=(2\pi)^{-3/2}e^{-|v|^2/2}.
\end{gathered}
\end{equation}
\noindent$\bullet$ \textbf{Normalized flow.}
The transport depends on the reference distribution through its rotation parameter $r=r(M)$ (see \eqref{eq:rotationparameter}). For fixed $r\in[0,1)$, introduce the matrices
\begin{equation}\label{eq:RSmatrices}
\Rr:=\begin{pmatrix}0&r&0\\-r&0&0\\0&0&0\end{pmatrix},\qquad
\Sr:=\begin{pmatrix}\sqrt{1-r^2}&0&0\\0&\sqrt{1-r^2}&0\\0&0&1\end{pmatrix}.
\end{equation}
These matrices determine the normalized transport operator
\begin{equation}\label{eq:Trdefinition}
T_r:=-(\Sr v+\Rr x)\cdot\na_x+(\Sr x+\Rr v)\cdot\na_v.
\end{equation}
With this sign convention, characteristics follow the flow generated by $-T_r$,
\begin{equation}\label{eq:rflow}
\Phi_s^r(x,v):=\bigl(x\cos s+(\Rr x+\Sr v)\sin s,
v\cos s-(\Sr x+\Rr v)\sin s\bigr).
\end{equation}
For $r=0$, this reduces to the harmonic flow \eqref{eq:flow}. In general, the identities
\[
R_r^{\mathsf T}=-R_r,\qquad S_r^{\mathsf T}=S_r,\qquad
S_rR_r=R_rS_r,\qquad S_r^2-R_r^2=I
\]
follow directly from \eqref{eq:RSmatrices}. Differentiating \eqref{eq:rflow} therefore gives $\dot x_s=R_rx_s+S_rv_s$ and $\dot v_s=-S_rx_s-R_rv_s$, as required, and hence
\[
\frac{\dd}{\dd s}(|x_s|^2+|v_s|^2)
=2x_s\cdot R_rx_s-2v_s\cdot R_rv_s
+2x_s\cdot S_rv_s-2v_s\cdot S_rx_s=0.
\]
Thus $\Phi_s^r$ is orthogonal with Jacobian one and preserves $\mathcal E$, $\mathcal M$, the weights $w_a$ in \eqref{eq:Xa}, and Lebesgue measure. It is also $2\pi$-periodic by \eqref{eq:rflow}. We write $\mathcal U_r$ for the associated transport group. Following \cite[Definition~1.5]{CHJLandau}, we also introduce $\Theta_r$ to express the conservation laws after the coordinate change:
\begin{equation}\label{eq:transportgroup}
\mathcal U_r(s)\phi:=\phi\circ\Phi_{-s}^r,
\qquad (\partial_s-T_r)\mathcal U_r(s)\phi=0,
\qquad
\Theta_r(x,v):=\bigl(\Sr^{-1}x,v+\Rr\Sr^{-1}x\bigr).
\end{equation}
%These laws take the form \eqref{eq:normalizedconservedquantities} in our setting.

\noindent$\bullet$ \textbf{The thirteen moments and the zero-moment condition.}
Under this change of coordinates, the moment polynomials in $\mathscr P$ from \eqref{eq:Pspace} give rise to the spaces
\begin{equation}\label{eq:twistedmoments}
\mathscr P_r:=\{p\circ\Theta_r:p\in\mathscr P\},
\qquad
\mathscr N_r:=\sqrt{\mathcal M}\,\mathscr P_r.
\end{equation}
At fixed $x$, every polynomial in $\mathscr P_r$ is a velocity collision invariant. Indeed, the second component of $\Theta_r$ is $v+R_rS_r^{-1}x$, and the only quadratic velocity expression among the transformed generators is
\[
|v+R_rS_r^{-1}x|^2
=|v|^2+2(R_rS_r^{-1}x)\cdot v+|R_rS_r^{-1}x|^2.
\]
The expression $(S_r^{-1}x)\cdot(v+R_rS_r^{-1}x)$ and the components of $(S_r^{-1}x)\wedge(v+R_rS_r^{-1}x)$ are at most linear in $v$, and the remaining generators are constant or linear in $v$. Thus every member of $\mathscr P_r$, with $x$ fixed, belongs to $\operatorname{span}\{1,v_1,v_2,v_3,|v|^2\}$, so the collision moment identities apply to the transformed space.

Matching the thirteen conserved quantities of $\mathcal M+f_0$ with those of $\mathcal M$, we obtain the zero-moment condition
\begin{equation}\label{eq:zeromoments}
\int_{\R^6}f_0p\dd x\dd v=0\qquad(p\in\mathscr P_r).
\end{equation}

\subsection{The equation \texorpdfstring{\eqref{eq:physicalproblem}}{(1.1)} in normalized coordinates}\label{subsec:linearizedequations}

Under the coordinate and time changes of Section~\ref{sec:periodic}, writing $G=\mathcal M+f$ and denoting normalized time by $t$, we obtain
\[
\pa_t f=T_rf+\kappa(t)\{\rho Lf+Q(f,f)\},
\qquad 0<\kappa_-\leq\kappa(t)\leq\kappa_+<\infty.
\]
Here $\kappa=\kappa_M$ is the coefficient in \eqref{eq:normalizedtime}, and $L$ is the velocity collision operator defined below. We now record the associated linear equations, the damped evolution family, and the symmetrized form used in the proof.

\noindent$\bullet$ \textbf{Linearized collision operator.}
The factorization $\mathcal M=\rho\mu$ separates the spatial dependence from the velocity collision operator. Linearizing around $\mathcal M$, we obtain $\rho L$, with $Lf:=Q(\mu,f)+Q(f,\mu)=-\nu(v)f+Kf$ and
\begin{equation}\label{eq:linearizedcollisionintro}
\begin{aligned}
&\nu(v):=\int_{\R^3\times\Sph^2}B(v-v_*,\vartheta)\mu(v_*)\dd\vartheta\dd v_*
\sim\lr v^\gamma,\\
&Kf(v):=\int_{\R^3\times\Sph^2}B(v-v_*,\vartheta)\{\mu(v_*')f(v')+\mu(v')f(v_*')-\mu(v)f(v_*)\}
\dd\vartheta\dd v_*.
\end{aligned}
\end{equation}
 The resulting loss frequency is $\lambda=\rho\nu$ and its average along a harmonic trajectory will be used in the decay estimates. We write
\begin{equation}\label{eq:generatorclock}
\lambda(x,v):=\rho(x)\nu(v),\qquad
\mathfrak{w}_r(z):=\frac1{2\pi}\int_0^{2\pi}\lambda(\Phi_s^rz)\dd s.
\end{equation}
 We use the uniform bound on this average,
\begin{equation}\label{eq:averagedfrequencybound}
\Lambda:=\sup_{z\in\R^6}\mathfrak w_r(z)<\infty,
\qquad
\sup_z\int_0^{2\pi}\lambda(\Phi_s^rz)\dd s=2\pi\Lambda.
\end{equation}
Lemma~\ref{lem:spatialtail} proves its finiteness for $-3<\gamma\leq1$.

\noindent$\bullet$ \textbf{Linearized equation.}
For the linear analysis, we allow any measurable coefficient $\kappa$ satisfying the bounds above. Discarding the quadratic term in the perturbation equation gives the linear equation
\begin{equation}\label{eq:coefficientlinear}
\pa_t f=T_rf+\kappa(t)\rho Lf.
\end{equation}
We denote by $\mathcal S_{r,\kappa}(t,s)$ its evolution family, so that $f(t)=\mathcal S_{r,\kappa}(t,s)f(s)$ for $t\geq s$.

\noindent$\bullet$ \textbf{Damped linear equation.}
Retaining only the loss term gives the damped linear equation
\[
\pa_t f=T_rf-\kappa(t)\lambda f.
\]
Its evolution family is denoted by $\mathcal S^0_{r,\kappa}(t,s)$. For $t\geq s\geq0$, it is given by
\begin{equation}\label{eq:backwarddamping}
D_\kappa(t,s;z):=\exp\Bigl\{-\int_s^t\kappa(\ell)\lambda(\Phi_{\ell-t}^rz)\dd\ell\Bigr\}
\end{equation}
and
\begin{equation}\label{eq:dampedtransport}
\mathcal S^0_{r,\kappa}(t,s)\phi(z)=D_\kappa(t,s;z)\phi(\Phi_{s-t}^rz).
\end{equation}

\noindent$\bullet$ \textbf{Symmetrized perturbation and its Gaussian-weighted form.}
For a fixed Gaussian index $a$, set
\begin{equation}\label{eq:proofvariables}
g:=\mathcal M^{-1/2}f,\qquad h:=w_af,\qquad
\mathcal L_v:=-\mu^{-1/2}L(\sqrt\mu\,\cdot),\qquad
\mathcal A:=\rho \mathcal L_v.
\end{equation}
Here $g$ is the symmetrized perturbation and $h$ is the Gaussian-weighted perturbation. The integral part of the collision operator is conjugated accordingly:
\begin{equation}\label{eq:conjugatedoperatorsintro}
K_0u:=\mu^{-1/2}K(\sqrt\mu\,u),\qquad
K_au:=e^{a|v|^2/2}K(e^{-a|\cdot|^2/2}u).
\end{equation}
Since $T_r\mathcal M=0$ and $T_rw_a=0$, the linear equation \eqref{eq:coefficientlinear} becomes
\begin{equation}\label{eq:weightedlinearequationsintro}
\begin{aligned}
\pa_tg&=T_rg-\kappa(t)\mathcal A g
=T_rg-\kappa(t)\lambda g+\kappa(t)\rho K_0g,\\
\pa_th&=T_rh-\kappa(t)\lambda h+\kappa(t)\rho K_ah,
\end{aligned}
\end{equation}
with initial data $g_0:=\mathcal M^{-1/2}f_0$ and $h_0:=w_af_0$. For the full nonlinear perturbation equation, the right-hand sides of the $g$- and $h$-equations additionally contain
\[
\kappa(t)\mathcal M^{-1/2}Q(\sqrt{\mathcal M}\,g,\sqrt{\mathcal M}\,g)
\quad\text{and}\quad
\kappa(t)w_aQ(w_a^{-1}h,w_a^{-1}h),
\]
respectively.

\subsection{List of symbols} For ease of reference, we collect the principal notation introduced above.

\begin{itemize}
\item $\mathscr P,\Psi_t$: moment polynomials and conserved quantities, \eqref{eq:Pspace}--\eqref{eq:physicalconservedmap};
\item $M,r(M)$: periodic Gaussian and rotation parameter, \eqref{eq:periodicM}--\eqref{eq:rotationparameter};
\item $\mathscr I,\mathscr F$: admissible moment vectors and the inverse moment map, Proposition~\ref{prop:momentmap};
\item $\mathcal M=\rho\mu$: normalized Gaussian and its factors, \eqref{eq:Maxwellians};
\item $T_r,\Phi_s^r,\mathcal U_r$: transport operator, flow, and pullback, \eqref{eq:Trdefinition}--\eqref{eq:transportgroup};
\item $\mathscr P_r,\mathscr N_r$: normalized moment and neutral spaces, \eqref{eq:twistedmoments};
\item $w_a,X_a,X_{a,r}^0$: Gaussian weight, norm, and zero-moment space, \eqref{eq:Xa};
\item $a(t),w_{a(t)}$: decreasing Gaussian index and weight, \eqref{eq:movingweight};
\item $\lambda,\mathfrak{w}_r,\Lambda$: collision frequency, its orbit average, and the bound on that average, \eqref{eq:generatorclock}--\eqref{eq:averagedfrequencybound};
\item $g,h,\mathcal A$: symmetrized perturbation, Gaussian-weighted perturbation, and collision operator, \eqref{eq:proofvariables};
\item $\mathcal S_{r,\kappa}(t,s)$: linear evolution for \eqref{eq:coefficientlinear};
\item $\mathcal S^0_{r,\kappa}(t,s)$: damped transport evolution, \eqref{eq:dampedtransport};
\item $X_a[M(t)]$: physical weighted norm, \eqref{eq:physicalweightdefinition}.
\end{itemize}

\subsection{Main results} Before stating our results, we define characteristic mild solutions.

\begin{defi}[Characteristic mild solutions]\label{def:mild}
A measurable function $f$ is a characteristic mild solution of $\partial_t f=T_rf+H$ if
\begin{equation}\label{eq:characteristicmild}
f(t,z)=f(s,\Phi_{s-t}^rz)+\int_s^t H(\ell,\Phi_{\ell-t}^rz)\dd\ell
\end{equation}
for $0\leq s\leq t$ and almost every $z$.\end{defi}
\begin{rmk}
 The linear equation \eqref{eq:coefficientlinear} and the nonlinear perturbation equation correspond to $H=\kappa\rho Lf$ and $H=\kappa(\rho Lf+Q(f,f))$, respectively, while the full normalized distribution $G$ has source $H=\kappa Q(G,G)$. The characteristic formulation for \eqref{eq:physicalproblem} follows from \eqref{eq:characteristicmild} by replacing $z$ with $Z=(X,V)$, $f$ with $F$, and $\Phi^r$ with $\Phi^0$, and taking $H=Q(F,F)$. The damped form for the weighted linear equation, in which the loss term is absorbed into an exponential, is given in \eqref{eq:firstDuhamel}.
The equivalence of the formulations for $F$, $G$, and $f$ under the coordinate and time changes is proved in Proposition~\ref{prop:mildequivalence} in Appendix~\ref{app:mildequivalence}.
\end{rmk}

We first quantify decay for the linearized evolution.
\begin{thm}[Linear decay]\label{thm:linear}
Assume \eqref{eq:kernelassumptions}. Fix $r\in[0,1)$, $1/2<a<1$, and $0<\sigma<1$. Let $f_{\rm in}\in X_{a,r}^0$ and suppose $\mathfrak{w}_r^{-\sigma}f_{\rm in}\in X_a$, where $X_{a,r}^0$ and $X_a$ are the spaces in \eqref{eq:Xa} and $\mathfrak{w}_r$ is the orbit average in \eqref{eq:generatorclock}. Then, for all $t\geq s\geq0$,
\begin{equation}\label{eq:uniformHsigma}
\|\mathcal S_{r,\kappa}(t,s)f_{\rm in}\|_{X_a}
\leq C(1+t-s)^{-\sigma}\|\mathfrak{w}_r^{-\sigma}f_{\rm in}\|_{X_a},
\end{equation}
where $\mathcal S_{r,\kappa}$ is the evolution family of \eqref{eq:coefficientlinear} and $C=C(r,a,\sigma,\kappa_-,\kappa_+,\gamma,b_*,b^*)$. The constant is uniform when $a$ ranges over a compact subinterval of $(1/2,1)$.
\end{thm}

Uniformity in $s$ allows us to apply this estimate to the nonlinear source at each time. For nonlinear stability, we choose exponents satisfying
\begin{equation}\label{eq:nonlinearparameters}
\frac12<a<A<1,\qquad
\frac12<q<a,
\qquad q<\frac{2(A-a)}{1+r}.
\end{equation}
Here $A$ is the initial Gaussian index, $a$ is the limiting index of the time-dependent weight, and $q$ is the decay exponent. The additional parameters satisfy
\begin{equation}\label{eq:movingparameters}
0<d<A-a-\frac{1+r}{2}q,\qquad
0<\varsigma<2q-1.
\end{equation}
Since $r<1$, we may first choose $1/2<q<2/(3+r)$, then $q<a<1-(1+r)q/2$ and $a+(1+r)q/2<A<1$. Both upper bounds in \eqref{eq:movingparameters} are then positive, so $d$ and $\varsigma$ can be chosen sufficiently small.
Moreover, since $q>1/2$, these conditions imply $0<a-1/2<(1-r)/4$ and $0<1-A<(1-r)/4$. Thus, as the rotation parameter $r$ approaches $1$, the admissible indices $a$ and $A$ must approach $1/2$ and $1$, respectively.

\begin{thm}[Nonlinear asymptotic stability]\label{cor:periodic}
Let $M\in\mM$ have the form \eqref{eq:periodicM} and put $r=r(M)$ as defined in \eqref{eq:rotationparameter}. Assume \eqref{eq:kernelassumptions}, with $-3<\gamma\leq1$, and choose $a,A,q,d,\varsigma$ as in \eqref{eq:nonlinearparameters}--\eqref{eq:movingparameters} for this $r$. Suppose $F_0\geq0$ has the same thirteen conserved quantities as $M$ and
$\|F_0-M(0)\|_{X_A[M(0)]}\leq\eps$. 
For $\eps$ sufficiently small depending on $M,a,A,q,d,\varsigma$ and the kernel parameters $\gamma,b_*,b^*$, there is a unique global nonnegative characteristic mild solution of \eqref{eq:physicalproblem} satisfying
\begin{equation}\label{eq:periodicdecay}
\|F(t)-M(t)\|_{X_{a(\tau(t))}[M(t)]}
\leq C_M\eps(1+t)^{-q}.
\end{equation}
%Uniqueness holds in the class of nonnegative characteristic mild solutions (Definition~\ref{def:mild}) with $\operatorname*{ess\,sup}_{t\geq0}(1+t)^q\|F(t)-M(t)\|_{X_a[M(t)]}<\infty$.
Here $\tau(t)$ is the normalized time in \eqref{eq:normalizedtime}, $C_M$ may also depend on $a,A,q,d,\varsigma,\gamma,b_*,b^*$, and the physical weighted norms are defined in \eqref{eq:physicalweightdefinition}.
\end{thm}

\begin{rmk}\label{rmk:equivalentformulation}
	For each fixed $M\in\mM$, Theorem~\ref{cor:periodic} is equivalent to Theorem~\ref{thm:normalizedequivalent} after the affine change of phase variables \eqref{eq:lensmap}, the amplitude normalization \eqref{eq:normalizedG}, and the time reparametrization \eqref{eq:normalizedtime}. These transformations send $M$ to the fixed Gaussian $\mathcal M$ and identify the positivity and moment constraints as well as the weighted norms. Moreover, $1+\tau(t)\sim1+t$, so the decay exponent $q$ is unchanged. 
\end{rmk}

\begin{rmk}\label{rmk:LandauDecayComparison}
The Gaussian weight-loss condition
$q<\frac{2(A-a-d)}{1+r}=\frac{2(A-a(0))}{1+r}$, with target index $a(0)=a+d$,
has the same form as in the Landau equation with harmonic potential \cite{CHJLandau}. In that work, the decay exponent in the $M^{-1/2}$-weighted Sobolev norm is
\[
q_0=\frac{1-4\delta}{1+r}-\eta_0,
\qquad \delta,\eta_0>0,
\]
with initial Gaussian index $1-2\delta$ at order zero. Writing $A=1-2\delta$, its leading exponent is $2(A-1/2)/(1+r)$, which is the same weight-loss expression with target index $1/2$. In our setting, $d$ may be arbitrarily small, so the limiting weight-loss threshold is $2(A-a)/(1+r)$. \end{rmk}

\subsection{Related work and main difficulties}

We briefly review the related literature before discussing the main difficulties of the present problem.

Quantitative relaxation for the Boltzmann equation can be studied through entropy methods or perturbative arguments. While entropy methods establish convergence under suitable regularity, decay, and positivity assumptions \cite{DesvillettesVillani2005}, perturbative arguments build on linear decay estimates, as in Caflisch's classical work on soft potentials \cite{CaflischI,CaflischII}. In the presence of external forces, the linearized problem was studied by Tabata \cite{Tabata1993,Tabata1994}; more generally, the framework of Gualdani, Mischler, and Mouhot \cite{GMM} provides a means of transferring estimates between spaces. The interaction between transport and collisions is central to hypocoercivity \cite{Villani2009,DMS}, while the role of special macroscopic modes is studied in \cite{CDHMMS}.

The long-time behavior also depends on the transport geometry. Without confinement, for example, the small-mass theory of Bardos, Gamba, Golse, and Levermore \cite{BGGL2016} describes scattering to freely transported states near finite-mass global Maxwellians. For radial anharmonic potentials $\Phi(x)=|x|^p/p$, $p>2$, and $\Phi(x)=\langle x\rangle^p/p$, $1<p<2$, He, Ji, and Li \cite{HJL2026} transfer velocity weights to confinement weights and obtain algebraic decay in exponentially weighted $L^2$ after removing the five-dimensional stationary space. Harmonic confinement instead preserves thirteen neutral modes and produces periodic trajectories, leading naturally to the study of time-periodic asymptotic states.

Such periodic Maxwellians also appear in the confined BGK model studied by Bosi and C\'aceres \cite{BosiCaceres2009}. The present work builds more directly on the nonlinear stability analysis of Cao, He, and Ji \cite{CHJLandau} for the Landau equation with harmonic potential. Since the Landau and Boltzmann collision operators share the same velocity collision invariants and positive equilibria, both the classification by thirteen conserved quantities and the affine normalization carry over to our setting. In transferring this structure, only the collision covariance needs to be adjusted, as detailed in Appendix~\ref{sec:collisionestimates}.

\smallskip

The main difficulties are as follows.

\smallskip
\noindent\textup{(i)}\ \emph{Periodic neutral modes and a degenerate frequency.}
Compatibility between the velocity collision invariants and harmonic transport singles out the thirteen-dimensional space $\mathscr N_r$ (Lemma~\ref{lem:undampedmodes}). This space is invariant under $\mathcal U_r$ and annihilated by $\mathcal A$, so its modes, including the breathing mode, remain undamped under the full linearized evolution. The loss frequency also degenerates:
\[
Q(\mathcal M,f)+Q(f,\mathcal M)=\rho(x)Lf,
\qquad L=-\nu+K,\qquad \nu(v)\sim\langle v\rangle^\gamma,
\]
and $\lambda=\rho\nu$ tends to zero at spatial infinity for each fixed velocity. For soft potentials, it also vanishes at large velocities with $x$ fixed. The spatial degeneracy is also noted in \cite[Remark~C.4]{CDHMMS}. Neither the free flow nor the collision term alone provides uniform dissipation. Decay results from their interaction. The weight in the coercivity estimate is the orbit average $\mathfrak{w}_r$ defined in \eqref{eq:generatorclock}.

\smallskip
\noindent\textup{(ii)}\ \emph{Nonlinear weight imbalance in the $\psi$ regime.}
The Landau proof combines velocity diffusion and weighted Sobolev estimates with Gaussian Poincar\'e and Korn inequalities \cite[Section~4]{CHJLandau}. The key nonlinear step is that integration by parts and Gaussian commutator estimates keep the exponential velocity weight on the two factors controlled by dissipation, while the convolution factor requires only polynomial velocity moments \cite[Lemmas~3.3--3.4]{CHJLandau}. In the $\psi$ regime, where $0\leq\psi\leq1$ and $\psi(t,x)e^{|x|^2/4}\lesssim\langle t\rangle^{q_0}$, the coefficient multiplying the weighted dissipation is therefore controlled by
\[
\langle t\rangle^{q_0}
\sum_{|\alpha|+|\beta|\leq4}
\|\langle x\rangle^2e^{\mathcal E/4}
\partial_x^\alpha\partial_v^\beta f(t)\|_{L^2}
\lesssim\eps.
\]
Here $f$ is the Landau perturbation. By \cite[Section~5]{CHJLandau}, the sum of the $L^2$ norms with weight $\lr x^2e^{\mathcal E/4}$ is $O(\eps\lr t^{-q_0})$. This offsets $\lr t^{q_0}$ and allows us to absorb the nonlinear term into the dissipation.

For the cutoff Boltzmann gain term, however, energy conservation gives, at fixed $x$,
\[
e^{a|v|^2/2}f(v')f(v_*')
=e^{-a|v_*|^2/2}
\bigl(e^{a|v'|^2/2}f(v')\bigr)
\bigl(e^{a|v_*'|^2/2}f(v_*')\bigr).
\]
Both post-collisional factors now carry the Gaussian weight. Thus the energy estimate involves $\|f(t)\|_{X_a}$. Indeed, for $w_a=e^{a\mathcal E/2}$ and $1/2<a<1$, we obtain
\[
\begin{aligned}
\bigl|\langle\psi Q(f,f),w_a^2f\rangle_{L^2}\bigr|
&\lesssim\|\psi e^{(1-a)|x|^2/2}w_af\|_{L^\infty}
\|\sqrt\nu\,e^{-|x|^2/4}w_af\|_{L^2}^2\\
&\lesssim\langle t\rangle^{2q_0(1-a)}\|f(t)\|_{X_a}
\|\sqrt\nu\,e^{-|x|^2/4}w_af\|_{L^2}^2.
\end{aligned}
\]
The bound $\|f(t)\|_{X_a}\lesssim\eps$ alone leaves the growing coefficient $\eps\lr t^{2q_0(1-a)}$. Thus this estimate does not allow us to absorb the nonlinear term into the dissipation uniformly in time. We use linear decay and Duhamel's formula instead.

\smallskip
\noindent\textup{(iii)}\ \emph{Compactness in phase space.}
The linear decay needed for the Duhamel argument rests on weighted coercivity over one period. The operator $\nu^{-1/2}K_0\nu^{-1/2}$ is compact on $L^2_v$ \cite{LevermoreSun2010}. Since it acts at each fixed $x$, this compactness does not extend to $L^2_{x,v}$. Moreover, the orbit average $\mathfrak{w}_r$ has no uniform lower bound, and the five-dimensional collision null space together with the degeneracy at spatial infinity prevents a direct application of the geometric-control theorem of Dietert, H\'erau, Hutridurga, and Mouhot \cite{DHHM}. The difficulty is therefore to recover compactness after averaging along the harmonic flow. %The resulting $L^2$ dissipation controls the localized collision integral, while the decay and nonlinear estimates are carried out in Gaussian-weighted $L^\infty$. 

\smallskip
\noindent\textup{(iv)}\ \emph{The nonlinear velocity loss.}
In \eqref{atas}, the weight $\mathfrak w_r^{-\beta}$ contributes a factor $\lr v^{\beta(1-\gamma)}$, in addition to $\lr v^\gamma$ from \eqref{eq:sourceenvelope}. To use a fixed Gaussian weight, we would need their product to be bounded. Since $1/2<q<\beta<a<1$ in the time convolution, this requires
\[
\gamma+\beta(1-\gamma)\leq0,
\qquad\text{hence}\qquad
\gamma\leq-\frac{\beta}{1-\beta}<-1.
\]
For $s<t$, the difference $a(s)-a(t)>0$ between the Gaussian exponents in \eqref{eq:movingweight} compensates for this growth. Since $\gamma+\beta(1-\gamma)\leq1$ for $-3<\gamma\leq1$ and $\beta<1$, we have
\[
e^{-[a(s)-a(t)]|v|^2/2}\langle v\rangle^{\gamma+\beta(1-\gamma)}
\leq C\{1+[a(s)-a(t)]^{-1/2}\}.
\]
The resulting time singularity is integrable near $s=t$. We must also control its contribution to the convolution for large $t$.

\subsection{Strategy of the proof}\label{subsec:strategy}

Our strategy is to establish decay estimates for the linearized equation and then use Duhamel's formula to close the nonlinear stability argument. The main analytical contributions are the coercivity estimate over one harmonic period and the linear decay estimates in Sections~\ref{sec:observation} and~\ref{sec:linearproof}, together with the use of $a(s)-a(t)>0$ to control the nonlinear term for $-3<\gamma\leq1$.

%The main task is to pass from the energy dissipation of $g=\mathcal M^{-1/2}f$ to decay in the weighted supremum norm of $h=w_af$ (see \eqref{eq:proofvariables}). Once this is achieved, Duhamel's formula provides the estimate needed to close the nonlinear argument.

\noindent $\bullet$ \emph{Normalization and moment constraints.}
We first use the coordinate and time changes of Section~\ref{sec:periodic} to turn a general entropy-invariant solution $M$ into the stationary Gaussian $\mathcal M$. Writing the transformed solution as $G=\mathcal M+f$, we obtain
\[
\partial_t f=T_rf+\kappa(t)\{\rho Lf+Q(f,f)\},
\qquad 0<\kappa_-\leq\kappa(t)\leq\kappa_+.
\]
The advantage of this reduction is that $L$ is the standard Boltzmann collision operator linearized around $\mu$. We can therefore use its dissipation structure and weighted coercivity. The thirteen moment constraints remove the undamped harmonic modes and take the simple form $g_0\perp\mathscr N_r$. Since the weighted norms are preserved and the two time scales are comparable, Proposition~\ref{prop:normalization} then allows us to transfer the resulting estimates back to the original equation.

\noindent $\bullet$ \emph{Rigidity and coercivity over one period.}
In the homogeneous problem, rigidity identifies the five-dimensional null space of the linearized collision operator, while coercivity controls the component outside it. Our first main contribution is an analogous estimate in $L^2_{x,v}$ for the dissipation of the symmetrized operator $\mathcal A$, accumulated along the transport flow. At a fixed time, the coefficients of the collision invariants may depend arbitrarily on $x$, so the null space of the collision operator alone is infinite-dimensional. Averaging the dissipation along the harmonic flow imposes the additional transport constraints: over one full period, zero dissipation forces the initial datum into $\mathscr N_r$ (Lemma~\ref{lem:undampedmodes}).

Setting $u=\sqrt{2\pi\mathfrak w_r}\,g_0$, we write the dissipation over one period as $\langle(I-\mathcal C_r)u,u\rangle$, with $\mathcal C_r$ defined in \eqref{eq:averagedcollisiondefinition}. By truncating the kernel and averaging along the flow, we prove that $\mathcal C_r$ is compact and self-adjoint. Together with rigidity and the thirteen moment constraints, this yields the weighted coercivity estimate of Proposition~\ref{prop:freeobservation}
\[
\int_0^{2\pi}\|\mathcal A^{1/2}\mathcal U_r(s)g_0\|_{L^2}^2\dd s
\geq c\|\sqrt{\mathfrak{w}_r}\,g_0\|_{L^2}^2,
\qquad g_0\perp\mathscr N_r.
\]
The weight $\mathfrak{w}_r$ is the average collision frequency along a trajectory and can be arbitrarily small. Finally, by comparing the free and full evolutions, we bound the weighted energy and its time integral over each period by the energy dissipated during that period (Lemma~\ref{lem:fullobservation}).

\noindent $\bullet$ \emph{Decay in the Gaussian-weighted supremum norm.}
The second contribution is to derive algebraic decay for $h=w_af$ from this averaged coercivity, even though $\mathfrak{w}_r$ has no uniform lower bound. After absorbing the loss term into the damped transport, we write Duhamel's formula as
\[
h(t)=\mathcal S^0_{r,\kappa}(t,0)h_0
+\int_0^t\mathcal S^0_{r,\kappa}(t,s)\kappa(s)\rho K_ah(s)\dd s.
\]
Lemma~\ref{lem:firstduhamelterm} gives the desired decay of the first term by bounding the accumulated damping from below in terms of $\mathfrak w_r$. It remains to estimate the time integral. Truncating in velocity and space as in \eqref{eq:compactdecomposition}, we split $\rho K_a$ into a small remainder and $\mathcal K_\eta$, whose kernel is bounded and compactly supported. For the term involving $\mathcal K_\eta$, a second application of Duhamel's formula allows us to change variables along characteristics and turn the velocity integral into a local phase-space integral. Consequently, the time integral is bounded by an initial-data term, an arbitrarily small multiple of the time-weighted $L^\infty$ norm of $h$, and a localized $L^2$ energy integral of $g$ (Lemma~\ref{lem:timeintegralterm}).

The averaged coercivity estimate now controls this local energy through the energy dissipated over successive periods. Together with the Gaussian relation between $g$ and $h$, it bounds the local $L^2$ integral by the initial energy and another small remainder (Lemma~\ref{lem:localenergyclosure}). Choosing the two remainders sufficiently small, we absorb them into the left-hand side and obtain, for $1/2<a<1$ and $0<\sigma<1$,
\[
\|h(t)\|_{L^\infty}
\leq C(1+t)^{-\sigma}\|\mathfrak{w}_r^{-\sigma}h_0\|_{L^\infty}.
\]
%Under the moment constraints above, this is the linear decay estimate of Theorem~\ref{thm:linear}; the same argument applies uniformly from any initial time.

\noindent $\bullet$ \emph{The nonlinear Duhamel estimate.}
With the linear estimate established, we write
\[
f(t)=\mathcal S_{r,\kappa}(t,0)f_0+
\int_0^t\mathcal S_{r,\kappa}(t,s)\kappa(s)Q(f(s),f(s))\dd s.
\]
The stronger initial weight $w_A$ absorbs $\mathfrak w_r^{-q}$ in the first term. For the second, we use the difference $a(s)-a(t)$ between the Gaussian exponents, following \cite{DYZ2013,LY}. With $q<\beta<a$, the linear estimate in $X_{a(t)}$ gives
\[
\|\mathcal S_{r,\kappa}(t,s)Q(f(s),f(s))\|_{X_{a(t)}}
\leq C(1+t-s)^{-\beta}
\{1+[a(s)-a(t)]^{-1/2}\}\|f(s)\|_{X_{a(s)}}^2.
\]
With $0<\varsigma<2q-1$, the resulting time convolution is bounded by $C(1+t)^{-q}$. We can therefore close a quadratic estimate for
$\sup_{0\leq t\leq T}(1+t)^q\|f(t)\|_{X_{a(t)}}$, uniformly in $T$. A continuity argument and the local existence and continuation theorem in Section~\ref{sec:wellposedness} then extend the solution globally with decay.

\subsection{Organization of the paper}\label{subsec:organization}

We begin with the thirteen conservation laws and the classification and moment parametrization of entropy-invariant solutions in Section~\ref{sec:structuralproofs}. After normalizing a general periodic distribution and estimating the orbit-averaged collision frequency in Section~\ref{sec:periodic}, we establish rigidity and coercivity in Section~\ref{sec:observation}, leading to linear decay in Section~\ref{sec:linearproof}.

The decreasing-weight Duhamel argument in Section~\ref{sec:nonlinearproof} constructs the global perturbative solution; Section~\ref{sec:wellposedness} establishes local existence, uniqueness, nonnegativity, and continuation in this setting. Finally, the collision estimates and covariance formulas are collected in Appendix~\ref{sec:collisionestimates}, while the equivalence of the mild formulations under normalization is verified in Appendix~\ref{app:mildequivalence}.

\section{Conservation laws and classification}\label{sec:structuralproofs}

To prove Lemma~\ref{lem:thirteenconservation} and Propositions~\ref{thm:classification} and~\ref{prop:momentmap}, we follow the Landau arguments in \cite{CHJLandau}, explaining only the changes required by the Boltzmann collision operator. %The harmonic transport, the Gaussian classification after collision equilibrium has been identified, and the algebra of the moment map are the same.

\subsection{The thirteen conservation laws}\label{subsec:conservationcomparison}

\begin{proof}[Proof of Lemma~\ref{lem:thirteenconservation}]
Following \cite[Section~1]{CHJLandau}, we test against $\psi(t,X,V)=p(\Phi_{-t}^0(X,V))$ for $p\in\mathscr P$ from \eqref{eq:Pspace}, with the flow defined in \eqref{eq:flow}. By construction,
\begin{equation}\label{eq:transporttestfunctions}
(\pa_t+V\cdot\na_X-X\cdot\na_V)\psi=0,
\qquad
\psi(t,X,\cdot)\in\operatorname{span}\{1,V_1,V_2,V_3,|V|^2\}.
\end{equation}
To handle the collision term, we replace the Landau integration by parts with the Boltzmann weak identity
\begin{equation}\label{eq:structuralcollisioncancellation}
\begin{aligned}
\int_{\R^3}Q(F,F)\psi\,\dd V=\frac12\int_{\R^3\times\R^3\times\Sph^2}
B(V-V_*,\vartheta)FF_*
(\psi'+\psi_*'-\psi-\psi_*)\,
\dd\vartheta\dd V_*\dd V=0.
\end{aligned}
\end{equation}
The last equality uses elastic conservation of momentum and kinetic energy. Combining \eqref{eq:transporttestfunctions} and \eqref{eq:structuralcollisioncancellation} proves the thirteen conservation laws.
\end{proof}

\subsection{Classification of the Maxwell--Boltzmann distributions}\label{subsec:classificationcomparison}

\begin{proof}[Proof of Proposition~\ref{thm:classification}]
Following \cite[Theorem~1.1 and Section~2]{CHJLandau}, we need only adjust the characterization of zero entropy production. For regular solutions with finite entropy, the Boltzmann entropy identity reads
\begin{equation*}
\begin{aligned}
&-\frac{\dd}{\dd t}\int_{\R^6}M\log M\,\dd X\dd V\\
&\quad=\frac14\int_{\R^3_X}\int_{\R^3_V\times\R^3_{V_*}\times\Sph^2}
B(V-V_*,\vartheta)(M'M_*'-MM_*)
\log\frac{M'M_*'}{MM_*}\,
\dd\vartheta\dd V_*\dd V\dd X\geq0.
\end{aligned}
\end{equation*}
The equivalence stated in the introduction follows directly from this identity. Indeed, for $a,b>0$,
\[
(a-b)\log\frac ab\geq0,
\qquad
(a-b)\log\frac ab=0\quad\Longleftrightarrow\quad a=b.
\]
Since $B>0$ almost everywhere under \eqref{eq:kernelassumptions}, we obtain, for almost every $t$,
\[
\begin{aligned}
\mathcal D(M(t))=0
&\quad\Longleftrightarrow\quad M'M_*'=MM_*\quad\text{a.e. in }(X,V,V_*,\vartheta)\\
&\quad\Longrightarrow\quad
Q(M,M)=\int_{\R^3\times\Sph^2}B(V-V_*,\vartheta)
(M'M_*'-MM_*)\,\dd\vartheta\dd V_*=0.
\end{aligned}
\]
Conversely,
\[
Q(M,M)=0\quad\Longrightarrow\quad
\mathcal D(M(t))=-\int_{\R^6}Q(M,M)\log M\,\dd X\dd V=0.
\]
Together with the integrated entropy identity, this proves
\[
\mathcal H(M(t))=\mathcal H(M(0))\ \text{for all }t
\quad\Longleftrightarrow\quad
\mathcal D(M(t))=0\ \text{for a.e. }t
\quad\Longleftrightarrow\quad Q(M,M)=0\ \text{a.e.}
\]
For the measurable solutions in Definition~\ref{def:entropyinvariant}, the characterization of positive collision equilibria gives the same local Maxwellian form directly from $Q(M,M)=0$. In either case, the remaining equation is harmonic transport:
\[
(\pa_t+V\cdot\na_X-X\cdot\na_V)M=0,
\qquad M(t,X,V)=M(0,\Phi_{-t}^0(X,V)).
\]
Finally, the identity $M'M_*'=MM_*$ and the collision-invariant characterization imply
\[
\log M(t,X,\cdot)\in\operatorname{span}\{1,V_1,V_2,V_3,|V|^2\},
\qquad Q(M,M)=0.
\]
Consequently $(\pa_t+V\cdot\na_X-X\cdot\na_V)\log M=0$. From this point the harmonic-transport calculation in \cite[Section~2]{CHJLandau} applies unchanged: we obtain $\log M(0)\in\mathscr P$, with $\mathscr P$ defined in \eqref{eq:Pspace}, and then \eqref{eq:periodicM} by Gaussian integrability and normalization. The converse follows in exactly the same way, since a local Maxwellian also satisfies $Q(M,M)=0$ for Boltzmann.
\end{proof}

\subsection{The moment map}\label{subsec:momentmapcomparison}

Finally, we turn to Proposition~\ref{prop:momentmap}.

\begin{proof}[Proof of Proposition~\ref{prop:momentmap}]
Since the Gaussian family and moment map are unchanged, we may apply \cite[Theorem~1.2]{CHJLandau} directly: its proof does not involve the collision operator and yields Proposition~\ref{prop:momentmap}.
\end{proof}

\section{Normalization and orbit-averaged estimates}\label{sec:periodic}

Following \cite[Section~1.5.1]{CHJLandau}, we first send a general time-periodic distribution $M\in\mM$ to the fixed Gaussian $\mathcal M$ in \eqref{eq:Maxwellians}. The transformed equation has a modified transport operator and a time-dependent collision coefficient. We then express the thirteen conservation laws in the new variables to obtain the zero-moment conditions for the normalized perturbation. %This reduction establishes the equivalence between Theorem~\ref{cor:periodic} and its normalized formulation in Theorem~\ref{thm:normalizedequivalent}.

\subsection{The affine normalization}\label{subsec:affinenormalization}

Fix a time-periodic Maxwell--Boltzmann distribution $M\in\mM$, with parameters $m,X_0,V_0,\mathfrak a,\mathfrak b,\mathfrak c,R_M$ as in \eqref{eq:periodicM} and rotation parameter $r(M)$ from \eqref{eq:rotationparameter}. To reduce this background to $\mathcal M$, we remove its centre motion and normalize its covariance. The time dependence of the required affine transformation is described by
\begin{equation}\label{eq:normalizationcoefficients}
\begin{aligned}
A(t)&:=\mathfrak a\cos^2t+2\mathfrak b\sin t\cos t+\mathfrak c\sin^2t,\\
B(t)&:=(\mathfrak c-\mathfrak a)\sin t\cos t
+\mathfrak b(\cos^2t-\sin^2t),\\
C(t)&:=\mathfrak a\sin^2t-2\mathfrak b\sin t\cos t+\mathfrak c\cos^2t.
\end{aligned}
\end{equation}
The coefficients in \eqref{eq:normalizationcoefficients} satisfy the identities from \cite[Section~1.5.1]{CHJLandau}:
\begin{equation}\label{eq:normalizationcoefficientidentities}
C'(t)=-2B(t),\qquad
B'(t)=C(t)-A(t),\qquad
A(t)C(t)-B(t)^2=\mathfrak a\mathfrak c-\mathfrak b^2.
\end{equation}
The positivity conditions in \eqref{eq:tpMBdomain} ensure that the change of scale remains nonsingular. Indeed, the eigenvalues of
$\left(\begin{smallmatrix}\mathfrak a&\mathfrak b\\\mathfrak b&\mathfrak c\end{smallmatrix}\right)$ give the bounds
\[
C_{\pm}:=\frac{\mathfrak a+\mathfrak c}{2}
\pm\sqrt{\left(\frac{\mathfrak a-\mathfrak c}{2}\right)^2+\mathfrak b^2},
\qquad 0<C_{-}\leq C(t)\leq C_{+}.
\]
To account for rotation as well, we put
\[
\begin{aligned}
{S_M}&:=\bigl((\mathfrak a\mathfrak c-\mathfrak b^2)I+{R_M}^2\bigr)^{1/2},\\
O_M^{\mathsf T}{R_M}O_M&=\sqrt{\mathfrak a\mathfrak c-\mathfrak b^2}\,\Rr,\\
O_M^{\mathsf T}{S_M}O_M&=\sqrt{\mathfrak a\mathfrak c-\mathfrak b^2}\,\Sr,
\end{aligned}
\]
where $O_M$ is orthogonal and $\Rr,\Sr$ are defined in \eqref{eq:RSmatrices}. Combining this rotation with the centre motion and dilation, we relate the physical variables $(X,V)$ to the normalized variables $(x,v)$ by
\begin{equation}\label{eq:lensmap}
\begin{aligned}
X&=X_0\cos t+V_0\sin t+\sqrt{C(t)}\,{S_M}^{-1}O_Mx,\\
V&=-X_0\sin t+V_0\cos t+\frac{O_Mv+({R_M}-B(t)I){S_M}^{-1}O_Mx}
{\sqrt{C(t)}}.
\end{aligned}
\end{equation}
The Jacobian of this map is $(\det{S_M})^{-1}$. From the explicit formula for $M$, we have
$(2\pi)^3\|M(t)\|_{L^\infty}=m\det S_M=m(\mathfrak a\mathfrak c-\mathfrak b^2)^{3/2}\det\Sr$. We therefore normalize the density by setting
\begin{equation}\label{eq:normalizedG}
G(t,x,v):=\frac{1}{m\det S_M}F(t,X,V).
\end{equation}
With this choice, the background becomes the fixed Gaussian $\mathcal M$, since $\frac{1}{m\det S_M}M(t,X,V)=\mathcal M(x,v)$.

Having fixed the new coordinates, we next derive the equation for $G$. Using \eqref{eq:normalizationcoefficientidentities}, the transport calculation is unchanged from \cite[Section~1.5.1]{CHJLandau}, and the free characteristics satisfy
\begin{equation}\label{eq:generalcharacteristics}
\dot x=\frac{\sqrt{\mathfrak a\mathfrak c-\mathfrak b^2}}{C(t)}(\Sr v+\Rr x),\qquad
\dot v=-\frac{\sqrt{\mathfrak a\mathfrak c-\mathfrak b^2}}{C(t)}(\Sr x+\Rr v).
\end{equation}
Only the collision scaling needs to be adjusted. At fixed physical $X$, the velocity transformation consists of a translation, the dilation $C(t)^{-1/2}$, and the orthogonal map $O_M$. By Lemma~\ref{lem:collisioncovariance}, we obtain
\[
Q(F,F)(t,X,V)
=(m\det S_M)^2C(t)^{-(\gamma+3)/2}Q(G,G)(t,x,v).
\]
Combining this identity with the transformed characteristics and dividing by the amplitude $m\det S_M$, we arrive at
\begin{equation}\label{eq:normalizedequation}
\pa_tG+\frac{\sqrt{\mathfrak a\mathfrak c-\mathfrak b^2}}{C(t)}
\bigl[(\Sr v+\Rr x)\cdot\na_x
-(\Sr x+\Rr v)\cdot\na_v\bigr]G
=m\det S_M\,C(t)^{-(\gamma+3)/2}Q(G,G).
\end{equation}
To remove the time dependence from the transport coefficient, we now introduce
\begin{equation}\label{eq:normalizedtime}
\begin{aligned}
\tau(t)&:=\int_0^t\frac{\sqrt{\mathfrak a\mathfrak c-\mathfrak b^2}}{C(s)}\dd s,\\
\kappa_M(\tau)&:=m(\mathfrak a\mathfrak c-\mathfrak b^2)(\det\Sr)\,C(t(\tau))^{-(\gamma+1)/2}.
\end{aligned}
\end{equation}
Thanks to the bounds on $C(t)$, the new time is comparable to physical time:
\[
\frac{\sqrt{\mathfrak a\mathfrak c-\mathfrak b^2}}{C_{+}}t\leq\tau(t)\leq\frac{\sqrt{\mathfrak a\mathfrak c-\mathfrak b^2}}{C_{-}}t.
\]
Moreover, the positivity of $m,\mathfrak a\mathfrak c-\mathfrak b^2,\det\Sr$ gives uniform positive lower and upper bounds for $\kappa_M$. In particular, $1+\tau(t)\sim1+t$, so algebraic decay rates are preserved. Dividing \eqref{eq:normalizedequation} by $\dd\tau/\dd t=\sqrt{\mathfrak a\mathfrak c-\mathfrak b^2}/C(t)$, we obtain
\begin{equation}\label{eq:generalnormalized}
\pa_\tau G=T_rG+\kappa_M(\tau)Q(G,G),\qquad
0<\kappa_-\leq\kappa_M(\tau)\leq\kappa_+<\infty.
\end{equation}

The following proposition describes how the conserved quantities and weighted norms transform. Here $t$ denotes physical time, $\tau$ denotes normalized time, and $t(\tau)$ is the inverse time change.

\begin{prop}[Normalized equation and conserved quantities]\label{prop:normalization}
Fix $M\in\mM$ as in \eqref{eq:periodicM}, put $r=r(M)$ as in \eqref{eq:rotationparameter}, and let $F\geq0$ solve \eqref{eq:physicalproblem}. Use the coordinate map \eqref{eq:lensmap}, the amplitude normalization in \eqref{eq:normalizedG}, and the time change \eqref{eq:normalizedtime}. After this time change, we use the same letter $G$ for
\[
\begin{gathered}
G(\tau,x,v):=\frac{1}{m\det S_M}F\bigl(t(\tau),X(t(\tau),x),V(t(\tau),x,v)\bigr),\\
f(\tau,x,v):=G(\tau,x,v)-\mathcal M(x,v),
\end{gathered}
\]
where $\mathcal M=\rho\mu$ is the normalized Maxwellian in \eqref{eq:Maxwellians}. The following statements hold.

\smallskip
\noindent\textup{(i)}
The background $M$ becomes $\mathcal M$, and the full distribution and its perturbation satisfy
\[
\begin{aligned}
\pa_\tau G
&=T_rG+\kappa_M(\tau)Q(G,G),\\
\pa_\tau f&=T_rf+\kappa_M(\tau)\{\rho Lf+Q(f,f)\}.
\end{aligned}
\]
Here $L$, $T_r$, and $\kappa_M$ are defined in \eqref{eq:linearizedcollisionintro}, \eqref{eq:Trdefinition}, and \eqref{eq:normalizedtime}, respectively.

\smallskip
\noindent\textup{(ii)}
The matching condition $\Psi_0(F_0)=\Psi_0(M)$ is equivalent to
\[
\int_{\R^6}f(0,x,v)p(x,v)\dd x\dd v=0
\qquad(p\in\mathscr P_r),
\]
where $\mathscr P_r$ is defined in \eqref{eq:twistedmoments}. Under this condition, the normalized solution satisfies the following moment identities, in the same form as \cite[equation~(1.52)]{CHJLandau}:
\begin{equation}\label{eq:normalizedconservedquantities}
\frac{\dd}{\dd\tau}\int_{\R^6}G(\tau,x,v)p(x,v)\dd x\dd v=0
\qquad(p\in\mathscr P_r).
\end{equation}
 Equivalently,
\[
\int_{\R^6}f(\tau,x,v)p(x,v)\dd x\dd v=0
\qquad(p\in\mathscr P_r,\ \tau\geq0).
\]

\smallskip
\noindent\textup{(iii)}
For $0<a<1$, the norms defined in \eqref{eq:physicalweightdefinition} and \eqref{eq:Xa} satisfy
\[
\|F(t)-M(t)\|_{X_a[M(t)]}=\|f(\tau(t))\|_{X_a}.
\]
\end{prop}

\begin{proof}
Assertion (i) follows from the preceding derivation.

To prove (ii), we use the correspondence of the moment constraints and their preservation from \cite[Section~1.5.1 and Proposition~6.2]{CHJLandau}. The only additional step is the time change \eqref{eq:normalizedtime}, which preserves the initial matching condition and constancy of the moments because $\tau(0)=0$ and $\dd\tau/\dd t>0$. Hence
\begin{equation}\label{eq:momentmatchinggeneral}
\Psi_0(F_0)=\Psi_0(M)
\quad\Longleftrightarrow\quad
\int_{\R^6}(G(0)-\mathcal M)p\dd x\dd v=0
\quad(p\in\mathscr P_r).
\end{equation}
Under \eqref{eq:momentmatchinggeneral}, the zero moments persist for all $\tau\geq0$. Since $G=\mathcal M+f$ and $\mathcal M$ is stationary, this also proves \eqref{eq:normalizedconservedquantities} and hence (ii).

For (iii), we compare the weights in the two coordinate systems. The normalized background satisfies
\[
M\bigl(t,X(t,x),V(t,x,v)\bigr)
=m(\det S_M)(2\pi)^{-3}e^{-\mathcal E(x,v)/2},
\qquad
\|M(t)\|_{L^\infty}=m(\det S_M)(2\pi)^{-3}.
\]
Substituting these expressions into the weight in \eqref{eq:physicalweightdefinition}, we find
\[
(2\pi)^{-3}\|M(t)\|_{L^\infty}^{a-1}
M\bigl(t,X(t,x),V(t,x,v)\bigr)^{-a}
=\frac{1}{m\det S_M}e^{a\mathcal E(x,v)/2}.
\]
Since the affine map \eqref{eq:lensmap} is invertible with nonzero constant Jacobian, we may take the essential supremum in either coordinate system. Thus, for any $\phi$,
\begin{equation}\label{eq:periodicnorm}
\|\phi\|_{X_a[M(t)]}
=\left\|e^{a\mathcal E(x,v)/2}
\frac{1}{m\det S_M}\phi\bigl(X(t,x),V(t,x,v)\bigr)\right\|_{L^\infty}.
\end{equation}
By the definitions of $G$ and $f$, we also have
\[
\frac{(F(t)-M(t))\bigl(X(t,x),V(t,x,v)\bigr)}{m\det S_M}
=f(\tau(t),x,v).
\]
Taking $\phi=F(t)-M(t)$ in \eqref{eq:periodicnorm}, we therefore conclude from \eqref{eq:Xa} that
\[
\|F(t)-M(t)\|_{X_a[M(t)]}
=\|e^{a\mathcal E/2}f(\tau(t))\|_{L^\infty}
=\|f(\tau(t))\|_{X_a},
\]
which proves (iii).
\end{proof}

We can now formulate stability entirely in the normalized variables. For each fixed $M$, the moment correspondence and norm identity in Proposition~\ref{prop:normalization}, together with $1+\tau(t)\sim1+t$, reduce Theorem~\ref{cor:periodic} to the following statement around $\mathcal M$. 

\begin{thm}[Normalized form of Theorem~\ref{cor:periodic}]\label{thm:normalizedequivalent}
Let $M$ and the parameters $r,a,A,q,d,\varsigma$ be as in Theorem~\ref{cor:periodic}, with $\kappa_M$ defined by \eqref{eq:normalizedtime}. There exist $\eps_0>0$ and $C_M>0$, depending on $M,a,A,q,d,\varsigma,\gamma,b_*,b^*$, such that for every $f_0$ satisfying
\[
\mathcal M+f_0\geq0,\qquad
f_0\in X_{A,r}^0,\qquad
\eps:=\|f_0\|_{X_A}\leq\eps_0,
\]
the normalized Cauchy problem
\[
\begin{cases}
\pa_\tau f=T_rf+\kappa_M(\tau)\{\rho Lf+Q(f,f)\},&\tau>0,\\
f(0,x,v)=f_0(x,v)
\end{cases}
\]
has a unique global characteristic mild solution satisfying
\[
\begin{gathered}
G(\tau,x,v):=\mathcal M(x,v)+f(\tau,x,v)\geq0,\\
\int_{\R^6}f(\tau,x,v)p(x,v)\dd x\dd v=0
\qquad(p\in\mathscr P_r,\ \tau\geq0),\\
\mbox{and}\quad\sup_{\tau\geq0}(1+\tau)^q\|f(\tau)\|_{X_{a(\tau)}}\leq C_M\eps.
\end{gathered}
\]
Here $X_{A,r}^0$ and $X_{a(\tau)}$ are given by \eqref{eq:Xa} with $a(\tau)$ from \eqref{eq:movingweight}, and $\mathscr P_r$ is defined in \eqref{eq:twistedmoments}.
\end{thm}

We end this section with orbit-averaged estimates that will be used in the coercivity argument and the collision-kernel decomposition. In particular, we bound the averaged collision frequency from below and show that, at bounded velocity, the spatial tail is uniformly small relative to it.

\subsection{The orbit-averaged collision frequency}

\begin{lem}\label{lem:spatialtail}
Assume \eqref{eq:kernelassumptions} and fix $0\leq r<1$. Let $\lambda=\rho\nu$ and $\mathfrak{w}_r$ be as in \eqref{eq:generatorclock}, and write $(x_s,v_s)=\Phi_s^r(x,v)$ for the flow in \eqref{eq:rflow}. With $\mathcal E(z)=|x|^2+|v|^2$, we have $0<\mathfrak{w}_r\leq\Lambda<\infty$ and $\mathfrak{w}_r\circ\Phi_s^r=\mathfrak{w}_r$. Moreover,
\begin{equation}\label{eq:omegalower}
\begin{aligned}
\mathfrak{w}_r(x,v)&\geq c e^{-\min\limits_{\ell\in[0,2\pi]}|x_\ell|^2/2}(1+\mathcal E)^{-(1-\gamma)/2}\\
&\geq c e^{-(1+r)\mathcal E/4}(1+\mathcal E)^{-(1-\gamma)/2}.
\end{aligned}
\end{equation}
For every fixed velocity cutoff $N>0$, the following spatial-tail estimate holds as $R\to\infty$:
\begin{equation}\label{eq:spatialtail}
\sup_z\frac{(2\pi)^{-1}\int_0^{2\pi}
\rho(x_s)\mathbf1_{\{|x_s|>R,\,|v_s|\leq N\}}\dd s}{\mathfrak{w}_r(z)}
\leq C_{r,N}\sup_{\mathcal E>R^2}e^{-(1-r^2)\mathcal E/4}(1+\mathcal E)^{(1-\gamma)/2}\longrightarrow0.
\end{equation}
\end{lem}

\begin{proof}
We first prove the uniform upper bound \eqref{eq:averagedfrequencybound}. Along the flow \eqref{eq:rflow}, we have
\[
\dot x_s=R_rx_s+S_rv_s,
\qquad
|v_s|=|S_r^{-1}(\dot x_s-R_rx_s)|
\leq\frac{|\dot x_s|+r|x_s|}{\sqrt{1-r^2}}.
\]
Thus, since $\gamma\leq1$, the frequency comparison \eqref{eq:frequencycomparison} implies
\[
\begin{aligned}
\lambda(x_s,v_s)
&\leq C e^{-|x_s|^2/2}\langle v_s\rangle^\gamma
\leq C e^{-|x_s|^2/2}(1+|v_s|)\\
&\leq C_r e^{-|x_s|^2/2}(1+|x_s|+|\dot x_s|).
\end{aligned}
\]
It remains to integrate the last expression over one period. For each component, write
\[
x_{s,i}=x_i\cos s+(R_rx+S_rv)_i\sin s
=A_i\cos(s-\theta_i),
\qquad
A_i:=\sqrt{x_i^2+(R_rx+S_rv)_i^2}.
\]
By periodicity, we may shift the phase and then split the integral into two monotone half-periods. With $u=A_i\cos s$, we obtain
\[
\begin{aligned}
\int_0^{2\pi}e^{-|x_{s,i}|^2/2}|\dot x_{s,i}|\dd s
&=2\int_0^\pi e^{-A_i^2\cos^2s/2}A_i\sin s\dd s\\
&=2\int_{-A_i}^{A_i}e^{-u^2/2}\dd u
\leq2\sqrt{2\pi}.
\end{aligned}
\]
The identity also holds when $A_i=0$, since both sides vanish. Consequently, using $|\dot x_s|\leq\sum_{i=1}^3|\dot x_{s,i}|$ and $|x_s|^2\geq|x_{s,i}|^2$, we have
\[
\int_0^{2\pi}e^{-|x_s|^2/2}|\dot x_s|\dd s
\leq\sum_{i=1}^3\int_0^{2\pi}e^{-|x_{s,i}|^2/2}|\dot x_{s,i}|\dd s
\leq6\sqrt{2\pi}.
\]
For the remaining terms, $e^{-|x_s|^2/2}\leq1$ and $|x_s|e^{-|x_s|^2/2}\leq e^{-1/2}$ give
\[
\int_0^{2\pi}e^{-|x_s|^2/2}(1+|x_s|)\dd s
\leq2\pi(1+e^{-1/2}).
\]
Combining these bounds, we conclude that
\[
\mathfrak w_r(z)
=\frac1{2\pi}\int_0^{2\pi}\lambda(x_s,v_s)\dd s
\leq\frac{C_r}{2\pi}\bigl\{2\pi(1+e^{-1/2})+6\sqrt{2\pi}\bigr\}
\leq C_r,
\]
uniformly in $z\in\R^6$. Hence $\Lambda<\infty$. Since $\lambda>0$, we also have $\mathfrak w_r>0$; periodicity implies $\mathfrak w_r\circ\Phi_s^r=\mathfrak w_r$.

For the lower bound, we examine the smallest spatial radius along $(x_s,v_s)=\Phi_s^r z$, where $z=(x,v)$. Expanding the flow, we obtain
\begin{equation}\label{xs}
\begin{aligned}
	|x\cos s+(\Rr x+\Sr v)\sin s|^2
	&=\frac{|x|^2+|\Rr x+\Sr v|^2}{2}\\
	&\quad+\frac{|x|^2-|\Rr x+\Sr v|^2}{2}\cos(2s)\\
	&\quad+\bigl(x\cdot(\Rr x+\Sr v)\bigr)\sin(2s).
\end{aligned}
\end{equation}
Writing the right-hand side of \eqref{xs} as $\xi_0+\xi_1\cos(2s)+\xi_2\sin(2s)$ and using $\xi_1\cos(2s)+\xi_2\sin(2s)\geq-\sqrt{\xi_1^2+\xi_2^2}$, we obtain
\begin{equation}\label{eq:minimumradius}
	\begin{aligned}
		\min_{\ell\in[0,2\pi]}|x_\ell|^2
		&=\min_s|x\cos s+(\Rr x+\Sr v)\sin s|^2\\
		&=\frac{|x|^2+|\Rr x+\Sr v|^2}{2}\\
		&\quad-\frac12\sqrt{
			\bigl(|x|^2-|\Rr x+\Sr v|^2\bigr)^2
			+4\bigl(x\cdot(\Rr x+\Sr v)\bigr)^2}.
	\end{aligned}
\end{equation}
In particular,
\begin{equation}\label{eq:rotatingminimum}
	\min_{\ell\in[0,2\pi]}|x_\ell|^2\leq|x|^2,\qquad
	\min_{\ell\in[0,2\pi]}|x_\ell|^2\leq\tfrac12(|x|^2+|\Rr x+\Sr v|^2)\leq\tfrac{1+r}{2}\mathcal E.
\end{equation}
Here the first inequality follows by taking $s=0$. In the second chain, the first inequality follows from \eqref{eq:minimumradius}, while the last follows directly from \eqref{eq:RSmatrices}:
\[
\begin{aligned}
(1+r)\mathcal E-|x|^2-|\Rr x+\Sr v|^2
&=r\Bigl[\bigl(\sqrt{1-r}\,x_1+\sqrt{1+r}\,v_2\bigr)^2\\
&\qquad+\bigl(\sqrt{1-r}\,x_2-\sqrt{1+r}\,v_1\bigr)^2
+x_3^2+v_3^2\Bigr]\geq0.
\end{aligned}
\]

To prove the first bound in \eqref{eq:omegalower}, suppose first that $\xi_1^2+\xi_2^2>0$ and choose $s_0\in[0,2\pi]$ such that
\[
\cos(2s_0)=-\frac{\xi_1}{\sqrt{\xi_1^2+\xi_2^2}},\qquad
\sin(2s_0)=-\frac{\xi_2}{\sqrt{\xi_1^2+\xi_2^2}}.
\]
We then have
\[
\begin{aligned}
|x_s|^2
&=\xi_0-\sqrt{\xi_1^2+\xi_2^2}\cos\bigl(2(s-s_0)\bigr)\\
&=\xi_0-\sqrt{\xi_1^2+\xi_2^2}+2\sqrt{\xi_1^2+\xi_2^2}\sin^2(s-s_0).
\end{aligned}
\]
Thus $|x_s|^2$ attains its minimum $\xi_0-\sqrt{\xi_1^2+\xi_2^2}$ at $s=s_0$, while its maximum is $\xi_0+\sqrt{\xi_1^2+\xi_2^2}$. Hence
\[
|x_s|^2=\min_{\ell\in[0,2\pi]}|x_\ell|^2+
\left(\max_{\ell\in[0,2\pi]}|x_\ell|^2-\min_{\ell\in[0,2\pi]}|x_\ell|^2\right)\sin^2(s-s_0).
\]
When $\xi_1=\xi_2=0$, the function $|x_s|^2$ is constant, so the same identity holds for any $s_0$.
The difference between the maximum and minimum is nonnegative and at most $\mathcal E$, since $|x_s|^2\leq\mathcal E$ along the flow. On the time interval
$|s-s_0|\leq c_r(1+\mathcal E)^{-1/2}$, interpreted modulo $2\pi$, we therefore have
\[
|x_s|^2\leq \min_{\ell\in[0,2\pi]}|x_\ell|^2+1,\qquad
\rho(x_s)\geq (2\pi)^{-3/2}e^{-1/2}e^{-\min\limits_{\ell\in[0,2\pi]}|x_\ell|^2/2}.
\]
Choose $c_r>0$ so that $c_r^2\leq(1-r)/4$. By \eqref{eq:rotatingminimum}, on this smaller interval,
\[
1+|v_s|^2=1+\mathcal E-|x_s|^2
\geq1+\frac{1-r}{2}\mathcal E-c_r^2
\geq c_r'(1+\mathcal E),
\qquad 1+|v_s|^2\leq1+\mathcal E.
\]
Using the frequency comparison, we obtain, for every $-3<\gamma\leq1$,
\[
\nu(v_s)\geq c(1+\mathcal E)^{\gamma/2}.
\]
Restricting the average to this interval of length $2c_r(1+\mathcal E)^{-1/2}$, we obtain
\[
\mathfrak w_r\geq c e^{-\min_{\ell\in[0,2\pi]}|x_\ell|^2/2}
(1+\mathcal E)^{\gamma/2}(1+\mathcal E)^{-1/2}.
\]
This proves the first bound in \eqref{eq:omegalower}; combining it with \eqref{eq:rotatingminimum} gives the second.

\smallskip
To deduce \eqref{eq:spatialtail}, we now compare this minimum radius with the spatial tail at bounded velocity.
From \eqref{eq:RSmatrices}, $|R_rx|\leq r|x|$ and $|S_rv|\leq|v|$. On $|v|\leq N$, Young's inequality gives
\[
\begin{aligned}
|R_rx+S_rv|^2
&\leq r^2|x|^2+2rN|x|+N^2\\
&\leq\frac{1+r^2}{2}|x|^2+
\frac{1+r^2}{1-r^2}N^2.
\end{aligned}
\]
Taking $s=\pi/2$, we therefore obtain
\begin{equation*}
	\min_{\ell\in[0,2\pi]}|x_\ell|^2\leq|\Rr x+\Sr v|^2
	\leq\frac{1+r^2}{2}|x|^2+C_{r,N}.
\end{equation*}
Whenever $|v_s|\leq N$, we apply the same estimate at $(x_s,v_s)$ and use periodicity to obtain
\begin{equation}\label{eq:rotatingtailgeometry}
\min_{\ell\in[0,2\pi]}|x_\ell|^2
=\min_{\ell\in[0,2\pi]}|x_{s+\ell}|^2
\leq\frac{1+r^2}{2}|x_s|^2+C_{r,N}.
\end{equation}
If, in addition, $|x_s|>R$, then $\mathcal E>R^2$ and $|x_s|^2\geq\mathcal E-N^2$. Combining these observations with \eqref{eq:omegalower} and \eqref{eq:rotatingtailgeometry}, we obtain
\[
\begin{aligned}
\frac{\rho(x_s)}{\mathfrak{w}_r(x,v)}
&\leq C e^{-(|x_s|^2-\min\limits_{\ell\in[0,2\pi]}|x_\ell|^2)/2}
(1+\mathcal E)^{(1-\gamma)/2}\\
&\leq C_{r,N}
e^{-(1-r^2)|x_s|^2/4}(1+\mathcal E)^{(1-\gamma)/2}\\
&\leq C_{r,N}
e^{-(1-r^2)\mathcal E/4}(1+\mathcal E)^{(1-\gamma)/2}.
\end{aligned}
\]
Finally, integration over times in $[0,2\pi]$ yields \eqref{eq:spatialtail}.
\end{proof}

\section{Rigidity and coercivity}\label{sec:observation}

In this section, we first identify the undamped modes and then derive coercivity over one harmonic period. Here \emph{rigidity} means that zero collision dissipation throughout a period of free transport forces the initial datum into the thirteen-dimensional space $\mathscr N_r$ in \eqref{eq:twistedmoments}. After imposing orthogonality to this space, we control $\|\sqrt{\mathfrak{w}_r}g_0\|_{L^2}^2$ by the averaged dissipation. We then transfer the estimate to the full linearized evolution, supplying the energy bound used in Section~\ref{sec:linearproof}.

Fix $0\leq r<1$ throughout this section. Recall $\mathcal L_v$ from \eqref{eq:proofvariables}. Its integral part $K_0$ is determined by
\begin{equation}\label{eq:naturallinearization}
\mathcal L_v g=-\mu^{-1/2}L(\sqrt\mu g)=\nu g-K_0g,
\qquad K_0g=\mu^{-1/2}K(\sqrt\mu g).
\end{equation}
To prepare for the rigidity argument and energy estimates, we recall the upper bound and null space of $\mathcal L_v$.

\begin{lem}\label{lem:naturalcollision}
The operator $\mathcal L_v$ is self-adjoint and nonnegative on $L^2_v$, with domain $D(\mathcal L_v)=\{g\in L^2_v:\nu g\in L^2_v\}$. For $g\in D(\mathcal L_v)$, we have
\begin{equation*}
\begin{aligned}
\langle \mathcal L_v g,g\rangle_{L^2_v}&=\frac14\int B\mu\mu_*
\left|\frac{g'}{\sqrt{\mu'}}+\frac{g_*'}{\sqrt{\mu_*'}}-\frac{g}{\sqrt{\mu}}-\frac{g_*}{\sqrt{\mu_*}}\right|^2\dd\vartheta\dd v_*\dd v,\\
0&\leq\langle \mathcal L_v g,g\rangle_{L^2_v}\leq 4\|\sqrt\nu g\|_{L^2_v}^2.
\end{aligned}
\end{equation*}
The null space of $\mathcal L_v$ is
\begin{equation*}
\mathscr N_v=\operatorname{span}\{\sqrt\mu,v_1\sqrt\mu,v_2\sqrt\mu,v_3\sqrt\mu,|v|^2\sqrt\mu\}.
\end{equation*}
The operator $K_0$ is bounded and self-adjoint on $L^2_v$. The forms associated with $\mathcal L_v$ and $K_0$ extend continuously to $L^2(\R^3,\nu(v)\dd v)$. On this space the above identity and upper bound still hold, and
\[
\langle\mathcal L_v g,g\rangle=0
\quad\Longleftrightarrow\quad g\in\mathscr N_v.
\]
\end{lem}

\begin{proof}
By the symmetry of the kernel and the $L^2_v$ bound in Lemma~\ref{lem:kernelrows}, $K_0$ is bounded and self-adjoint. Hence $\mathcal L_v=\nu-K_0$ is self-adjoint on the domain of multiplication by $\nu$. For the collision identity and the characterization of the null space in $L^2_v$, we refer to \cite[Section~1.2]{Mouhot2006}, with the corresponding Maxwellian normalization. For the upper bound, we use the pre--post-collisional change of variables and $\mu\mu_*=\mu'\mu_*'$ to obtain
\[
\begin{aligned}
\langle \mathcal L_v g,g\rangle_{L^2_v}
&\leq\int B\mu\mu_*
\left(\frac{|g'|^2}{\mu'}+\frac{|g_*'|^2}{\mu_*'}
+\frac{|g|^2}{\mu}+\frac{|g_*|^2}{\mu_*}\right)
\dd\vartheta\dd v_*\dd v\\
&=4\int_{\R^3}\nu(v)|g(v)|^2\dd v
=4\|\sqrt\nu g\|_{L^2_v}^2.
\end{aligned}
\]
We now extend the forms to $L^2(\R^3,\nu(v)\dd v)$. This step is needed for soft potentials, since $\nu(v)\to0$ as $|v|\to\infty$ when $\gamma<0$. By Cauchy--Schwarz for the nonnegative form and the preceding estimate, for $g,h\in D(\mathcal L_v)$ we have
\[
\begin{aligned}
|\langle\mathcal L_v g,h\rangle|
&\leq\langle\mathcal L_v g,g\rangle^{1/2}
      \langle\mathcal L_v h,h\rangle^{1/2}
 \leq4\|\sqrt\nu g\|_{L^2_v}\|\sqrt\nu h\|_{L^2_v},\\
|\langle K_0g,h\rangle|
&\leq|\langle\nu g,h\rangle|+|\langle\mathcal L_v g,h\rangle|
 \leq5\|\sqrt\nu g\|_{L^2_v}\|\sqrt\nu h\|_{L^2_v}.
\end{aligned}
\]
Since $\nu$ is bounded above and below by positive constants on every velocity ball by \eqref{eq:frequencycomparison}, $C_c^\infty(\R^3)$ is dense in $L^2(\R^3,\nu(v)\dd v)$. The two forms therefore extend by continuity.

To verify the collision identity for the extended form, take $g_j\in C_c^\infty(\R^3)$ such that $\|\sqrt\nu(g_j-g)\|_{L^2_v}\to0$. For the first term in the collision difference, the same change of variables gives
\[
\int B\mu\mu_*
 \left|\frac{g_j'-g'}{\sqrt{\mu'}}\right|^2
 \dd\vartheta\dd v_*\dd v
 =\int_{\R^3}\nu(v)|g_j(v)-g(v)|^2\dd v\longrightarrow0.
\]
The other three terms satisfy the same identity. Thus the collision difference converges in the weighted $L^2$ norm on the left, and we may pass to the limit in the square. If the extended form vanishes, the positivity of $B\mu\mu_*$ almost everywhere gives
\[
\frac{g'}{\sqrt{\mu'}}+\frac{g_*'}{\sqrt{\mu_*'}}
=\frac{g}{\sqrt\mu}+\frac{g_*}{\sqrt{\mu_*}}
\qquad\text{a.e. in }(v,v_*,\vartheta).
\]
Since $\nu$ and $\mu$ are bounded away from zero on every velocity ball, $g/\sqrt\mu\in L^1_{\rm loc}(\R^3)$. The characterization of collision invariants yields $g/\sqrt\mu\in\operatorname{span}\{1,v_1,v_2,v_3,|v|^2\}$, as desired. Conversely, each $g\in\mathscr N_v$ makes the collision difference vanish.
\end{proof}

To connect the energy and supremum estimates, recall from \eqref{eq:proofvariables} that
\begin{equation}\label{eq:threevariables}
h=(2\pi)^{-3/2}e^{(2a-1)\mathcal E/4}g.
\end{equation}
Thus $g$ and $h$ correspond to the natural energy and weighted supremum norm. For the energy argument, we write the operator $\mathcal A$ from \eqref{eq:proofvariables} as
\begin{equation*}
\mathcal A=\rho \mathcal L_v=\rho(\nu-K_0).
\end{equation*}
Because $\rho$ is independent of $v$, Lemma~\ref{lem:naturalcollision} defines a self-adjoint nonnegative operator $\mathcal A=\lambda-\rho K_0$ on $\{g\in L^2:\lambda g\in L^2\}$. For $g\in L^2$ with $\sqrt\lambda\,g\in L^2$, we have
\begin{equation}\label{eq:phaseformbound}
0\leq\|\mathcal A^{1/2}g\|_{L^2}^2
\leq4\|\sqrt\lambda\,g\|_{L^2}^2.
\end{equation}
Moreover, $T_r\mathcal M=0$, so conjugation leaves the transport unchanged, and we obtain
\begin{equation}\label{eq:naturalenergy-equation}
\pa_tg=T_rg-\kappa(t)\mathcal A g.
\end{equation}

\subsection{Qualitative rigidity along harmonic characteristics}\label{subsec:freeobservation}

The space $\mathscr N_r$ in \eqref{eq:twistedmoments} is invariant under $\mathcal U_r$ and annihilated by $\mathcal A$, while the moment condition on $f=\sqrt{\mathcal M}g$ becomes $g\perp\mathscr N_r$. We must now show that this space accounts for all data with zero dissipation over a period.

For this purpose, the orbit-averaged frequency $\mathfrak{w}_r$ in \eqref{eq:generatorclock} leads us to the weighted space
\[
L^2(\R^6,2\pi\mathfrak{w}_r(z)\dd z)
=\left\{g\text{ measurable on }\R^6:
\quad 2\pi\int_{\R^6}\mathfrak{w}_r(z)|g(z)|^2\dd z<\infty\right\}.
\]
 Here $z=(x,v)$ and $\dd z=\dd x\dd v$. The norm is given by
\[
\|g\|_{L^2(\R^6,2\pi\mathfrak{w}_r(z)\dd z)}^2
=2\pi\int_{\R^6}\mathfrak{w}_r(z)|g(z)|^2\dd z
=2\pi\|\sqrt{\mathfrak{w}_r}\,g\|_{L^2}^2.
\]
Since $0<\mathfrak{w}_r\leq\Lambda<\infty$ (see Lemma~\ref{lem:spatialtail}), every unweighted $L^2$ function belongs to this weighted space.

For $g_0\in L^2(\R^6,2\pi\mathfrak{w}_r(z)\dd z)$, define the averaged dissipation by
\[
\mathcal D_r(g_0):=\int_0^{2\pi}\int_{\R^3_x}
\rho(x)\left\langle \mathcal L_v\bigl(\mathcal U_r(s)g_0\bigr)(x,\cdot),\bigl(\mathcal U_r(s)g_0\bigr)(x,\cdot)\right\rangle\dd x\dd s,
\]
where the brackets denote the extended velocity form. This is well defined because invariance of Lebesgue measure gives
\[
\int_0^{2\pi}\!\int_{\R^6}\lambda(z)|\mathcal U_r(s)g_0(z)|^2\dd z\dd s
=2\pi\|\sqrt{\mathfrak{w}_r}g_0\|_{L^2}^2<\infty.
\]
For $g_0\in L^2$, $\mathcal D_r(g_0)$ also equals $\int_0^{2\pi}\|\mathcal A^{1/2}\mathcal U_r(s)g_0\|_{L^2}^2\dd s$. By Lemma~\ref{lem:naturalcollision}, we have
\[
0\leq\mathcal D_r(g_0)
\leq C\|g_0\|_{L^2(\R^6,2\pi\mathfrak{w}_r(z)\dd z)}^2.
\]

%For $g_0\in L^2$, this form equals $\int_0^{2\pi}\|\mathcal A^{1/2}\mathcal U_r(s)g_0\|_{L^2}^2\dd s$. %The larger space $L^2(\R^6,2\pi\mathfrak{w}_r(z)\dd z)$ is needed below because multiplication by $\mathfrak{w}_r^{-1/2}$ need not preserve unweighted $L^2$.

\begin{lem}\label{lem:undampedmodes}
For $g_0\in L^2(\R^6,2\pi\mathfrak{w}_r(z)\dd z)$, one has $\mathcal D_r(g_0)=0$ if and only if $g_0\in\mathscr N_r$.
\end{lem}

\begin{proof}
Suppose $g_0\in L^2(\R^6,2\pi\mathfrak{w}_r(z)\dd z)$ and $\mathcal D_r(g_0)=0$. Since $\lambda=\rho\nu$ and $\rho>0$, the preceding integral identity implies that $(\mathcal U_r(s)g_0)(x,\cdot)\in L^2(\R^3,\nu(v)\dd v)$ for almost every $(s,x)$. By nonnegativity, the extended velocity form vanishes for almost every such pair. Lemma~\ref{lem:naturalcollision} then gives $(\mathcal U_r(s)g_0)(x,\cdot)\in\mathscr N_v$. Recalling $\mathcal M=\rho\mu$, we may write
\begin{equation*}
\mathcal U_r(s)g_0=\sqrt{\mathcal M}\,p_s(x,v),\qquad
p_s(x,v)=\varphi_0(s,x)+\varphi_1(s,x)\cdot v+\varphi_2(s,x)|v|^2
\end{equation*}
for almost every $s,x$. Since $\mathcal M$ is invariant, \eqref{eq:transportgroup} implies that $p_s$ solves $(\pa_s-T_r)p_s=0$. To use the harmonic transport classification, let
\[
(x,v)=(\Sr y,w-\Rr y),\qquad
\widetilde p_s(y,w)=p_s(\Sr y,w-\Rr y).
\]
Under this inverse of $\Theta_r$ from \eqref{eq:transportgroup}, substitution shows that
$\widetilde p_s$ remains quadratic in $w$:
\[
\widetilde p_s=\tilde\varphi_0(s,y)+\tilde\varphi_1(s,y)\cdot w+\tilde\varphi_2(s,y)|w|^2,
\]
with
\begin{equation*}
\begin{aligned}
\tilde\varphi_2(s,y)&=\varphi_2(s,\Sr y),\\
\tilde\varphi_1(s,y)&=\varphi_1(s,\Sr y)-2\varphi_2(s,\Sr y)\Rr y,\\
\tilde\varphi_0(s,y)&=\varphi_0(s,\Sr y)-\varphi_1(s,\Sr y)\cdot\Rr y
+\varphi_2(s,\Sr y)|\Rr y|^2,
\end{aligned}
\end{equation*}
and the transport equation becomes
\[
(\pa_s+w\cdot\na_y-y\cdot\na_w)\widetilde p_s=0.
\]
The coefficients are locally integrable, so we may compare powers of $w$ in the transport equation in the sense of distributions. This gives the same coefficient system as the calculation of $\ln M$ in \cite[Section~2]{CHJLandau}, used in Proposition~\ref{thm:classification}. For fixed $s$, evaluating the backward flow \eqref{eq:flow} at $(y,w)$, we write
\[
X(y,w)=y\cos s-w\sin s,\qquad
V(y,w)=y\sin s+w\cos s.
\]
Solving this coefficient system, we obtain
\begin{equation*}
\begin{aligned}
\widetilde p_s(y,w)
={}&a_0-\boldsymbol\beta\cdot X(y,w)+\boldsymbol\alpha\cdot V(y,w)\\
&+(c_0+c_2)|X(y,w)|^2-2c_1X(y,w)\cdot V(y,w)\\
&+(c_0-c_2)|V(y,w)|^2\\
&-\sum_{1\leq i<j\leq3}b_{ij}
\bigl(X_i(y,w)V_j(y,w)-X_j(y,w)V_i(y,w)\bigr).
\end{aligned}
\end{equation*}
Here $a_0,c_0,c_1,c_2$, the vectors $\boldsymbol\alpha,\boldsymbol\beta$, and the three coefficients $b_{ij}$ are independent of $s,y,w$. This is a linear combination, with constant coefficients, of the components of $\boldsymbol p(X(y,w),V(y,w))$ from \eqref{eq:Pspace}. Since harmonic pullback preserves $\mathscr P$, we have $\widetilde p_s\in\mathscr P$ for each $s$.
Returning to the variables $(x,v)$ via $\Theta_r$ in \eqref{eq:transportgroup}, we obtain
\[
p_s(x,v)=\widetilde p_s\bigl(\Sr^{-1}x,v+\Rr\Sr^{-1}x\bigr)
\in\mathscr P_r.
\]
For almost every $s$, therefore, $\mathcal U_r(s)g_0\in\mathscr N_r$. Applying $\mathcal U_r(-s)$ and using invariance of $\mathscr N_r$, we conclude that $g_0\in\mathscr N_r$. Conversely, invariance of $\mathscr N_r$ under $\mathcal U_r$ and its annihilation by $\mathcal A$ imply zero dissipation throughout a period, completing the proof.
\end{proof}

\subsection{Quantitative coercivity over one harmonic period} 
To make rigidity quantitative, we normalize by the averaged frequency and remove the thirteen conserved modes. This yields the following estimate.

\begin{prop}[Coercivity over one harmonic period]\label{prop:freeobservation}
There exists $c_*>0$ such that
\begin{equation}\label{eq:freeobservation}
\mathcal D_r(g_0)=\int_0^{2\pi}\|\mathcal A^{1/2}\mathcal U_r(s)g_0\|_{L^2}^2\dd s
\geq c_*\|\sqrt{\mathfrak{w}_r} g_0\|_{L^2}^2
\qquad(g_0\in L^2,\ g_0\perp\mathscr N_r).
\end{equation}
The constant $c_*$ depends only on $r,\gamma,b_*,b^*$.
\end{prop}

\begin{proof}
\emph{Step 1. The normalized quadratic form.}
Let $g_0=(2\pi\mathfrak{w}_r)^{-1/2}u$ and define the bounded self-adjoint operator $\mathcal C_r$ through the quadratic form
\begin{equation}\label{eq:averagedcollisiondefinition}
\langle\mathcal C_r u,u\rangle
:=\int_0^{2\pi}\!\int_{\R^3_x}\rho(x)
\left\langle K_0\bigl(\mathcal U_r(s)g_0\bigr)(x,\cdot),
\bigl(\mathcal U_r(s)g_0\bigr)(x,\cdot)\right\rangle_{L^2_v}\dd x\dd s,
\end{equation}
understood by continuous extension to $u\in L^2$ using Lemma~\ref{lem:naturalcollision}. To obtain the normalized dissipation identity, use $\mathcal A=\rho\nu-\rho K_0$ and \eqref{eq:averagedcollisiondefinition} to write
\[
\mathcal D_r(g_0)
=\int_0^{2\pi}\!\int_{\R^6}\lambda(z)
|\mathcal U_r(s)g_0(z)|^2\dd z\dd s
-\langle\mathcal C_r u,u\rangle,
\]
where $\lambda=\rho\nu$. Since $\mathcal U_r(s)g_0=g_0\circ\Phi_{-s}^r$ and $\Phi_s^r$ preserves Lebesgue measure, we use the change of variables $z=\Phi_s^r\zeta$ to obtain
\begin{equation}\label{eq:normalizedfrequencyidentity}
\begin{aligned}
&\int_0^{2\pi}\!\int_{\R^6}\lambda(z)
|\mathcal U_r(s)g_0(z)|^2\dd z\dd s=\int_0^{2\pi}\!\int_{\R^6}
\lambda(\Phi_s^r\zeta)|g_0(\zeta)|^2\dd\zeta\dd s\\
&\quad=\int_{\R^6}\frac{|u(\zeta)|^2}{2\pi\mathfrak{w}_r(\zeta)}
\left(\int_0^{2\pi}\lambda(\Phi_s^r\zeta)\dd s\right)\dd\zeta=\int_{\R^6}|u(\zeta)|^2\dd\zeta=\|u\|_{L^2}^2.
\end{aligned}
\end{equation}
The last equality uses the definition $2\pi\mathfrak{w}_r(\zeta)=\int_0^{2\pi}\lambda(\Phi_s^r\zeta)\dd s$. Substitution proves, first for compactly supported $u$ and then by continuity for all $u\in L^2$,
\[
\mathcal D_r(g_0)=\langle(I-\mathcal C_r)u,u\rangle,
\qquad
\|\sqrt{\mathfrak{w}_r}g_0\|_{L^2}^2=\frac1{2\pi}\|u\|_{L^2}^2.
\]
Consequently, \eqref{eq:freeobservation} is equivalent to proving
\begin{equation}\label{eq:normalizedobservation}
\langle(I-\mathcal C_r)u,u\rangle
\geq\frac{c_*}{2\pi}\|u\|_{L^2}^2
\end{equation}
for $u\in L^2$ such that $(2\pi\mathfrak{w}_r)^{-1/2}u\in L^2$ and
$\langle u,(2\pi\mathfrak{w}_r)^{-1/2}n\rangle=0$ for every $n\in\mathscr N_r$. Moreover, Lemma~\ref{lem:undampedmodes} identifies the kernel of $I-\mathcal C_r$ as
\begin{equation}\label{eq:observationkernel}
\ker(I-\mathcal C_r)=\{\sqrt{2\pi\mathfrak{w}_r}\,n:n\in\mathscr N_r\}.
\end{equation}

\emph{Step 2. Compactness of $\mathcal C_r$.}
Levermore and Sun \cite{LevermoreSun2010} prove velocity compactness for both hard and soft potentials; after a unitary change of weight, their result gives compactness of $\nu^{-1/2}K_0\nu^{-1/2}$ on $L^2_v$. Lemmas~\ref{lem:kernelrows}--\ref{lem:velocitykernels} give the truncations needed here. The additional difficulty is the spatial variable: since collisions are local in $x$, spatial localization alone does not give compactness on $L^2_{x,v}$. We combine these truncations with harmonic transport and time averaging to prove compactness of $\mathcal C_r$.

\smallskip
\noindent\textit{(a) Construction of the truncated operators.}
Fix $\eps>0$. By Lemma~\ref{lem:velocitykernels}, choose a self-adjoint velocity operator $K_{0,N}$ whose kernel $k_{0,N}(v,v')$ is bounded and supported in $|v|,|v'|\leq N$, and such that
\begin{equation}\label{eq:localvelocityapprox}
\|\nu^{-1/2}(K_0-K_{0,N})\nu^{-1/2}\|_{L^2_v\to L^2_v}\leq\eps.
\end{equation}
Let $\varepsilon_{\rm rel}$ and $\delta$ denote the corresponding relative-speed and diagonal cutoffs. By \eqref{eq:truncatedvelocitykernelbound}, we have
\[
\|k_{0,N}\|_{L^\infty_{v,v'}}\leq C_{N,\varepsilon_{\rm rel},\delta}<\infty.
\]
Choose a smooth spatial cutoff $0\leq\chi_R\leq1$, equal to one on $|x|\leq R$ and zero on $|x|\geq2R$. Define
\begin{equation}\label{eq:phasekernel}
\begin{aligned}
(\mathcal K_{N,R}u)(x,v)
&=\int_{\R^3}k_{N,R}(x,v,v')u(x,v')\dd v',\\
\mbox{with}\quad k_{N,R}(x,v,v')
&=\frac{\rho(x)\chi_R(x)k_{0,N}(v,v')}
{2\pi\sqrt{\mathfrak{w}_r(x,v)\mathfrak{w}_r(x,v')}}.
\end{aligned}
\end{equation}
The bounded, compactly supported kernel is symmetric in $v,v'$, so $\mathcal K_{N,R}$ is bounded and self-adjoint on $L^2_{x,v}$. Averaging along the flow, we set
\begin{equation}\label{eq:averagedtruncation}
\overline{\mathcal K}_{N,R}
=\int_0^{2\pi}\mathcal U_r(-s)\mathcal K_{N,R}\mathcal U_r(s)\dd s.
\end{equation}
Then $\overline{\mathcal K}_{N,R}$ is bounded and self-adjoint, with
\[
\|\overline{\mathcal K}_{N,R}\|_{\rm op}
\leq2\pi\|\mathcal K_{N,R}\|_{\rm op}.
\]
For $g_0=(2\pi\mathfrak{w}_r)^{-1/2}u$ as in Step~1, invariance of $\mathfrak{w}_r$ along the free flow gives
\[
\mathcal U_r(s)g_0=(2\pi\mathfrak{w}_r)^{-1/2}\mathcal U_r(s)u.
\]
Consequently,
\[
\begin{aligned}
\langle\overline{\mathcal K}_{N,R}u,u\rangle
&=\int_0^{2\pi}\!\int_{\R^3_x}\rho(x)\chi_R(x)\\
&\qquad\times\left\langle K_{0,N}\bigl(\mathcal U_r(s)g_0\bigr)(x,\cdot),
\bigl(\mathcal U_r(s)g_0\bigr)(x,\cdot)\right\rangle_{L^2_v}\dd x\dd s.
\end{aligned}
\]
Thus $\overline{\mathcal K}_{N,R}$ is the truncation of $\mathcal C_r$ obtained by replacing $K_0$ with $\chi_R K_{0,N}$ in \eqref{eq:averagedcollisiondefinition}.

\smallskip
\noindent\textit{(b) Convergence in operator norm.}
Subtracting the truncated form in part~(a) from the definition of $\mathcal C_r$, we split the error into
\[
\begin{aligned}
&\langle(\mathcal C_r-\overline{\mathcal K}_{N,R})u,u\rangle\\
&=\int_0^{2\pi}\!\int_{\R^3_x}\rho(x)
\bigl\langle(K_0-\chi_R(x)K_{0,N})\mathcal U_r(s)g_0,
\mathcal U_r(s)g_0\bigr\rangle_{L^2_v}\dd x\dd s\\
&=\int_0^{2\pi}\!\int_{\R^3_x}\rho(x)
\bigl\langle(K_0-K_{0,N})\mathcal U_r(s)g_0,
\mathcal U_r(s)g_0\bigr\rangle_{L^2_v}\dd x\dd s\\
&\quad+\int_0^{2\pi}\!\int_{\R^3_x}\rho(x)(1-\chi_R(x))
\bigl\langle K_{0,N}\mathcal U_r(s)g_0,
\mathcal U_r(s)g_0\bigr\rangle_{L^2_v}\dd x\dd s.
\end{aligned}
\]
Here  $g_0=(2\pi\mathfrak{w}_r)^{-1/2}u$ as in Step~1.

For the first term, we have by \eqref{eq:localvelocityapprox}
\[
\begin{aligned}
&\left|\int_0^{2\pi}\!\int_{\R^3_x}\rho(x)
\bigl\langle(K_0-K_{0,N})\mathcal U_r(s)g_0,
\mathcal U_r(s)g_0\bigr\rangle_{L^2_v}\dd x\dd s\right|\\
&\qquad\leq\eps\int_0^{2\pi}\!\int_{\R^6}
\lambda(z)|\mathcal U_r(s)g_0(z)|^2\dd z\dd s
=\eps\|u\|_{L^2}^2,
\end{aligned}
\]
where we recall that $\lambda(z)=\lambda(x,v)=\rho(x)\nu(v)$ and the last equality follows from \eqref{eq:normalizedfrequencyidentity}.

For the spatial remainder, keep $N,\varepsilon_{\rm rel},\delta$ fixed. On $|v|,|v'|\leq N$, we combine \eqref{eq:omegalower} with \eqref{eq:rotatingtailgeometry} to obtain
\[
\frac{\rho(x)}{\sqrt{\mathfrak{w}_r(x,v)\mathfrak{w}_r(x,v')}}
\leq C_{r,N}e^{-(1-r^2)|x|^2/4}(1+|x|^2)^{(1-\gamma)/2}.
\]
With $\mathcal U_r(s)g_0=(2\pi\mathfrak w_r)^{-1/2}\mathcal U_r(s)u$, the spatial remainder has the velocity kernel
\[
\frac{\rho(x)(1-\chi_R(x))k_{0,N}(v,v')}
{2\pi\sqrt{\mathfrak{w}_r(x,v)\mathfrak{w}_r(x,v')}}.
\]
It follows, by unitarity of $\mathcal U_r(s)$, that
\[
\begin{aligned}
&\left|\int_0^{2\pi}\!\int_{\R^3_x}\rho(x)(1-\chi_R(x))
\bigl\langle K_{0,N}\mathcal U_r(s)g_0,
\mathcal U_r(s)g_0\bigr\rangle_{L^2_v}\dd x\dd s\right|\\
&\qquad\leq C_{r,N,\varepsilon_{\rm rel},\delta}\left(\sup_{|x|>R}
e^{-(1-r^2)|x|^2/4}(1+|x|^2)^{(1-\gamma)/2}\right)
\int_0^{2\pi}\|\mathcal U_r(s)u\|_{L^2}^2\dd s\\
&\qquad=2\pi C_{r,N,\varepsilon_{\rm rel},\delta}\left(\sup_{|x|>R}
e^{-(1-r^2)|x|^2/4}(1+|x|^2)^{(1-\gamma)/2}\right)\|u\|_{L^2}^2.
\end{aligned}
\]
Here $C_{r,N,\varepsilon_{\rm rel},\delta}$ is independent of $R$. With $r<1$ and the velocity approximation fixed, the last coefficient tends to zero as $R\to\infty$.

Combining both estimates and extending by density bounds the quadratic form of $\mathcal C_r-\overline{\mathcal K}_{N,R}$. Self-adjointness then yields the operator-norm estimate
\begin{equation}\label{eq:averagedtruncationerror}
\|\mathcal C_r-\overline{\mathcal K}_{N,R}\|_{\rm op}
\leq\eps+2\pi C_{r,N,\varepsilon_{\rm rel},\delta}\sup_{|x|>R}
e^{-(1-r^2)|x|^2/4}(1+|x|^2)^{(1-\gamma)/2}.
\end{equation}
After choosing the velocity approximation for the prescribed $\eps$, choose $R$ so large that the second term is at most $\eps$. Then
\[
\|\mathcal C_r-\overline{\mathcal K}_{N,R}\|_{\rm op}\leq2\eps.
\]
Thus a sequence of these averaged truncations converges to $\mathcal C_r$ in operator norm.

\smallskip
\noindent\textit{(c) Compactness of the averaged truncations.}
Fix $N,R,\varepsilon_{\rm rel},\delta$. Recall from \eqref{eq:averagedtruncation} that
\[
\overline{\mathcal K}_{N,R}
=\int_0^{2\pi}\mathcal U_r(-s)\mathcal K_{N,R}\mathcal U_r(s)\dd s.
\]
By self-adjointness, it suffices to show compactness of the square. Expanding it with $\mathcal U_r(s)\mathcal U_r(-\ell)=\mathcal U_r(s-\ell)$, we obtain
\begin{equation}\label{eq:averagedtruncationsquare}
\overline{\mathcal K}_{N,R}^{\,2}
=\int_0^{2\pi}\int_0^{2\pi}\mathcal U_r(-s)
\mathcal K_{N,R}\mathcal U_r(s-\ell)\mathcal K_{N,R}
\mathcal U_r(\ell)\dd\ell\dd s.
\end{equation}
This expansion leads us to study the middle factor $\mathcal K_{N,R}\mathcal U_r(\tau)\mathcal K_{N,R}$ with $\tau=s-\ell$. By the definition of $\mathcal K_{N,R}$,
\[
\begin{aligned}
(\mathcal K_{N,R}\mathcal U_r(\tau)\mathcal K_{N,R}b)(x,v)
=\int\!\!\int k_{N,R}(x,v,u)\,
k_{N,R}(y,w,v')\,b(y,v')\,\dd v'\dd u,
\end{aligned}
\]
where $(y,w)=\Phi_{-\tau}^r(x,u)$. In terms of \eqref{eq:RSmatrices},
\[
y=(\cos\tau I-R_r\sin\tau)x-S_ru\sin\tau,\qquad
w=S_rx\sin\tau+(\cos\tau I+R_r\sin\tau)u.
\]
For $\sin\tau\ne0$, solve the first equation for $u$ and insert it into the second:
\[
\begin{aligned}
u_\tau&=(S_r\sin\tau)^{-1}\{(\cos\tau I-R_r\sin\tau)x-y\},\\
w_\tau&=(S_r\sin\tau)^{-1}\{x-(\cos\tau I+R_r\sin\tau)y\}.
\end{aligned}
\]
The simplification in the second line uses commutation of $R_r,S_r$ and
\[
S_r^2\sin^2\tau+
(\cos\tau I+R_r\sin\tau)(\cos\tau I-R_r\sin\tau)=I.
\]
The absolute Jacobian is $\dd u=((\det S_r)|\sin\tau|^3)^{-1}\dd y$. Using the phase-space kernel from \eqref{eq:phasekernel}, the six-dimensional integral kernel of $\mathcal K_{N,R}\mathcal U_r(\tau)\mathcal K_{N,R}$ is
\begin{equation}\label{eq:twohitkernel}
\frac{k_{N,R}(x,v,u_\tau)k_{N,R}(y,w_\tau,v')}
{(\det\Sr)|\sin\tau|^3}.
\end{equation}
Away from $\sin\tau=0$, the kernel in \eqref{eq:twohitkernel} is bounded and compactly supported, hence Hilbert--Schmidt. 
On $|\sin(s-\ell)|\geq\delta_{\rm foc}>0$, the kernels in \eqref{eq:averagedtruncationsquare} form a measurable family with uniformly bounded $L^2$ norms. Hence Minkowski's inequality gives
\[
\begin{aligned}
&\left\|\iint_{\substack{0\leq s,\ell\leq2\pi\\
|\sin(s-\ell)|\geq\delta_{\rm foc}}}
\mathcal U_r(-s)\mathcal K_{N,R}\mathcal U_r(s-\ell)
\mathcal K_{N,R}\mathcal U_r(\ell)\dd\ell\dd s\right\|_{\mathrm{HS}}\\
&\qquad\leq(2\pi)^2\sup_{|\sin\tau|\geq\delta_{\rm foc}}
\|\mathcal K_{N,R}\mathcal U_r(\tau)\mathcal K_{N,R}\|_{\mathrm{HS}}
<\infty,
\end{aligned}
\]
where $\|\cdot\|_{\mathrm{HS}}$ denotes the Hilbert--Schmidt norm. Thus the operator obtained after time integration is still Hilbert--Schmidt and hence compact.
On $|\sin(s-\ell)|<\delta_{\rm foc}$, the integrand in \eqref{eq:averagedtruncationsquare} has operator norm at most $\|\mathcal K_{N,R}\|_{\rm op}^2$. For $0<\delta_{\rm foc}\leq1/2$, periodicity gives
\begin{equation*}
\bigl|\{(s,\ell)\in[0,2\pi]^2:|\sin(s-\ell)|<\delta_{\rm foc}\}\bigr|
=8\pi\arcsin\delta_{\rm foc}\leq16\pi\delta_{\rm foc}.
\end{equation*}
The integral over this set thus has operator norm at most $16\pi\delta_{\rm foc}\|\mathcal K_{N,R}\|_{\rm op}^2$, which tends to zero as $\delta_{\rm foc}\to0$. The integral over $|\sin(s-\ell)|\geq\delta_{\rm foc}$ defines a compact operator for each $\delta_{\rm foc}>0$. Its limit in operator norm, $\overline{\mathcal K}_{N,R}^{\,2}$, is therefore compact. Since $\overline{\mathcal K}_{N,R}$ is self-adjoint, compactness of its square implies its compactness. Finally, \eqref{eq:averagedtruncationerror} in part~(b) approximates $\mathcal C_r$ in operator norm by these compact operators, so $\mathcal C_r$ is compact as well.

\emph{Step 3. The spectral gap of $I-\mathcal C_r$.}
Since $I-\mathcal C_r$ is nonnegative and $\mathcal C_r$ is compact and self-adjoint, we have
\begin{equation}\label{eq:normalizedgap}
\delta_*:=\inf_{\substack{\|u\|_{L^2}=1\\u\perp\ker(I-\mathcal C_r)}}
\langle(I-\mathcal C_r)u,u\rangle>0.
\end{equation}
Indeed, if the infimum were zero, there would exist $u_k\perp\ker(I-\mathcal C_r)$ with $\|u_k\|_{L^2}=1$ and $\langle(I-\mathcal C_r)u_k,u_k\rangle\to0$. By nonnegativity and boundedness, we have
\[
\|(I-\mathcal C_r)u_k\|_{L^2}^2
\leq\|I-\mathcal C_r\|_{\rm op}
\langle(I-\mathcal C_r)u_k,u_k\rangle\longrightarrow0.
\]
By compactness, $\mathcal C_r u_k$ has a strongly convergent subsequence. The identity $u_k=\mathcal C_r u_k+(I-\mathcal C_r)u_k$ then shows that the same subsequence of $u_k$ converges strongly to a unit vector. Its limit lies both in $\ker(I-\mathcal C_r)$ and in its orthogonal complement, which is impossible.

It remains to relate this gap to the original constraint $(2\pi\mathfrak{w}_r)^{-1/2}u=g_0\perp\mathscr N_r$. To compare it with the orthogonality in \eqref{eq:normalizedgap}, choose an orthonormal basis $n_1,\ldots,n_{13}$ of $\mathscr N_r$ in $L^2$ and put
\[
u_j=\sqrt{2\pi\mathfrak{w}_r}\,n_j,\qquad
v_j=(2\pi\mathfrak{w}_r)^{-1/2}n_j,
\qquad 1\leq j\leq13.
\]
The vectors $u_j$ belong to $L^2$ because $\mathfrak{w}_r$ is bounded, and they form a basis of $\ker(I-\mathcal C_r)$ by \eqref{eq:observationkernel}. To check that $v_j\in L^2$, recall that each $n_j$ is a polynomial of degree at most two times $\sqrt{\mathcal M}$. The lower bound \eqref{eq:omegalower} therefore yields
\[
|v_j(z)|^2\leq C_r(1+\mathcal E)^{(1-\gamma)/2+2}
e^{-(1-r)\mathcal E/4}.
\]
This is integrable on $\R^6$ since $r<1$. Moreover,
\[
\langle u_i,v_j\rangle=\langle n_i,n_j\rangle=\delta_{ij},
\qquad
\langle u,v_j\rangle=\langle g_0,n_j\rangle=0.
\]
Thus the two families are biorthogonal, although the $u_j$ need not be orthonormal.

Decompose $u=k+u_\perp$ orthogonally, with $k\in\ker(I-\mathcal C_r)$ and $u_\perp\perp\ker(I-\mathcal C_r)$, and write $k=\sum_{j=1}^{13}\alpha_j u_j$. Since $(I-\mathcal C_r)k=0$ and $I-\mathcal C_r$ is self-adjoint, we have by \eqref{eq:normalizedgap}
\[
\langle(I-\mathcal C_r)u,u\rangle
=\langle(I-\mathcal C_r)u_\perp,u_\perp\rangle
\geq\delta_*\|u_\perp\|_{L^2}^2.
\]
It remains to control $\|u\|_{L^2}$ by $\|u_\perp\|_{L^2}$ using the moment constraints. For each $j$,
\[
0=\langle u,v_j\rangle
=\sum_{i=1}^{13}\alpha_i\langle u_i,v_j\rangle
+\langle u_\perp,v_j\rangle
=\alpha_j+\langle u_\perp,v_j\rangle.
\]
By Cauchy--Schwarz, we consequently have
\[
\begin{aligned}
\sum_{j=1}^{13}|\alpha_j|^2
\leq\left(\sum_{j=1}^{13}\|v_j\|_{L^2}^2\right)\|u_\perp\|_{L^2}^2,\quad
\|k\|_{L^2}^2
\leq\left(\sum_{j=1}^{13}|\alpha_j|^2\right)
\left(\sum_{j=1}^{13}\|u_j\|_{L^2}^2\right).
\end{aligned}
\]
Using the orthogonality of $k$ and $u_\perp$, we obtain
\[
\begin{aligned}
\|u\|_{L^2}^2
&=\|k\|_{L^2}^2+\|u_\perp\|_{L^2}^2\\
&\leq\left[1+
\left(\sum_{j=1}^{13}\|u_j\|_{L^2}^2\right)
\left(\sum_{j=1}^{13}\|v_j\|_{L^2}^2\right)\right]\|u_\perp\|_{L^2}^2.
\end{aligned}
\]
Combining the last two bounds with $\mathcal D_r(g_0)=\langle(I-\mathcal C_r)u,u\rangle$ and $\|u\|_{L^2}^2=2\pi\|\sqrt{\mathfrak{w}_r}g_0\|_{L^2}^2$ proves
\begin{equation*}
\mathcal D_r(g_0)\geq c_*\|\sqrt{\mathfrak{w}_r}g_0\|_{L^2}^2,
\qquad
c_*:=\frac{2\pi\delta_*}{1+
\left(\sum_{j=1}^{13}\|u_j\|_{L^2}^2\right)
\left(\sum_{j=1}^{13}\|v_j\|_{L^2}^2\right)}>0.
\end{equation*}
This proves \eqref{eq:normalizedobservation}, and hence \eqref{eq:freeobservation}.
\end{proof}

\subsection{Dissipation for the full linearized evolution}

We now compare the free and full evolutions to transfer the coercivity estimate of Proposition~\ref{prop:freeobservation} to the dissipative dynamics.

\begin{lem}[Dissipation over one harmonic period]\label{lem:fullobservation}
Let $g$ solve \eqref{eq:naturalenergy-equation} in $L^2$, with $g_0\perp\mathscr N_r$. Then, for every integer $n\geq0$,
\begin{equation}\label{eq:fullperiodestimates}
\begin{aligned}
&d_n:=\|g(2\pi n)\|_{L^2}^2-\|g(2\pi(n+1))\|_{L^2}^2
\geq c\|\sqrt{\mathfrak{w}_r} g(2\pi n)\|_{L^2}^2,\\
&\int_{2\pi n}^{2\pi(n+1)}\|\sqrt{\mathfrak{w}_r} g(s)\|_{L^2}^2\dd s\leq C d_n.
\end{aligned}
\end{equation}
The constants $c$ and $C$ depend only on $r,\kappa_-,\kappa_+,\gamma,b_*,b^*$.
\end{lem}

\begin{proof}
We compare the free and full evolutions over one period, control their difference by the dissipation of $g$, and then apply Proposition~\ref{prop:freeobservation}.

\emph{Step 1. The energy identity and the moment constraints.}
By \eqref{eq:dampedtransport}, $\mathcal S^0_{r,\kappa}$ is a strongly continuous contraction evolution on $L^2$. Moreover, Lemma~\ref{lem:kernelrows} gives $\|\rho K_0u\|_{L^2}\leq C\|u\|_{L^2}$. Thus iteration of
\[
g(t)=\mathcal S^0_{r,\kappa}(t,s)g(s)
+\int_s^t\mathcal S^0_{r,\kappa}(t,\ell)\kappa(\ell)\rho K_0g(\ell)\dd\ell
\]
constructs a unique solution in $C([s,T];L^2)$: the integral map is a contraction when $C\kappa_+(T-s)<1$, and successive intervals cover every finite time interval.

To obtain the energy identity, multiply the scalar equation along characteristics by $2g$ and integrate over the invariant sets $\{\mathcal E\leq R\}$, where $\lambda$ is bounded. Since
\[
\int_s^t\int_{\R^6}|(\rho K_0g(\ell))g(\ell)|\dd z\dd\ell
\leq C\int_s^t\|g(\ell)\|_{L^2}^2\dd\ell<\infty,
\]
monotone convergence for the loss term and dominated convergence for the source allow $R\to\infty$. We obtain
\[
\|g(t)\|_{L^2}^2
+2\int_s^t\kappa(\ell)\|\sqrt\lambda\,g(\ell)\|_{L^2}^2\dd\ell
=\|g(s)\|_{L^2}^2
+2\int_s^t\kappa(\ell)\langle\rho K_0g(\ell),g(\ell)\rangle\dd\ell.
\]
Using $\mathcal A=\lambda-\rho K_0\geq0$, this becomes
\begin{equation}\label{eq:naturalenergyidentity}
\|g(t)\|_{L^2}^2+2\int_s^t\kappa(\ell)\|\mathcal A^{1/2}g(\ell)\|_{L^2}^2\dd\ell
=\|g(s)\|_{L^2}^2.
\end{equation}
For $\psi\in\mathscr N_r$, we have $\mathcal A\mathcal U_r(t)\psi=0$. Testing against $\mathcal U_r(t)\psi$ and using the skew-adjointness of $T_r$ gives
\[
\frac{\dd}{\dd t}\langle g(t),\mathcal U_r(t)\psi\rangle
=-\kappa(t)\langle\mathcal A^{1/2}g(t),
\mathcal A^{1/2}\mathcal U_r(t)\psi\rangle=0.
\]
Since $g_0\perp\mathscr N_r$ and $\mathcal U_r(t)\mathscr N_r=\mathscr N_r$, we obtain $g(t)\perp\mathscr N_r$. Over the $n$th period, \eqref{eq:naturalenergyidentity} reads
\begin{equation}\label{eq:periodenergyloss}
\begin{aligned}
d_n&=2\int_{2\pi n}^{2\pi(n+1)}\kappa(s)\|\mathcal A^{1/2}g(s)\|_{L^2}^2\dd s\\
&\geq2\kappa_-\int_{2\pi n}^{2\pi(n+1)}\|\mathcal A^{1/2}g(s)\|_{L^2}^2\dd s.
\end{aligned}
\end{equation}

\emph{Step 2. A weighted estimate for the collision term.}
For hard potentials, $\mathcal A$ need not be bounded on $L^2$. We instead use \eqref{eq:phaseformbound} to prove
\begin{equation}\label{eq:dualformbound}
\|\lambda^{-1/2}\mathcal A b\|_{L^2}^2
\leq4\|\mathcal A^{1/2}b\|_{L^2}^2.
\end{equation}
For $b$ in the domain of $\mathcal A$ and $\varphi\in C_c^\infty(\R^6)$, self-adjointness, Cauchy--Schwarz, and \eqref{eq:phaseformbound} imply
\[
\begin{aligned}
\bigl|\langle\lambda^{-1/2}\mathcal A b,\varphi\rangle\bigr|
&=\bigl|\langle\mathcal A^{1/2}b,
\mathcal A^{1/2}(\lambda^{-1/2}\varphi)\rangle\bigr|\\
&\leq\|\mathcal A^{1/2}b\|_{L^2}
\|\mathcal A^{1/2}(\lambda^{-1/2}\varphi)\|_{L^2}\\
&\leq2\|\mathcal A^{1/2}b\|_{L^2}
\|\sqrt\lambda\,\lambda^{-1/2}\varphi\|_{L^2}\\
&=2\|\mathcal A^{1/2}b\|_{L^2}\|\varphi\|_{L^2}.
\end{aligned}
\]
Taking the supremum over $\|\varphi\|_{L^2}=1$ and squaring proves \eqref{eq:dualformbound}. Approximation extends it to every $b\in L^2$ with $\mathcal A^{1/2}b\in L^2$, interpreting $\lambda^{-1/2}\mathcal A b$ by continuous extension.

\emph{Step 3. Comparing the free and full evolutions.}
Fix $n\geq0$. For $0\leq\theta\leq2\pi$, Duhamel's formula gives
\begin{equation}\label{eq:freefulldifference}
\mathcal U_r(\theta)g(2\pi n)-g(2\pi n+\theta)
=\int_0^\theta\mathcal U_r(\theta-s)\kappa(2\pi n+s)\mathcal A g(2\pi n+s)\dd s.
\end{equation}
Evaluating \eqref{eq:freefulldifference} at $\Phi_\theta^rz$ and using $(\mathcal U_r(\theta-s)u)(\Phi_\theta^rz)=u(\Phi_s^rz)$, we obtain by weighted Cauchy--Schwarz and \eqref{eq:averagedfrequencybound}
\[
\begin{aligned}
&|g(2\pi n,z)-g(2\pi n+\theta,\Phi_\theta^rz)|^2\\
&\quad\leq\kappa_+^2\left(\int_0^\theta\lambda(\Phi_s^rz)\dd s\right)
\int_0^\theta\frac{|\mathcal A g(2\pi n+s,\Phi_s^rz)|^2}{\lambda(\Phi_s^rz)}\dd s\\
&\quad\leq2\pi\Lambda\kappa_+^2
\int_0^{2\pi}\frac{|\mathcal A g(2\pi n+s,\Phi_s^rz)|^2}{\lambda(\Phi_s^rz)}\dd s.
\end{aligned}
\]
First, integrate in $z$. Measure preservation and \eqref{eq:dualformbound} give, uniformly in $\theta$,
\[
\begin{aligned}
&\|\mathcal U_r(\theta)g(2\pi n)-g(2\pi n+\theta)\|_{L^2}^2\\
&\quad\leq2\pi\Lambda\kappa_+^2\int_0^{2\pi}
\|\lambda^{-1/2}\mathcal A g(2\pi n+s)\|_{L^2}^2\dd s\\
&\quad\leq8\pi\Lambda\kappa_+^2
\int_{2\pi n}^{2\pi(n+1)}\|\mathcal A^{1/2}g(s)\|_{L^2}^2\dd s.
\end{aligned}
\]
Second, multiplying the same pointwise bound by $\lambda(\Phi_\theta^rz)$ and integrating in $z$ and $\theta$, we obtain
\[
\begin{aligned}
&\int_0^{2\pi}\|\sqrt\lambda\{
\mathcal U_r(\theta)g(2\pi n)-g(2\pi n+\theta)\}\|_{L^2}^2\dd\theta\\
&\quad=\int_{\R^6}\int_0^{2\pi}\lambda(\Phi_\theta^rz)
|g(2\pi n,z)-g(2\pi n+\theta,\Phi_\theta^rz)|^2\dd\theta\dd z\\
&\quad\leq2\pi\Lambda\kappa_+^2\int_{\R^6}
\left(\int_0^{2\pi}\lambda(\Phi_\theta^rz)\dd\theta\right)
\left(\int_0^{2\pi}
\frac{|\mathcal A g(2\pi n+s,\Phi_s^rz)|^2}{\lambda(\Phi_s^rz)}\dd s\right)\dd z\\
&\quad\leq(2\pi\Lambda)^2\kappa_+^2\int_0^{2\pi}
\|\lambda^{-1/2}\mathcal A g(2\pi n+s)\|_{L^2}^2\dd s\\
&\quad\leq4(2\pi\Lambda)^2\kappa_+^2
\int_{2\pi n}^{2\pi(n+1)}\|\mathcal A^{1/2}g(s)\|_{L^2}^2\dd s.
\end{aligned}
\]
Here the additional time integration costs at most $2\pi\Lambda$, by \eqref{eq:averagedfrequencybound}. Combining the estimates, we obtain
\begin{equation}\label{eq:differenceenergy}
\begin{aligned}
&\sup_{0\leq\theta\leq2\pi}
\|\mathcal U_r(\theta)g(2\pi n)-g(2\pi n+\theta)\|_{L^2}^2\\
&\quad+\int_0^{2\pi}\|\sqrt\lambda\{
\mathcal U_r(\theta)g(2\pi n)-g(2\pi n+\theta)\}\|_{L^2}^2\dd\theta\\
&\qquad\leq C\int_{2\pi n}^{2\pi(n+1)}\|\mathcal A^{1/2}g(s)\|_{L^2}^2\dd s.
\end{aligned}
\end{equation}

\emph{Step 4. The two weighted estimates.}
We write
\[
\mathcal U_r(\theta)g(2\pi n)
=g(2\pi n+\theta)
+\bigl[\mathcal U_r(\theta)g(2\pi n)-g(2\pi n+\theta)\bigr].
\]
Then by \eqref{eq:phaseformbound} and \eqref{eq:differenceenergy}, we obtain
\[
\begin{aligned}
\int_0^{2\pi}\|\mathcal A^{1/2}\mathcal U_r(\theta)g(2\pi n)\|_{L^2}^2\dd\theta
&\leq2\int_{2\pi n}^{2\pi(n+1)}\|\mathcal A^{1/2}g(s)\|_{L^2}^2\dd s\\
&\quad+8\int_0^{2\pi}\|\sqrt\lambda\{
\mathcal U_r(\theta)g(2\pi n)-g(2\pi n+\theta)\}\|_{L^2}^2\dd\theta\\
&\leq C\int_{2\pi n}^{2\pi(n+1)}\|\mathcal A^{1/2}g(s)\|_{L^2}^2\dd s.
\end{aligned}
\]
Since $g(2\pi n)\perp\mathscr N_r$, Proposition~\ref{prop:freeobservation} and \eqref{eq:periodenergyloss} give
\[
\begin{aligned}
c_*\|\sqrt{\mathfrak w_r}\,g(2\pi n)\|_{L^2}^2
&\leq\int_0^{2\pi}\|\mathcal A^{1/2}\mathcal U_r(\theta)g(2\pi n)\|_{L^2}^2\dd\theta
\leq\frac{C}{2\kappa_-}d_n.
\end{aligned}
\]
This proves
\begin{equation}\label{eq:fullcoercivityconstant}
d_n\geq c\|\sqrt{\mathfrak w_r}\,g(2\pi n)\|_{L^2}^2.
\end{equation}
Finally, invariance of $\mathfrak w_r$ gives
\[
\|\sqrt{\mathfrak w_r}\,\mathcal U_r(\theta)g(2\pi n)\|_{L^2}^2
=\|\sqrt{\mathfrak w_r}\,g(2\pi n)\|_{L^2}^2.
\]
Using the same decomposition and $\mathfrak w_r\leq\Lambda$, then \eqref{eq:differenceenergy}, \eqref{eq:periodenergyloss}, and \eqref{eq:fullcoercivityconstant}, we obtain
\[
\begin{aligned}
\int_0^{2\pi}\|\sqrt{\mathfrak w_r}\,g(2\pi n+\theta)\|_{L^2}^2\dd\theta
&\leq4\pi\|\sqrt{\mathfrak w_r}\,g(2\pi n)\|_{L^2}^2\\
&\quad+4\pi\Lambda\sup_{0\leq\theta\leq2\pi}
\|g(2\pi n+\theta)-\mathcal U_r(\theta)g(2\pi n)\|_{L^2}^2\\
&\leq Cd_n.
\end{aligned}
\]
This completes the proof of \eqref{eq:fullperiodestimates}.
\end{proof}

\section{Linear decay}\label{sec:linearproof}
 In this section, we use the dissipation estimates to prove algebraic decay in $X_a$ for the linearized evolution.  By \eqref{eq:conjugatedoperatorsintro}, the operators $K_0,K_a$ satisfy, for $1/2<a<1$,
\begin{equation}\label{eq:conjugatedK}
\begin{aligned}
K_au&=e^{a|v|^2/2}K(e^{-a|\cdot|^2/2}u)\\
&=e^{(2a-1)|v|^2/4}K_0(e^{-(2a-1)|\cdot|^2/4}u).
\end{aligned}
\end{equation}
For notational convenience, we relabel the normalized time $\tau$ as $t$. Accordingly, the weighted equation from \eqref{eq:weightedlinearequationsintro} takes the form
\begin{equation}\label{eq:weightedequation}
\pa_th=T_rh-\kappa(t)\lambda h+\kappa(t)\rho K_a h.
\end{equation}
Working with $h=w_af$, we establish the following proposition, which is an equivalent weighted form of Theorem~\ref{thm:linear}.
\begin{prop}\label{prop:weightedlineardecay}
Assume \eqref{eq:kernelassumptions}, fix $r\in[0,1)$, $1/2<a<1$, and $0<\sigma<1$. Let $f_0\in X_{a,r}^0$, where $X_{a,r}^0$ is defined in \eqref{eq:Xa}, and set $h_0=w_af_0$. If $\|\mathfrak{w}_r^{-\sigma}h_0\|_{L^\infty}<\infty$, the characteristic mild solution of \eqref{eq:weightedequation} with initial value $h_0$ satisfies
\begin{equation}\label{eq:weightedlineargoal}
\|h(t)\|_{L^\infty}
\leq C(1+t)^{-\sigma}\|\mathfrak{w}_r^{-\sigma}h_0\|_{L^\infty},
\qquad t\geq0.
\end{equation}
The constant depends only on $r,a,\sigma,\kappa_-,\kappa_+,\gamma,b_*,b^*$. Here $w_a$ is the Gaussian weight in \eqref{eq:Xa}, $\mathfrak{w}_r$ is the orbit average in \eqref{eq:generatorclock}, and $\mathcal S^0_{r,\kappa}$ is the damped evolution in \eqref{eq:dampedtransport}. The initial moment condition is
\[
\int_{\R^6}w_a^{-1}h_0p\dd x\dd v=0
\qquad(p\in\mathscr P_r),
\]
with $\mathscr P_r$ defined in \eqref{eq:twistedmoments}.
\end{prop}
To prove this, we use the damped transport evolution $\mathcal S^0_{r,\kappa}$ from \eqref{eq:backwarddamping}--\eqref{eq:dampedtransport} to absorb the loss term of \eqref{eq:weightedequation}. Duhamel's formula then reads
\begin{equation}\label{eq:firstDuhamel}
\begin{aligned}
h(t,z)={}&\underbrace{D_\kappa(t,0;z)h_0(\Phi_{-t}^r z)}_{\text{initial-data term}}\\
&+\underbrace{\int_0^tD_\kappa(t,s;z)\kappa(s)\rho(x_s)
[K_ah(s,x_s,\cdot)](v_s)\dd s}_{\text{time-integral term}},
\end{aligned}
\end{equation}
where $(x_s,v_s)=\Phi_{s-t}^rz$. In operator notation the same identity is
\[
\begin{aligned}
h(t)={}\underbrace{\mathcal S^0_{r,\kappa}(t,0)h_0}_{\text{initial-data term}}+\underbrace{\int_0^t\mathcal S^0_{r,\kappa}(t,s)\kappa(s)\rho K_ah(s)\dd s}_{\text{time-integral term}}.
\end{aligned}
\]

We first construct the solution of \eqref{eq:firstDuhamel} on any finite interval $[0,T]$. By \eqref{eq:dampedtransport}, $0<D_\kappa\leq1$ and $\Phi_{s-t}^r$ preserves Lebesgue measure. Thus
\[
\|\mathcal S^0_{r,\kappa}(t,s)u\|_{L^\infty}\leq\|u\|_{L^\infty},
\qquad
\|\rho K_au\|_{L^\infty}\leq C_a\|u\|_{L^\infty},
\]
where the second bound follows from \eqref{eq:integraloperatorbounded} and $\rho\in L^\infty_x$. Starting with the initial-data term, define the successive terms of the Picard series by
\[
\begin{aligned}
h^{(0)}(t)&=\mathcal S^0_{r,\kappa}(t,0)h_0,\\
h^{(j+1)}(t)&=\int_0^t\mathcal S^0_{r,\kappa}(t,s)
                  \kappa(s)\rho K_a h^{(j)}(s)\dd s,\qquad j\geq0.
\end{aligned}
\]
Here and below the integrals are taken along characteristics as in \eqref{eq:firstDuhamel}. For each $t$, the preceding bounds give
\[
\|h^{(j+1)}(t)\|_{L^\infty}
\leq C_a\kappa_+\int_0^t\|h^{(j)}(s)\|_{L^\infty}\dd s,
\qquad
\|h^{(j)}(t)\|_{L^\infty}
\leq\frac{(C_a\kappa_+t)^j}{j!}\|h_0\|_{L^\infty},
\]
where the second inequality follows by induction. Hence $\sum_{j\geq0}h^{(j)}(t)$ converges in $L^\infty$ uniformly for $0\leq t\leq T$. Its sum $h$ satisfies \eqref{eq:firstDuhamel} and
\[
\sup_{0\leq t\leq T}\|h(t)\|_{L^\infty}
\leq e^{C_a\kappa_+T}\|h_0\|_{L^\infty}.
\]
For two solutions with the same initial datum, we subtract their representations in \eqref{eq:firstDuhamel}. Gronwall's inequality gives uniqueness among solutions bounded in $L^\infty$ on each finite time interval.

We next identify this solution with the one used in Lemma~\ref{lem:fullobservation}. By \eqref{eq:threevariables},
\[
g(t)=(2\pi)^{3/2}e^{-(2a-1)\mathcal E/4}h(t)
     =\mathcal M^{-1/2}f(t),\qquad f(t)=w_a^{-1}h(t).
\]
Since $a>1/2$, the Gaussian multiplier belongs to $L^2(\R^6)$, so multiplication by it takes the above series into a uniformly convergent series in $L^2$. It commutes with $\mathcal S^0_{r,\kappa}(t,s)$ by conservation of $\mathcal E$ along the flow. Moreover, \eqref{eq:conjugatedK} gives
\[
e^{-(2a-1)\mathcal E/4}K_a u
=K_0\bigl(e^{-(2a-1)\mathcal E/4}u\bigr).
\]
Thus, term by term, we recover the $L^2$ iteration in Step~1 of the proof of Lemma~\ref{lem:fullobservation}, with $g_0=\mathcal M^{-1/2}f_0$. In particular, $g\in C([0,T];L^2)$ satisfies the energy identity \eqref{eq:naturalenergyidentity}. Since $g_0\perp\mathscr N_r$ by \eqref{eq:zeromoments}, the dissipation estimates \eqref{eq:fullperiodestimates} apply to this same solution.

We now estimate the two terms in \eqref{eq:firstDuhamel} separately, keeping $r,a,\sigma$ and the bounds on $\kappa$ as in Proposition~\ref{prop:weightedlineardecay}.

\subsection{The initial-data term}\label{subsec:firstduhamelterm} 
We first use periodicity to estimate the initial-data term in \eqref{eq:firstDuhamel}.
\begin{lem}\label{lem:firstduhamelterm}
 For every $\sigma\geq0$ and every $h_0$ with $\mathfrak{w}_r^{-\sigma}h_0\in L^\infty$, one has
\begin{equation}\label{eq:freedecay}
\|\mathcal S^0_{r,\kappa}(t,s)h_0\|_{L^\infty}
\leq C_{\sigma,\kappa_-,\Lambda}(1+t-s)^{-\sigma}\|\mathfrak{w}_r^{-\sigma}h_0\|_{L^\infty}.
\end{equation}
The estimate holds for $t\geq s\geq0$. The constant $C_{\sigma,\kappa_-,\Lambda}$ depends only on $\sigma,\kappa_-,\Lambda$ and is independent of $s,t$ and $h_0$. In particular, taking $s=0$ bounds the first term of \eqref{eq:firstDuhamel} by the right-hand side of \eqref{eq:weightedlineargoal}.
\end{lem}

\begin{proof}
By \eqref{eq:backwarddamping} and \eqref{eq:dampedtransport}, the left-hand side of \eqref{eq:freedecay} is
\[
\begin{aligned}
\|\mathcal S^0_{r,\kappa}(t,s)h_0\|_{L^\infty}
&=\operatorname*{\,sup}_{z\in\R^6}
D_\kappa(t,s;z)|h_0(\Phi_{s-t}^rz)|\\
&=\operatorname*{\,sup}_{z\in\R^6}
\exp\left\{-\int_s^t\kappa(\ell)\lambda(\Phi_{\ell-t}^rz)\dd\ell\right\}
|h_0(\Phi_{s-t}^rz)|.
\end{aligned}
\]
To estimate the damping, write $t-s=2\pi j+\theta$, with $j\geq0$ an integer and $0\leq\theta<2\pi$. By periodicity and $0<\mathfrak{w}_r(z)\leq\Lambda$, we have
\begin{equation}\label{eq:periodicfrequencyintegral}
\begin{aligned}
\int_s^t\lambda(\Phi_{\ell-t}^rz)\,\dd\ell
&\geq\int_s^{s+2\pi j}\lambda(\Phi_{\ell-t}^rz)\,\dd\ell
=2\pi j\mathfrak{w}_r(z)\\
&=(t-s-\theta)\mathfrak{w}_r(z)
\geq(t-s)\mathfrak{w}_r(z)-2\pi\Lambda.
\end{aligned}
\end{equation}
Since $\kappa\geq\kappa_-$, this proves
\begin{equation*}
D_\kappa(t,s;z)\leq e^{2\pi\kappa_-\Lambda}e^{-\kappa_-(t-s)\mathfrak{w}_r(z)}.
\end{equation*}
 For $0<u\leq\Lambda$ and $\tau\geq1$, setting $y=\tau u$, we obtain
\[
u^\sigma e^{-\kappa_-\tau u}
=\tau^{-\sigma}y^\sigma e^{-\kappa_-y}
\leq C_{\sigma,\kappa_-,\Lambda}\tau^{-\sigma}.
\]
For $0\leq\tau\leq1$, we use boundedness of $u$ to obtain the same estimate with $(1+\tau)^{-\sigma}$. Thus we have 
\begin{equation}\label{eq:dampingbound}
	D_\kappa(t,s;z)\leq C_{\sigma,\kappa_-,\Lambda}\mathfrak{w}_r(z)^{-\sigma}(1+t-s)^{-\sigma},
\end{equation}

On the other hand, along the flow, we have
\[
\begin{aligned}
|h_0(\Phi_{s-t}^rz)|
&=\mathfrak{w}_r(\Phi_{s-t}^rz)^\sigma
\bigl|(\mathfrak{w}_r^{-\sigma}h_0)(\Phi_{s-t}^rz)\bigr|\\
&\leq\mathfrak{w}_r(\Phi_{s-t}^rz)^\sigma
\|\mathfrak{w}_r^{-\sigma}h_0\|_{L^\infty}\\
&=\mathfrak{w}_r(z)^\sigma\|\mathfrak{w}_r^{-\sigma}h_0\|_{L^\infty},
\end{aligned}
\]
where the last equality uses $\mathfrak{w}_r(\Phi_{s-t}^rz)=\mathfrak{w}_r(z)$. Combining this with \eqref{eq:dampingbound}, we obtain \eqref{eq:freedecay}.
\end{proof}

\subsection{The time-integral term}\label{subsec:timeintegralterm}
We now treat the time-integral term,
\begin{equation}\label{eq:duhameltimeintegral}
\int_0^t\mathcal S^0_{r,\kappa}(t,s)\kappa(s)\rho K_ah(s)\dd s.
\end{equation}
To control this integral, we use the local energy estimates from Section~\ref{sec:observation} and obtain the following bound.

\begin{lem}\label{lem:timeintegralterm}
Recall that $f(t)=\mathcal S_{r,\kappa}(t,0)f_0$ is the solution of the linearized equation \eqref{eq:coefficientlinear} with initial datum $f_0$. By \eqref{eq:proofvariables}, the relations between $f,g,h$ are
\[
\begin{aligned}
f(t)&=w_a^{-1}h(t)=\sqrt{\mathcal M}\,g(t),\\
g(t)&=\mathcal M^{-1/2}f(t)
=(2\pi)^{3/2}e^{-(2a-1)\mathcal E/4}h(t).
\end{aligned}
\]
For every $\eta>0$, there exist $E_\eta<\infty$ and $C_\eta<\infty$, independent of $T$, such that, for every $T>0$,
\begin{equation}\label{eq:timeintegralbound}
\begin{aligned}
&\sup_{0\leq t\leq T}(1+t)^\sigma
\left\|\int_0^t\mathcal S^0_{r,\kappa}(t,s)
\kappa(s)\rho K_ah(s)\dd s\right\|_{L^\infty}\\
&\qquad\leq C_\eta\|\mathfrak{w}_r^{-\sigma}f_0\|_{X_a}
+\eta \sup_{0\leq s\leq T}(1+s)^\sigma\|h(s)\|_{L^\infty}\\
&\qquad\quad+C_\eta \left(\int_0^{T}(1+s)^{2\sigma}\|\mathbf1_{\{\mathcal E\leq E_\eta\}}g(s)\|_{L^2}^2\,\dd s\right)^{1/2}.
\end{aligned}
\end{equation}
\end{lem}

\iffalse Since $h_0=w_af_0$, the initial data satisfy
\[
\|\mathfrak{w}_r^{-\sigma}f_0\|_{X_a}=\|\mathfrak{w}_r^{-\sigma}h_0\|_{L^\infty}.
\]
The local energy term uses the natural energy formulation $g$. Its Gaussian weight can be written explicitly as
\[
\begin{aligned}
&\int_0^T(1+s)^{2\sigma}\|\mathbf1_{\{\mathcal E\leq R\}}g(s)\|_{L^2}^2\,\dd s\\
&\quad=\int_0^T(1+s)^{2\sigma}\int_{\{\mathcal E\leq R\}}
\frac{|f(s,x,v)|^2}{\mathcal M(x,v)}\,\dd x\dd v\dd s\\
&\quad=(2\pi)^3\int_0^T(1+s)^{2\sigma}\int_{\{\mathcal E\leq R\}}
e^{-(a-1/2)\mathcal E}|h(s,x,v)|^2\,\dd x\dd v\dd s.
\end{aligned}
\]

The initial-data term on the right of \eqref{eq:timeintegralbound} arises when Duhamel's formula is applied a second time inside the collision integral. The small coefficient $\eta$ comes from the discarded parts of the collision kernel and short neighborhoods of the focusing times. The remaining part is controlled by the local $L^2$ norm of $g$. We prove these assertions below, beginning with the convolution and kernel estimates needed to make the discarded contribution small.

On a fixed energy ball the conversion between $h$ and $g$ is explicit: since $a>1/2$,
\[
\begin{aligned}
\|\mathbf1_{\{\mathcal E\leq R\}}h\|_{L^2}
&\leq(2\pi)^{-3/2}e^{(2a-1)R/4}
\|\mathbf1_{\{\mathcal E\leq R\}}g\|_{L^2},\\
\|\mathbf1_{\{\mathcal E\leq R\}}g\|_{L^2}
&\leq(2\pi)^{3/2}
\|\mathbf1_{\{\mathcal E\leq R\}}h\|_{L^2}.
\end{aligned}
\]
These comparisons explain how the local $L^2$ norm of $g$ enters the estimate of the time-integral term.
\fi

We first establish the periodic convolution estimate needed to control small remainders.

\begin{lem}\label{lem:volterra}
Let $\lambda_0,b$ be nonnegative $2\pi$-periodic functions, with
$(2\pi)^{-1}\int_0^{2\pi}\lambda_0\leq\Lambda$, $\omega_0=(2\pi)^{-1}\int_0^{2\pi}\lambda_0>0$, and
$(2\pi)^{-1}\int_0^{2\pi}b\leq\eta\omega_0$. If $c_0>0$ and $0<\sigma<1$, then
\begin{equation}\label{eq:periodicvolterra}
\int_0^t\exp\left(-c_0\int_s^t\lambda_0(r)\dd r\right)
b(s)(1+s)^{-\sigma}\dd s
\leq C\eta(1+t)^{-\sigma}.
\end{equation}
The constant depends only on $c_0,\sigma,\Lambda$ and is uniform in $\omega_0$.
\end{lem}

\begin{proof}
As in \eqref{eq:periodicfrequencyintegral}, we use periodicity and nonnegativity to obtain, for $0\leq s\leq t$,
\[
\int_s^t\lambda_0(r)\dd r
\geq\omega_0(t-s)-2\pi\Lambda,
\qquad
\int_J b(s)\dd s\leq2\pi\eta\omega_0
\]
for every interval $J$ of length at most $2\pi$. Hence
\[
\exp\left(-c_0\int_s^t\lambda_0(r)\dd r\right)
\leq C e^{-c_0\omega_0(t-s)}.
\]
We split the time integral at $t/2$. On $[t/2,t]$, we have $(1+s)^{-\sigma}\leq2^\sigma(1+t)^{-\sigma}$. Intersect this interval with $[t-2\pi(j+1),t-2\pi j]$, $j\geq0$. On each nonempty intersection, $t-s\geq2\pi j$, while the integral of $b$ is at most $2\pi\eta\omega_0$. Consequently,
\[
\begin{aligned}
&\int_{t/2}^t e^{-c_0\omega_0(t-s)}b(s)(1+s)^{-\sigma}\dd s\\
&\quad\leq2^\sigma(1+t)^{-\sigma}
\sum_{j=0}^{\infty}e^{-2\pi c_0j\omega_0}
\int_{[t/2,t]\cap[t-2\pi(j+1),t-2\pi j]}b(s)\dd s\\
&\quad\leq2^{\sigma+1}\pi\eta\omega_0(1+t)^{-\sigma}
\sum_{j=0}^{\infty}e^{-2\pi c_0j\omega_0}\\
&\quad=2^\sigma\eta(1+t)^{-\sigma}
\frac{2\pi\omega_0}{1-e^{-2\pi c_0\omega_0}}
\leq C\eta(1+t)^{-\sigma}.
\end{aligned}
\]
The last bound is uniform in $\omega_0$: using $1-e^{-x}\geq x/(1+x)$ for $x>0$, we have
\[
\frac{2\pi\omega_0}{1-e^{-2\pi c_0\omega_0}}
\leq c_0^{-1}+2\pi\omega_0
\leq c_0^{-1}+2\pi\Lambda.
\]

On $[0,t/2]$, we have $t-s\geq t/2$. Intersecting this interval with $[2\pi j,2\pi(j+1)]$, the weight is at most $(1+2\pi j)^{-\sigma}$ and the integral of $b$ is again at most $2\pi\eta\omega_0$. Thus
\[
\begin{aligned}
&\int_0^{t/2}e^{-c_0\omega_0(t-s)}b(s)(1+s)^{-\sigma}\dd s\\
&\quad\leq2\pi\eta\omega_0e^{-c_0\omega_0t/2}
\sum_{j=0}^{\lfloor t/(4\pi)\rfloor}(1+2\pi j)^{-\sigma}.
\end{aligned}
\]
Since the summand is decreasing and $0<\sigma<1$, we have
\[
\begin{aligned}
\sum_{j=0}^{\lfloor t/(4\pi)\rfloor}(1+2\pi j)^{-\sigma}
&\leq1+\frac1{2\pi}\int_0^{t/2}(1+s)^{-\sigma}\dd s\\
&=1+\frac{(1+t/2)^{1-\sigma}-1}{2\pi(1-\sigma)}
\leq C_\sigma(1+t)^{1-\sigma}.
\end{aligned}
\]
It follows that
\[
\begin{aligned}
&\int_0^{t/2}e^{-c_0\omega_0(t-s)}b(s)(1+s)^{-\sigma}\dd s\\
&\quad\leq C\eta(1+t)^{-\sigma}
\bigl[\omega_0(1+t)e^{-c_0\omega_0t/2}\bigr]
\leq C\eta(1+t)^{-\sigma},
\end{aligned}
\]
where the last step uses
\[
\omega_0(1+t)e^{-c_0\omega_0t/2}
\leq\Lambda
+(\omega_0t)e^{-c_0\omega_0t/2}
\leq C_{\Lambda,c_0}.
\]
Combining the two bounds proves \eqref{eq:periodicvolterra}. 
\end{proof}

With this convolution bound available, we use Lemma~\ref{lem:velocitykernels} to split \eqref{eq:duhameltimeintegral} into three terms. For every $\varepsilon_1>0$, choose $K_{a,N}$ with bounded kernel supported in $|v|,|u|\leq N$ such that
\[
|(K_a-K_{a,N})u(v)|\leq\varepsilon_1\nu(v)\|u\|_{L^\infty_v}.
\]
Choose $0\leq\chi_R\leq1$ smooth, with $\chi_R=1$ on $|x|\leq R$ and $\chi_R=0$ on $|x|\geq2R$. We use the decomposition
\begin{equation}\label{eq:threesplit}
\rho K_a=\rho(K_a-K_{a,N})
+\rho(1-\chi_R)K_{a,N}+\rho\chi_RK_{a,N}
\end{equation}
to obtain
\begin{equation}\label{eq:duhamelthreesplit}
\begin{aligned}
&\int_0^t\mathcal S^0_{r,\kappa}(t,s)\kappa(s)\rho K_ah(s)\dd s\\
&\quad=\int_0^t\mathcal S^0_{r,\kappa}(t,s)\kappa(s)\rho(K_a-K_{a,N})h(s)\dd s\\
&\qquad+\int_0^t\mathcal S^0_{r,\kappa}(t,s)\kappa(s)\rho(1-\chi_R)K_{a,N}h(s)\dd s\\
&\qquad+\int_0^t\mathcal S^0_{r,\kappa}(t,s)\kappa(s)\rho\chi_RK_{a,N}h(s)\dd s.
\end{aligned}
\end{equation}
With the cutoff parameters to be chosen below for each $\eta>0$, set
\begin{equation}\label{eq:compactdecomposition}
\begin{aligned}
\mathcal R_\eta&=\rho(K_a-K_{a,N})+\rho(1-\chi_R)K_{a,N},\\
\mathcal K_\eta&=\rho\chi_RK_{a,N},\qquad
\rho K_a=\mathcal R_\eta+\mathcal K_\eta.
\end{aligned}
\end{equation}
We first estimate the contribution of $\mathcal R_\eta$ and then use local energy to control that of $\mathcal K_\eta$.
\begin{lem}\label{lem:smallkernelremainder}
For every $\eta>0$, the velocity approximation and the spatial cutoff in \eqref{eq:threesplit} can be chosen so that the operators in \eqref{eq:compactdecomposition} satisfy, for every $T>0$,
\begin{equation}\label{eq:remaindersmall}
\begin{aligned}
&\sup_{0\leq t\leq T}(1+t)^\sigma
\left\|\int_0^t\mathcal S^0_{r,\kappa}(t,s)\kappa(s)\mathcal R_\eta h(s)\dd s\right\|_{L^\infty}\\
&\quad\leq\eta\sup_{0\leq s\leq T}(1+s)^\sigma\|h(s)\|_{L^\infty}.
\end{aligned}
\end{equation}
%The retained operator $\mathcal K_\eta$ has a bounded kernel supported in a fixed compact set of $(x,v,u)$. %The velocity approximation is chosen first and the spatial cutoff afterwards; both choices are independent of $T$.
\end{lem}

\begin{proof}
By \eqref{eq:velocityLinftyapprox} and \eqref{eq:truncatedvelocitykernelbound}, we have
\[
|\mathcal R_\eta h(x,v)|\leq b_{N,R}(x,v)\|h\|_{L^\infty},\qquad
b_{N,R}=\varepsilon_1\lambda+C_{N,\varepsilon_1,\delta}\rho(x)\mathbf1_{\{|x|>R,\ |v|\leq N\}}.
\]
Averaging along the flow and using Lemma~\ref{lem:spatialtail} and the definition of $\mathfrak{w}_r$, we find
\[
\frac1{2\pi}\int_0^{2\pi} b_{N,R}(\Phi_s^r z)\dd s
\leq(\varepsilon_1+C_{N,\varepsilon_1,\delta}\varepsilon_R)\mathfrak{w}_r(z),\qquad \varepsilon_R\longrightarrow0
\quad(R\to\infty).
\]
Using the representation \eqref{eq:dampedtransport} and $D_\kappa>0$, we obtain, for $0\leq t\leq T$,
\[
\begin{aligned}
&\left|\left[
\int_0^t\mathcal S^0_{r,\kappa}(t,s)
\kappa(s)\mathcal R_\eta h(s)\,\dd s\right](z)\right|\\
&\quad\leq
\int_0^t\kappa(s)D_\kappa(t,s;z)
\bigl|(\mathcal R_\eta h(s))(\Phi_{s-t}^rz)\bigr|\,\dd s\\
&\quad\leq
\kappa_+\int_0^tD_\kappa(t,s;z)
b_{N,R}(\Phi_{s-t}^rz)\,\|h(s)\|_{L^\infty}\,\dd s\\
&\quad\leq
\kappa_+\Bigl[\sup_{0\leq s\leq T}(1+s)^\sigma\|h(s)\|_{L^\infty}\Bigr]\int_0^tD_\kappa(t,s;z)
b_{N,R}(\Phi_{s-t}^rz)(1+s)^{-\sigma}\,\dd s.
\end{aligned}
\]

Since $\kappa\geq\kappa_-$ and $\lambda\geq0$, the damping also satisfies
\[
D_\kappa(t,s;z)
\leq
\exp\left[-\kappa_-\int_s^t
\lambda(\Phi_{\ell-t}^rz)\,\dd\ell\right].
\]
We may now apply Lemma~\ref{lem:volterra}, through \eqref{eq:periodicvolterra}, at each terminal point $(t,z)$ with
\[
\lambda_0(\ell)=\lambda(\Phi_{\ell-t}^rz),
\qquad
b(s)=b_{N,R}(\Phi_{s-t}^rz),
\qquad
c_0=\kappa_-.
\]
Both functions are $2\pi$-periodic. The average of $\lambda_0$ is $\omega_0=\mathfrak{w}_r(z)\leq\Lambda$, while the preceding orbit-average bound gives
\[
\frac1{2\pi}\int_0^{2\pi} b(s)\,\dd s
\leq(\varepsilon_1+C_{N,\varepsilon_1,\delta}\varepsilon_R)\mathfrak{w}_r(z).
\]
Thus the small parameter is $\varepsilon_1+C_{N,\varepsilon_1,\delta}\varepsilon_R$, and we have
\[
\begin{aligned}
&\left|\left[
\int_0^t\mathcal S^0_{r,\kappa}(t,s)
\kappa(s)\mathcal R_\eta h(s)\,\dd s\right](z)\right|\\
&\qquad\leq
C\kappa_+(\varepsilon_1+C_{N,\varepsilon_1,\delta}\varepsilon_R)\Bigl[\sup_{0\leq s\leq T}(1+s)^\sigma\|h(s)\|_{L^\infty}\Bigr](1+t)^{-\sigma}.
\end{aligned}
\]
Multiplying by $(1+t)^\sigma$, and then taking the supremum in $z$ and over $0\leq t\leq T$, we obtain
\[
\begin{aligned}
&\sup_{t\leq T}(1+t)^\sigma
\left\|\int_0^t\mathcal S^0_{r,\kappa}(t,s)
\kappa(s)\mathcal R_\eta h(s)\,\dd s\right\|_{L^\infty}\\
&\qquad\leq C\kappa_+(\varepsilon_1+C_{N,\varepsilon_1,\delta}\varepsilon_R)\Bigl[\sup_{0\leq s\leq T}(1+s)^\sigma\|h(s)\|_{L^\infty}\Bigr].
\end{aligned}
\]
Finally, choose $\varepsilon_1$ so that $C\kappa_+\varepsilon_1\leq\eta/2$ and fix the corresponding velocity approximation, hence $N,\delta$ and $C_{N,\varepsilon_1,\delta}$. We then choose $R$ so that $C\kappa_+C_{N,\varepsilon_1,\delta}\varepsilon_R\leq\eta/2$. This proves \eqref{eq:remaindersmall}.
\end{proof}

To estimate the third term in \eqref{eq:duhamelthreesplit}, we apply Duhamel's formula once more.
\begin{lem}\label{lem:retainedkernelterm}
Let $g,h$ be as in Lemma~\ref{lem:timeintegralterm}. Fix $\eta>0$ and let $\mathcal K_\eta$ be as in \eqref{eq:compactdecomposition}. There exist $E_\eta<\infty$ and $C_\eta<\infty$, independent of $T$, such that, for every $T>0$,
\begin{equation}\label{eq:retainedkernelbound}
\begin{aligned}
&\sup_{0\leq t\leq T}(1+t)^\sigma
\left\|\int_0^t\mathcal S^0_{r,\kappa}(t,s)\kappa(s)\mathcal K_\eta h(s)\dd s\right\|_{L^\infty}\\
&\quad\leq C_\eta\|\mathfrak{w}_r^{-\sigma}f_0\|_{X_a}
+\eta\sup_{0\leq s\leq T}(1+s)^\sigma\|h(s)\|_{L^\infty}\\
&\qquad+C_\eta\left(\int_0^T(1+s)^{2\sigma}
\|\mathbf1_{\{\mathcal E\leq E_\eta\}}g(s)\|_{L^2}^2\dd s\right)^{1/2}.
\end{aligned}
\end{equation}
\end{lem}

\begin{proof}
	Fix $\mathcal K_\eta$ and choose $N_1$ so that its bounded kernel is supported in $|x|,|v|,|u|\leq N_1$. Constants below include dependence on the fixed parameters $N,R,\varepsilon_1,\delta$ of $\mathcal K_\eta$. For $(x_s,v_s)=\Phi_{s-t}^rz$, the kernel bound gives
	\begin{equation}\label{eq:localizedkernelstart}
	\begin{aligned}
		&\left|\left[\int_0^t\mathcal S^0_{r,\kappa}(t,s)\kappa(s)\mathcal K_\eta h(s)\dd s\right](z)\right|\\
		&\quad\leq C\int_{\substack{0\leq s\leq t\\|x_s|,|v_s|\leq N_1}}
		D_\kappa(t,s;z)\int_{|u|\leq N_1}|h(s,x_s,u)|\dd u\dd s.
	\end{aligned}
	\end{equation}
\emph{Step 1. A second Duhamel expansion.} To recover spatial averaging, we expand $h(s,x_s,u)$ once more along the characteristic through $(x_s,u)$. Write
$(Y_\ell,W_\ell)=\Phi_{\ell-s}^r(x_s,u)$. By \eqref{eq:rflow},
\begin{equation}\label{eq:secondtrajectory}
\begin{aligned}
Y_\ell&=(\cos(s-\ell)I-\Rr\sin(s-\ell))x_s-\Sr u\sin(s-\ell),\\
W_\ell&=\Sr x_s\sin(s-\ell)+(\cos(s-\ell)I+\Rr\sin(s-\ell))u.
\end{aligned}
\end{equation}
For $|x_s|,|v_s|,|u|\leq N_1$, both trajectories have energy at most $2N_1^2$. Hence, with
\[
\lambda_{\rm loc}=\kappa_-\min_{\mathcal E\leq2N_1^2}\lambda>0,\qquad \Lambda_{\rm loc}=\max_{\mathcal E\leq2N_1^2}\lambda<\infty,
\]
we have
$D_\kappa(t,s;z)\leq e^{-\lambda_{\rm loc}(t-s)}$ and
$D_\kappa(s,\ell;(x_s,u))\leq e^{-\lambda_{\rm loc}(s-\ell)}$.

By \eqref{eq:firstDuhamel},
\[
\begin{aligned}
h(s,x_s,u)
={}&D_\kappa(s,0;(x_s,u))h_0(\Phi_{-s}^r(x_s,u))\\
&+\int_0^sD_\kappa(s,\ell;(x_s,u))\kappa(\ell)\rho(Y_\ell)
[K_ah(\ell,Y_\ell,\cdot)](W_\ell)\dd\ell.
\end{aligned}
\]
Given $\varepsilon_2>0$, choose $K_{a,N_2}$ by Lemma~\ref{lem:velocitykernels}. Its kernel is bounded and supported in $|v|,|u'|\leq N_2$. With the diagonal cutoff $\delta_2$ and the relative-speed cutoff chosen in terms of $\varepsilon_2$, we have
\[
K_a=(K_a-K_{a,N_2})+K_{a,N_2},\qquad
|(K_a-K_{a,N_2})\varphi(v)|\leq\varepsilon_2\nu(v)\|\varphi\|_{L^\infty_v}.
\]
Insert the decomposition of $K_a$ into Duhamel's formula for $h(s,x_s,u)$. Substitution into \eqref{eq:localizedkernelstart} gives
\begin{equation}\label{eq:doublecollision}
\begin{aligned}
&\left|\left[\int_0^t\mathcal S^0_{r,\kappa}(t,s)\kappa(s)\mathcal K_\eta h(s)\dd s\right](z)\right|\\
&\quad\leq Ct e^{-\lambda_{\rm loc}t}\|h_0\|_{L^\infty}+C\varepsilon_2\int_0^t(t-\ell)e^{-\lambda_{\rm loc}(t-\ell)}\|h(\ell)\|_{L^\infty}\dd\ell\\
&\qquad+C_{N_2,\varepsilon_2,\delta_2}\int_{\substack{0\leq s\leq t\\|x_s|,|v_s|\leq N_1}}\int_0^s
e^{-\lambda_{\rm loc}(t-\ell)}
\int_{|u|\leq N_1}\int_{|u'|\leq N_2}
|h(\ell,Y_\ell,u')|\dd u'\dd u\dd\ell\dd s.
\end{aligned}
\end{equation}
The three terms come from $h_0$, $K_a-K_{a,N_2}$ and $K_{a,N_2}$, respectively. For the second, we used $\rho(Y_\ell)\nu(W_\ell)=\lambda(Y_\ell,W_\ell)\leq\Lambda_{\rm loc}$ along \eqref{eq:secondtrajectory} and integrated in $s$ over $[\ell,t]$. We estimate each term in the norm on the left of \eqref{eq:retainedkernelbound}.

\emph{Step 2. The first two terms.}
Since $\|h_0\|_{L^\infty}\leq\Lambda^\sigma\|\mathfrak{w}_r^{-\sigma}f_0\|_{X_a}$ and
$\sup_{t\geq0}(1+t)^\sigma t e^{-\lambda_{\rm loc}t}<\infty$, the first term of \eqref{eq:doublecollision} contributes at most
\[
C_\eta\|\mathfrak{w}_r^{-\sigma}f_0\|_{X_a}.
\]
For the second term, use
$(1+t)^\sigma\leq(1+\ell)^\sigma(1+t-\ell)^\sigma$. Its time-weighted supremum is bounded by
\[
C\varepsilon_2\left(\int_0^\infty\tau e^{-\lambda_{\rm loc}\tau}(1+\tau)^\sigma\dd\tau\right)
\sup_{0\leq s\leq T}(1+s)^\sigma\|h(s)\|_{L^\infty}.
\]
The integral is finite. Since $N_1$, $\lambda_{\rm loc}$, $\Lambda_{\rm loc}$ and the kernel of $\mathcal K_\eta$ are already fixed, we can choose $\varepsilon_2$ so that the coefficient of the supremum is at most $\eta/2$. We then fix the corresponding $K_{a,N_2}$.

\emph{Step 3. The double time integral.}
For the last term in \eqref{eq:doublecollision}, we convert the $u$-integration into a spatial integral and then use local $L^2$ control. By \eqref{eq:secondtrajectory},
\begin{equation}\label{eq:rotatingjacobian}
\left|\det\frac{\pa Y_\ell}{\pa u}\right|
=(\det\Sr)|\sin(s-\ell)|^3
=(1-r^2)|\sin(s-\ell)|^3.
\end{equation}
This change of variables degenerates at $s-\ell\in\pi\mathbb Z$, so we first remove small neighborhoods of these times.

On $|\sin(s-\ell)|<\delta_{\rm foc}$, use the supremum norm of $h$. For $0<\delta_{\rm foc}\leq1/2$,
\[
|\{s\in[\ell,t]:|\sin(s-\ell)|<\delta_{\rm foc}\}|
\leq C\delta_{\rm foc}(1+t-\ell).
\]
Changing the order of time integration, the time-weighted contribution is therefore at most
\[
C_{N_2,\varepsilon_2,\delta_2}\delta_{\rm foc}
\left(\int_0^\infty e^{-\lambda_{\rm loc}\tau}(1+\tau)^{\sigma+1}\dd\tau\right)
\sup_{0\leq s\leq T}(1+s)^\sigma\|h(s)\|_{L^\infty}.
\]
With $\mathcal K_\eta$ and $K_{a,N_2}$ fixed, choose $\delta_{\rm foc}$ so that the coefficient of the supremum is at most $\eta/2$. Together with Step~2, this gives the term with coefficient $\eta$ in \eqref{eq:retainedkernelbound}.

On the complement $|\sin(s-\ell)|\geq\delta_{\rm foc}$, change variables from $u$ to $y=Y_\ell$. By energy conservation, we have
$|Y_\ell|^2+|W_\ell|^2=|x_s|^2+|u|^2\leq2N_1^2$, so the image is contained in
$|y|^2+|u'|^2\leq E_\eta:=2N_1^2+N_2^2$.
Using \eqref{eq:rotatingjacobian} and substituting $h=(2\pi)^{-3/2}e^{(2a-1)\mathcal E/4}g$ from \eqref{eq:threevariables}, we obtain by Cauchy--Schwarz
\[
\begin{aligned}
&\int_{|u|\leq N_1}\int_{|u'|\leq N_2}|h(\ell,Y_\ell,u')|\dd u'\dd u\\
&\quad\leq\frac1{(1-r^2)\delta_{\rm foc}^3}
\int_{|y|^2+|u'|^2\leq E_\eta}|h(\ell,y,u')|\dd y\dd u'\\
&\quad\leq\frac{(2\pi)^{-3/2}}{(1-r^2)\delta_{\rm foc}^3}
\left(\int_{\{\mathcal E\leq E_\eta\}}e^{(2a-1)\mathcal E/2}\dd y\dd u'\right)^{1/2}
\|\mathbf1_{\{\mathcal E\leq E_\eta\}}g(\ell)\|_{L^2}\\
&\quad\leq C_\eta\|\mathbf1_{\{\mathcal E\leq E_\eta\}}g(\ell)\|_{L^2}.
\end{aligned}
\]
Here $\mathcal E=|y|^2+|u'|^2$. The square root of the integral in the second inequality is at most $e^{(2a-1)E_\eta/4}|\{\mathcal E\leq E_\eta\}|^{1/2}<\infty$.
Inserting this estimate into \eqref{eq:doublecollision} and integrating in $s$ bounds the contribution from $|\sin(s-\ell)|\geq\delta_{\rm foc}$ by
\[
C_\eta\int_0^t(t-\ell)e^{-\lambda_{\rm loc}(t-\ell)}
\|\mathbf1_{\{\mathcal E\leq E_\eta\}}g(\ell)\|_{L^2}\dd\ell.
\]
Finally, applying Cauchy--Schwarz in time, we obtain, for $t\leq T$,
\[
\begin{aligned}
&(1+t)^\sigma\int_0^t(t-\ell)e^{-\lambda_{\rm loc}(t-\ell)}
\|\mathbf1_{\{\mathcal E\leq E_\eta\}}g(\ell)\|_{L^2}\dd\ell\\
&\quad\leq
\left(\int_0^\infty\tau^2e^{-2\lambda_{\rm loc}\tau}(1+\tau)^{2\sigma}\dd\tau\right)^{1/2}
\left(\int_0^T(1+\ell)^{2\sigma}\|\mathbf1_{\{\mathcal E\leq E_\eta\}}g(\ell)\|_{L^2}^2\dd\ell\right)^{1/2}\\
&\quad \leq C\left(\int_0^T(1+\ell)^{2\sigma}\|\mathbf1_{\{\mathcal E\leq E_\eta\}}g(\ell)\|_{L^2}^2\dd\ell\right)^{1/2}.
\end{aligned}
\]
Here we used $(1+t)^\sigma(1+\ell)^{-\sigma}\leq(1+t-\ell)^\sigma$ for $0\leq\ell\leq t$. Taking the phase-space and time-weighted suprema in \eqref{eq:doublecollision}, we conclude \eqref{eq:retainedkernelbound}.
\end{proof}

It remains to combine the small remainder with the localized estimate.
\begin{proof}[Proof of Lemma~\ref{lem:timeintegralterm}]
Replace $\eta$ by $\eta/2$ in Lemmas~\ref{lem:smallkernelremainder} and~\ref{lem:retainedkernelterm}. Combining the resulting estimates in \eqref{eq:duhamelthreesplit} proves \eqref{eq:timeintegralbound}.
\end{proof}

\subsection{Local energy with a small remainder}\label{subsec:localenergyclosure}

By Lemmas~\ref{lem:firstduhamelterm} and~\ref{lem:timeintegralterm}, only the local energy integral in \eqref{eq:timeintegralbound} remains to be controlled. We do so using the averaged dissipation from Lemma~\ref{lem:fullobservation}.

\begin{lem}\label{lem:localenergyclosure}
Let $f$ be the linear solution above with $f_0\in X_{a,r}^0$, and let $g=f/\sqrt{\mathcal M}$ and $h=w_af$ as in \eqref{eq:proofvariables}. For every $R\geq0$ and $\delta>0$, there exists $C_{\delta,R}$, independent of the integer $J\geq1$, such that
\begin{equation}\label{eq:localenergybound}
\begin{aligned}
&\int_0^{2\pi J}(1+s)^{2\sigma}\|\mathbf1_{\{\mathcal E\leq R\}}g(s)\|_{L^2}^2\,\dd s\\
&\quad\leq C_{\delta,R}\|g_0\|_{L^2}^2
+\delta \sup_{0\leq s\leq 2\pi J}(1+s)^{2\sigma}\|h(s)\|_{L^\infty}^2.
\end{aligned}
\end{equation}
\end{lem}

\begin{proof}
Fix $R\geq0$ and $\delta>0$. Since $a>1/2$, we have from the relation between $g$ and $h$
\[
\|g_0\|_{L^2}^2\leq(2\pi)^3\|f_0\|_{X_a}^2
\int_{\R^6}e^{-(a-1/2)\mathcal E}\dd x\dd v
\leq C_a\|f_0\|_{X_a}^2.
\]
By the thirteen moment conditions, we have $g\perp\mathscr N_r$ and can apply Lemma~\ref{lem:fullobservation}.

\emph{(a) Reduction to weighted energy.}
Set
\[
e_n=\|g(2\pi n)\|_{L^2}^2,\qquad d_n=e_n-e_{n+1}.
\]
The energy identity \eqref{eq:naturalenergyidentity} gives $d_n\geq0$ and $e_n\leq e_0$. Applying Lemma~\ref{lem:fullobservation} over each period, we obtain
\begin{equation}\label{eq:discreteobservation}
d_n\geq c\|\sqrt{\mathfrak{w}_r}\,g(2\pi n)\|_{L^2}^2,\qquad
\int_{2\pi n}^{2\pi(n+1)}\|\sqrt{\mathfrak{w}_r}\,g(s)\|_{L^2}^2\dd s\leq Cd_n.
\end{equation}
On $\mathcal E\leq R$, we have by \eqref{eq:omegalower}
$\mathfrak{w}_r\geq c e^{-(1+r)R/4}(1+R)^{-(1-\gamma)/2}>0$.
Splitting time into periods and using \eqref{eq:discreteobservation}, we therefore have
\[
\begin{aligned}
	&\int_0^{2\pi J}(1+s)^{2\sigma}\|\mathbf1_{\{\mathcal E\leq R\}}g(s)\|_{L^2}^2\dd s\\
	&\quad\leq C_R\sum_{n=0}^{J-1}(1+n)^{2\sigma}d_n.
\end{aligned}
\]
Summing by parts, we get
\[
\begin{aligned}
\sum_{n=0}^{J-1}(1+n)^{2\sigma}d_n
&=e_0+\sum_{n=1}^{J-1}\bigl((1+n)^{2\sigma}-n^{2\sigma}\bigr)e_n
-J^{2\sigma}e_J.
\end{aligned}
\]
Since $(1+n)^{2\sigma}-n^{2\sigma}\leq C_\sigma(1+n)^{2\sigma-1}$ and $e_J\geq0$, we obtain
\begin{equation}\label{eq:weightedsum}
\sum_{n=0}^{J-1}(1+n)^{2\sigma}d_n
\leq e_0+C_\sigma\sum_{n=1}^{J-1}(1+n)^{2\sigma-1}e_n.
\end{equation}

\emph{(b) Low- and high-energy estimates.}
For $n\geq1$, choose the threshold
\[
L_n=L_*+\frac{2}{1+r}\log(2+n),\qquad L_*\geq1,
\]
and split $e_n$ over $\{\mathcal E\leq L_n\}$ and $\{\mathcal E>L_n\}$. By \eqref{eq:omegalower} and the first inequality of \eqref{eq:discreteobservation},
\[
\int_{\{\mathcal E\leq L_n\}}|g(2\pi n,z)|^2\dd z
\leq C e^{(1+r)L_n/4}(1+L_n)^{(1-\gamma)/2}d_n.
\]
Consequently,
\[
\begin{aligned}
&(1+n)^{2\sigma-1}\int_{\{\mathcal E\leq L_n\}}|g(2\pi n,z)|^2\dd z\\
&\quad\leq
\left[C e^{(1+r)L_*/4}\frac{(2+n)^{1/2}}{1+n}
(1+L_n)^{(1-\gamma)/2}\right](1+n)^{2\sigma}d_n.
\end{aligned}
\]
For fixed $L_*$, this coefficient tends to zero as $n\to\infty$, because $(1+n)^{-1/2}$ dominates the logarithmic factor.

For the high-energy part, we have by \eqref{eq:threevariables}
$|g|^2=(2\pi)^3e^{-(a-1/2)\mathcal E}|h|^2$.
The Gaussian tail satisfies
\[
\begin{aligned}
\int_{\{\mathcal E>L\}}e^{-(a-1/2)\mathcal E}\dd z
&\leq e^{-(a-1/2)L/2}
\int_{\R^6}e^{-(a-1/2)\mathcal E/2}\dd z\\
&\leq C_a e^{-(a-1/2)L/2}.
\end{aligned}
\]
It follows that, for $1\leq n<J$,
\[
\begin{aligned}
&\int_{\{\mathcal E>L_n\}}|g(2\pi n,z)|^2\dd z\\
&\quad\leq C_a e^{-(a-1/2)L_*/2}(1+n)^{-2\sigma}
(2+n)^{-(a-1/2)/(1+r)}\\
&\qquad\times\sup_{0\leq s\leq2\pi J}(1+s)^{2\sigma}\|h(s)\|_{L^\infty}^2.
\end{aligned}
\]
Because $a>1/2$,
\[
\sum_{n=1}^\infty(1+n)^{-1}(2+n)^{-(a-1/2)/(1+r)}
\leq\frac{1+r}{a-1/2}.
\]
Thus the total high-energy contribution to \eqref{eq:weightedsum}, including $C_\sigma$, is at most
\[
C_{a,r,\sigma}e^{-(a-1/2)L_*/2}
\sup_{0\leq s\leq2\pi J}(1+s)^{2\sigma}\|h(s)\|_{L^\infty}^2.
\]

\emph{(c) Choice of constants and absorption.}
First choose $L_*$ so that
$C_{a,r,\sigma}e^{-(a-1/2)L_*/2}\leq\delta/(2C_R)$.
For the low-energy term in \eqref{eq:weightedsum}, choose $n_*$ so large that
\[
C_\sigma C e^{(1+r)L_*/4}\frac{\sqrt{2+n}}{1+n}
(1+L_n)^{(1-\gamma)/2}\leq\frac12,\qquad n\geq n_*.
\]
Using $e_n\leq e_0$ for $n<n_*$ and combining the two estimates, we obtain
\[
\begin{aligned}
\sum_{n=0}^{J-1}(1+n)^{2\sigma}d_n
&\leq C_{\delta,R}e_0
+\frac12\sum_{n=0}^{J-1}(1+n)^{2\sigma}d_n\\
&\quad+\frac{\delta}{2C_R}
\sup_{0\leq s\leq2\pi J}(1+s)^{2\sigma}\|h(s)\|_{L^\infty}^2.
\end{aligned}
\]
We may now absorb the weighted sum and use part~(a) to conclude \eqref{eq:localenergybound}, enlarging $C_{\delta,R}$ if necessary.
\end{proof}

The preceding bounds now close the linear decay argument for Proposition~\ref{prop:weightedlineardecay} and Theorem~\ref{thm:linear}.
\begin{proof}[Proof of Proposition~\ref{prop:weightedlineardecay} and Theorem~\ref{thm:linear}]
On $[0,2\pi J]$, combine the initial-data estimate of Lemma~\ref{lem:firstduhamelterm} and the integral estimate of Lemma~\ref{lem:timeintegralterm} in \eqref{eq:firstDuhamel}. Using Lemma~\ref{lem:localenergyclosure} with $R=E_\eta$, we then obtain
\begin{equation}\label{eq:twobounds}
\begin{aligned}
&\sup_{0\leq s\leq 2\pi J}(1+s)^\sigma\|h(s)\|_{L^\infty}\\
&\quad\leq C_\eta\|\mathfrak{w}_r^{-\sigma}f_0\|_{X_a}
+\eta \sup_{0\leq s\leq 2\pi J}(1+s)^\sigma\|h(s)\|_{L^\infty}\\
&\qquad+C_\eta \left(\int_0^{2\pi J}(1+s)^{2\sigma}\|\mathbf1_{\{\mathcal E\leq E_\eta\}}g(s)\|_{L^2}^2\,\dd s\right)^{1/2},\\
&\int_0^{2\pi J}(1+s)^{2\sigma}\|\mathbf1_{\{\mathcal E\leq E_\eta\}}g(s)\|_{L^2}^2\,\dd s\\
&\quad\leq C_{\delta,\eta}\|g_0\|_{L^2}^2
+\delta \sup_{0\leq s\leq 2\pi J}(1+s)^{2\sigma}\|h(s)\|_{L^\infty}^2.
\end{aligned}
\end{equation}
To absorb the remainders, choose the small coefficients successively.

First fix $\eta=1/4$ in the first estimate of \eqref{eq:twobounds}. The second estimate then gives
\[
\begin{aligned}
&\left(\int_0^{2\pi J}(1+s)^{2\sigma}\|\mathbf1_{\{\mathcal E\leq E_\eta\}}g(s)\|_{L^2}^2\,\dd s\right)^{1/2}\\
&\quad\leq\sqrt{C_{\delta,\eta}}\,\|g_0\|_{L^2}
+\sqrt\delta\,\sup_{0\leq s\leq 2\pi J}(1+s)^\sigma\|h(s)\|_{L^\infty}.
\end{aligned}
\]
Choose $\delta>0$ so that $C_\eta\sqrt\delta\leq1/4$.  Since $a>1/2$,
\[
\|g_0\|_{L^2}\leq C_a\|f_0\|_{X_a}
\leq C_{a,\sigma}\|\mathfrak{w}_r^{-\sigma}f_0\|_{X_a}.
\]
Combining the two inequalities, we get
\[
\begin{aligned}
&\sup_{0\leq s\leq 2\pi J}(1+s)^\sigma\|h(s)\|_{L^\infty}\\
&\quad\leq C\|\mathfrak{w}_r^{-\sigma}f_0\|_{X_a}
+\frac12 \sup_{0\leq s\leq 2\pi J}(1+s)^\sigma\|h(s)\|_{L^\infty}.
\end{aligned}
\]
The finite-time bound proved after \eqref{eq:firstDuhamel} shows that the supremum on the left is finite for each $J$. Absorbing the last term, we obtain
\[
\sup_{0\leq s\leq 2\pi J}(1+s)^\sigma\|h(s)\|_{L^\infty}\leq2C\|\mathfrak{w}_r^{-\sigma}f_0\|_{X_a}.
\]
All Gaussian kernel estimates are uniform for $a$ in a compact subinterval of $(1/2,1)$, and the energy argument uses only positive lower bounds for $a-1/2$ and $1-a$. The resulting constant is therefore uniform on such subintervals.
Since the constant is independent of $J$, choosing $t\leq2\pi J$ proves \eqref{eq:weightedlineargoal} at every finite time. Replacing $\kappa(\cdot)$ by $\kappa(s+\cdot)$ preserves both coefficient bounds, so the same argument proves \eqref{eq:uniformHsigma} uniformly in the initial time $s$.
\end{proof}

%\begin{rmk}
%The endpoint cases are excluded. The condition $a>1/2$ provides the integrable Gaussian tail in the natural energy formulation; $a<1$ leaves room in the velocity-kernel approximation. The restriction $\sigma<1$ enters the periodic convolution estimate in Lemma~\ref{lem:volterra}.
%\end{rmk}

\section{Nonlinear stability}\label{sec:nonlinearproof}

We combine linear decay with Duhamel's formula for
\[
\pa_t f=T_rf+\kappa(t)\{\rho Lf+Q(f,f)\},\qquad f(0)=f_0.
\]
Here $\kappa$ is measurable with $0<\kappa_-\leq\kappa(t)\leq\kappa_+$. For the physical problem, $\kappa=\kappa_M$ as in \eqref{eq:normalizedtime}. Recall from \eqref{eq:nonlinearparameters}--\eqref{eq:movingparameters} that
\begin{equation}\label{eq:nonlinearparametersrecalled}
\begin{gathered}
\frac12<a<A<1,\qquad \frac12<q<a,\qquad q<\frac{2(A-a-d)}{1+r},\\
0<d<A-a-\frac{1+r}{2}q,\qquad 0<\varsigma<2q-1.
\end{gathered}
\end{equation}
With these parameters, the decreasing Gaussian weight in \eqref{eq:movingweight} is
\begin{equation}\label{eq:movingweightrecalled}
a(t)=a+d(1+t)^{-\varsigma},\qquad
w_{a(t)}(z)=e^{a(t)\mathcal E(z)/2}.
\end{equation}
Fix $q<\beta<a$. For each $t$, we apply Theorem~\ref{thm:linear} in $X_{a(t)}$, keeping $a(t)$ fixed as $s$ varies over $[0,t)$.

\subsection{The two terms in Duhamel's formula}

For $f$ bounded in $X_a$ on each finite time interval, the characteristic mild formulation is equivalent to
\begin{equation}\label{eq:nonlinearDuhamel}
f(t)=\underbrace{\mathcal S_{r,\kappa}(t,0)f_0}_{\text{initial-data term}}
+\underbrace{\int_0^t\mathcal S_{r,\kappa}(t,s)\kappa(s)Q(f(s),f(s))\dd s}_{\text{time-integral term}}.
\end{equation}
This follows from Proposition~\ref{prop:mildequivalence}, parts \textup{(iii)} and \textup{(iv)}. We estimate the two terms separately.

\begin{lem}\label{lem:nonlinearinitialterm}
For $f_0\in X_{A,r}^0$ and $t\geq0$,
\begin{equation}\label{eq:initialdecay}
\|\mathcal S_{r,\kappa}(t,0)f_0\|_{X_{a(t)}}
\leq C_0(1+t)^{-q}\|f_0\|_{X_A}.
\end{equation}
\end{lem}
\begin{proof}
By \eqref{eq:omegalower} and \eqref{eq:nonlinearparametersrecalled}--\eqref{eq:movingweightrecalled}, we have
\[
\mathfrak w_r^{-q}\frac{w_{a(t)}}{w_A}
\leq C(1+\mathcal E)^{q(1-\gamma)/2}
\exp\left[-\left(\frac{A-a-d}{2}-\frac{(1+r)q}{4}\right)\mathcal E\right]
\leq C.
\]
Apply Theorem~\ref{thm:linear} with $\sigma=q$ and index $a(t)$. Its constant is uniform for $a(t)\in[a,a+d]\subset(1/2,1)$, proving \eqref{eq:initialdecay}.
\end{proof}

\begin{lem}\label{lem:propagatedsource}
There is $C_1$ independent of $T$ such that
\begin{equation}\label{eq:nonlinearintegral}
\begin{aligned}
&\sup_{0\leq t\leq T}(1+t)^q
\left\|\int_0^t\mathcal S_{r,\kappa}(t,s)\kappa(s)Q(f(s),f(s))\dd s\right\|_{X_{a(t)}}\\
&\qquad\leq C_1\left(\sup_{0\leq s\leq T}(1+s)^q\|f(s)\|_{X_{a(s)}}\right)^2.
\end{aligned}
\end{equation}
\end{lem}
\begin{proof}
We shall prove
\begin{equation}\label{eq:propagatedsource}
\begin{aligned}
\|\mathcal S_{r,\kappa}(t,s)Q(f(s),f(s))\|_{X_{a(t)}}
\leq C(1+t-s)^{-\beta}
\{1+[a(s)-a(t)]^{-1/2}\}\|f(s)\|_{X_{a(s)}}^2
\end{aligned}
\end{equation}
for $s<t$, and then integrate in time. Indeed, \eqref{eq:omegalower} and \eqref{eq:rotatingminimum} imply
\[
\mathfrak w_r^{-\beta}\leq Ce^{\beta|x|^2/2}(1+\mathcal E)^{\beta(1-\gamma)/2}.
\]
Combining this bound with \eqref{eq:sourceenvelope} at the source index $a(s)$, we obtain
\begin{equation}\label{atas}
\begin{aligned}
&\mathfrak w_r^{-\beta}w_{a(t)}|Q(f(s),f(s))|\\
&\quad\leq C\|f(s)\|_{X_{a(s)}}^2
e^{-[2a(s)-a(t)-\beta]|x|^2/2}
e^{-[a(s)-a(t)]|v|^2/2}
\langle x\rangle^{\beta(1-\gamma)}\langle v\rangle^{\gamma+\beta(1-\gamma)}\\
&\quad\leq C\{1+[a(s)-a(t)]^{-1/2}\}\|f(s)\|_{X_{a(s)}}^2.
\end{aligned}
\end{equation}
The spatial factor is bounded because $2a(s)-a(t)-\beta\geq a-\beta>0$. For the velocity factor we used
\[
\gamma+\beta(1-\gamma)=\beta+(1-\beta)\gamma\leq1,
\qquad -3<\gamma\leq1,\quad\beta<1,
\]
and $\sup_v e^{-\delta|v|^2/2}\langle v\rangle\leq C(1+\delta^{-1/2})$. Since all thirteen moments of $Q(f,f)$ vanish, we apply Theorem~\ref{thm:linear} in $X_{a(t)}$ with $\sigma=\beta$. Together with \eqref{atas}, we obtain
\[
\begin{aligned}
\|\mathcal S_{r,\kappa}(t,s)Q(f(s),f(s))\|_{X_{a(t)}}
&\leq C(1+t-s)^{-\beta}
\|\mathfrak w_r^{-\beta}Q(f(s),f(s))\|_{X_{a(t)}}\\
&\leq C(1+t-s)^{-\beta}
\{1+[a(s)-a(t)]^{-1/2}\}\|f(s)\|_{X_{a(s)}}^2,
\end{aligned}
\]
which proves \eqref{eq:propagatedsource}.

It remains to verify the time convolution
\begin{equation}\label{eq:timeconvolution}
\int_0^t(1+t-s)^{-\beta}
\{1+[a(s)-a(t)]^{-1/2}\}(1+s)^{-2q}\dd s
\leq C(1+t)^{-q}.
\end{equation}
Since
\begin{equation}\label{eq:weightgapidentity}
a(s)-a(t)=d\varsigma\int_s^t(1+\ell)^{-1-\varsigma}\dd\ell,
\end{equation}
we have $a(s)-a(t)\geq c(t-s)$ for $t\leq2$. Hence the integral is bounded on $t\in[0,2]$. If $t\geq2$ and $s\leq t/2$, then
\[
a(s)-a(t)
\geq d\{1-(2/3)^\varsigma\}(1+s)^{-\varsigma}.
\]
The first half of the convolution is consequently bounded by
\[
C(1+t)^{-\beta}\int_0^{t/2}(1+s)^{-2q+\varsigma/2}\dd s
\leq C(1+t)^{-\beta},
\]
since $2q-\varsigma/2>1$. For $s\geq t/2$, \eqref{eq:weightgapidentity} instead gives
$a(s)-a(t)\geq d\varsigma(t-s)(1+t)^{-1-\varsigma}$. Thus the second half is at most
\[
\begin{aligned}
&C(1+t)^{1-\beta-2q}
+C(1+t)^{-2q+(1+\varsigma)/2}
\int_0^{t/2}\tau^{-1/2}(1+\tau)^{-\beta}\dd\tau\\
&\qquad\leq C(1+t)^{1-\beta-2q}+C(1+t)^{-2q+(1+\varsigma)/2}
\leq C(1+t)^{-q}.
\end{aligned}
\]
Here $\beta>q>1/2$ makes the integral uniformly finite, while $\varsigma<2q-1$ gives the last decay bound. This proves \eqref{eq:timeconvolution}. Combining it with \eqref{eq:propagatedsource} and $\kappa\leq\kappa_+$ proves \eqref{eq:nonlinearintegral}.

\end{proof}

We now combine these estimates with local existence and continuation to prove nonlinear stability.
\begin{proof}[Proof of Theorems~\ref{thm:normalizedequivalent} and~\ref{cor:periodic}]
Let $\eps=\|f_0\|_{X_A}$ and take $C_0\geq1$ in Lemma~\ref{lem:nonlinearinitialterm}. Since $a(0)=a+d<A$, Theorem~\ref{thm:localwellposedness} provides a unique maximal characteristic mild solution $G$ on $[0,T_{\max})$ with initial datum $G_0=\mathcal M+f_0$. It is nonnegative and preserves the thirteen moments. Thus $f=G-\mathcal M$ has zero moments and satisfies \eqref{eq:nonlinearDuhamel}. For every $T<T_{\max}$, \eqref{eq:initialdecay} and \eqref{eq:nonlinearintegral} imply
\begin{equation}\label{eq:nonlinearbootstrap}
\sup_{0\leq t\leq T}(1+t)^q\|f(t)\|_{X_{a(t)}}
\leq C_0\eps+C_1\left(\sup_{0\leq t\leq T}(1+t)^q\|f(t)\|_{X_{a(t)}}\right)^2.
\end{equation}
By \eqref{eq:localnormincrement} in Theorem~\ref{thm:localwellposedness}, the running supremum in \eqref{eq:nonlinearbootstrap} is continuous in $T$. If $8C_0C_1\eps<1$, that estimate improves a bound of $2C_0\eps$ to $3C_0\eps/2$. Since $\|f_0\|_{X_{a(0)}}\leq\eps$, a continuity argument proves
\begin{equation}\label{eq:normalizednonlineardecay}
\|f(t)\|_{X_{a(t)}}
\leq2C_0\eps(1+t)^{-q},\qquad 0\leq t<T_{\max}.
\end{equation}
Because $a(t)<1$, we also have
\[
\sup_{0\leq t<T_{\max}}\|G(t)\|_{X_{a(t)}}
\leq(2\pi)^{-3}+2C_0\eps.
\]
The continuation criterion \eqref{eq:continuationcriterion} therefore implies $T_{\max}=\infty$, so \eqref{eq:normalizednonlineardecay} holds for all $t\geq0$. Uniqueness and nonnegativity follow from the local theorem.

For a prescribed $M$, Proposition~\ref{prop:normalization} identifies the moments and the weighted norms, and $1+\tau(t)\sim1+t$. Thus
\[
\|F(t)-M(t)\|_{X_{a(\tau(t))}[M(t)]}
=\|f(\tau(t))\|_{X_{a(\tau(t))}}
\leq C_M\eps(1+t)^{-q}.
\]
This proves \eqref{eq:periodicdecay} and completes the proof of both theorems.
\end{proof}

\section{Local existence, uniqueness, and nonnegativity}\label{sec:wellposedness}

We give the local existence, uniqueness, nonnegativity, and continuation results used in Section~\ref{sec:nonlinearproof}. The small loss of Gaussian weight makes the nonlinear time integral locally Lipschitz even for hard potentials, allowing us to apply the contraction mapping principle.

\begin{thm}[Local well-posedness and continuation]\label{thm:localwellposedness}
Assume \eqref{eq:kernelassumptions}. Fix $r\in[0,1)$, $0<a<a+d<1$ and $\varsigma>0$, with $a(t),w_{a(t)}$ as in \eqref{eq:movingweightrecalled}. Let $\kappa$ be measurable with $0<\kappa_-\leq\kappa(t)\leq\kappa_+$. For $G_0\in X_{a(0)}$, consider
\begin{equation}\label{eq:localCauchyproblem}
\pa_tG=T_rG+\kappa(t)Q(G,G),\qquad G(0)=G_0.
\end{equation}
Then the following assertions hold.

\smallskip
\noindent\textup{(i)} \emph{Local existence.}
There is a characteristic mild solution on some $[0,T_{\rm loc}]$ with
\begin{equation}\label{eq:localsolutionbound}
\sup_{0\leq t\leq T_{\rm loc}}\|G(t)\|_{X_{a(t)}}\leq2\|G_0\|_{X_{a(0)}}.
\end{equation}
More precisely, for every $T_*,R>0$, there exists
$\tau=\tau(T_*,R;r,a,d,\varsigma,\kappa_+,\gamma,b_*,b^*)\in(0,1]$
such that, for every $s_0\in[0,T_*]$ and $G_0\in X_{a(s_0)}$ with $\|G_0\|_{X_{a(s_0)}}\leq R$, the problem with initial condition $G(s_0)=G_0$ admits a solution on $[s_0,s_0+\tau]$ satisfying
\[
\sup_{s_0\leq t\leq s_0+\tau}\|G(t)\|_{X_{a(t)}}
\leq2\|G_0\|_{X_{a(s_0)}}\leq2R.
\]

\smallskip
\noindent\textup{(ii)} \emph{Uniqueness, nonnegativity, and the norm estimate.}
On each finite interval $[0,T]$ of existence, uniqueness holds among characteristic mild solutions with the same initial datum and $\sup_{0\leq t\leq T}\|G(t)\|_{X_{a(t)}}<\infty$. If $G_0\geq0$, then $G(t)\geq0$.
Moreover, for $0\leq s\leq t\leq T$, the perturbation $f=G-\mathcal M$ satisfies
\begin{equation}\label{eq:localnormincrement}
\|f(t)\|_{X_{a(t)}}\leq\|f(s)\|_{X_{a(s)}}
+C_T\bigl((t-s)+\sqrt{t-s}\bigr).
\end{equation}
Here $C_T$ depends only on $T$, the fixed parameters, and $\sup_{0\leq\ell\leq T}\|G(\ell)\|_{X_{a(\ell)}}$.

\smallskip
\noindent\textup{(iii)} \emph{Moment identities.}
For every $p\in\mathscr P_r$,
\begin{equation}\label{eq:localmomentidentities}
\int G(t,z)p(\Phi_{-t}^rz)\dd z=\int G_0(z)p(z)\dd z.
\end{equation}
In particular, the thirteen zero moments of $G-\mathcal M$ are preserved.

\smallskip
\noindent\textup{(iv)} \emph{Continuation.}
The maximal lifespan satisfies
\begin{equation}\label{eq:continuationcriterion}
T_{\max}<\infty\quad\Longrightarrow\quad
\limsup_{t\uparrow T_{\max}}\|G(t)\|_{X_{a(t)}}=\infty.
\end{equation}
\end{thm}

\begin{proof}
\emph{Step 1. Local existence by contraction.}
Fix $T_*>0$. For $0\leq s<t\leq T_*$, we have
\[
a(s)-a(t)\geq d\varsigma(1+T_*)^{-1-\varsigma}(t-s).
\]
By \eqref{eq:sourceenvelope}, invariance of $\mathcal E$, and $a(s)\geq a(t)$, we have
\begin{equation}\label{eq:localgainlossbounds}
\begin{aligned}
\|\mathcal U_r(t-s)Q(G,H)\|_{X_{a(t)}}
&=\|Q(G,H)\|_{X_{a(t)}}\\
&\leq C\left(\sup_v e^{-[a(s)-a(t)]|v|^2/2}\langle v\rangle^\gamma\right)
\|G\|_{X_{a(s)}}\|H\|_{X_{a(s)}}\\
&\leq C_{T_*}\{1+(t-s)^{-1/2}\}
\|G\|_{X_{a(s)}}\|H\|_{X_{a(s)}}.
\end{aligned}
\end{equation}
The last inequality uses $\gamma\leq1$ and the preceding bound on $a(s)-a(t)$. The same estimate holds with $Q^+$ or $Q^-$ in place of $Q$. Fix an initial time $s_0<T_*$ and an initial datum $G_0\in X_{a(s_0)}$. For $0<\tau\leq T_*-s_0$, define
\begin{equation*}
(\mathscr T G)(t)=\mathcal U_r(t-s_0)G_0
+\int_{s_0}^t\mathcal U_r(t-s)\kappa(s)Q(G(s),G(s))\dd s.
\end{equation*}
Set $R_0=\|G_0\|_{X_{a(s_0)}}$ and consider the closed ball of jointly measurable functions
\[
\left\{G:\sup_{s_0\leq t\leq s_0+\tau}\|G(t)\|_{X_{a(t)}}\leq2R_0\right\}.
\]
We identify functions that agree a.e. in $z$ for each $t$. To see that the ball is complete, take a Cauchy sequence and choose a subsequence with summable successive differences in the displayed norm. Its pointwise limit exists a.e. in $z$ for each $t$ and is jointly measurable if set to zero elsewhere. The tail of the series of norms bounds the error uniformly in $t$, proving convergence in the displayed norm.
Since $\Phi^r$ preserves volume, \eqref{eq:localgainlossbounds} and Fubini's theorem show that $\mathscr T G$ is jointly measurable and independent of the representative of $G$ for each $t$.
Since the free flow preserves $\mathcal E$ and $a(t)\leq a(s_0)$, we have
\[
\|\mathcal U_r(t-s_0)G_0\|_{X_{a(t)}}\leq R_0.
\]
Together with \eqref{eq:localgainlossbounds}, this gives
\[
\begin{aligned}
\sup_{s_0\leq t\leq s_0+\tau}\|\mathscr T G(t)\|_{X_{a(t)}}
&\leq R_0+4C_{T_*}\kappa_+R_0^2
\int_0^\tau(1+\ell^{-1/2})\dd\ell\\
&=R_0+4C_{T_*}\kappa_+R_0^2(\tau+2\sqrt\tau).
\end{aligned}
\]
For two functions in this ball, bilinearity gives
\[
Q(G,G)-Q(H,H)=Q(G-H,G)+Q(H,G-H).
\]
Applying \eqref{eq:localgainlossbounds} once more, we obtain
\begin{equation}\label{eq:localcontraction}
\begin{aligned}
&\sup_{s_0\leq t\leq s_0+\tau}\|\mathscr T G(t)-\mathscr T H(t)\|_{X_{a(t)}}\\
&\quad\leq4C_{T_*}\kappa_+R_0(\tau+2\sqrt\tau)
\sup_{s_0\leq t\leq s_0+\tau}\|G(t)-H(t)\|_{X_{a(t)}}.
\end{aligned}
\end{equation}
Choose $\tau$ sufficiently small that
\[
4C_{T_*}\kappa_+R_0(\tau+2\sqrt\tau)\leq\frac12.
\]
Then $\sup_t\|\mathscr T G(t)\|_{X_{a(t)}}\leq3R_0/2\leq2R_0$, so $\mathscr T$ maps the ball into itself. Its contraction factor is at most $1/2$ by \eqref{eq:localcontraction}. The Banach fixed-point theorem gives a unique fixed point $G$ in the ball. For $s_0=0$, we write $G$ along characteristics as
\begin{equation}\label{eq:localcharacteristicidentity}
G(t,z)=G_0(\Phi_{-t}^rz)
+\int_0^t\kappa(s)Q(G(s),G(s))(\Phi_{s-t}^rz)\dd s.
\end{equation}
This is the characteristic formulation of \eqref{eq:localCauchyproblem}, with the bound \eqref{eq:localsolutionbound}. Replacing $T_*$ by $T_*+1$ and $R_0$ by $R$ in the choice of $\tau\leq1$ gives a common lifespan for all $s_0\in[0,T_*]$ and $\|G_0\|_{X_{a(s_0)}}\leq R$. This proves (i); the zero datum gives the zero solution.

\emph{Step 2. Uniqueness, nonnegativity, and the norm estimate.} For two solutions on $[0,T]$, let
\[
R_T=\sup_{t\leq T}(\|G(t)\|_{X_{a(t)}}+\|H(t)\|_{X_{a(t)}}).
\]
Subtracting their characteristic formulas and using \eqref{eq:localgainlossbounds}, we obtain
\[
\|G(t)-H(t)\|_{X_{a(t)}}
\leq C_TR_T\int_0^t\{1+(t-s)^{-1/2}\}
\|G(s)-H(s)\|_{X_{a(s)}}\dd s.
\]
On an interval of length $\tau$ with $C_TR_T(\tau+2\sqrt{\tau})<1$, taking the supremum gives $G=H$ if the solutions agree up to its left endpoint. Iteration proves uniqueness on $[0,T]$.

To prove nonnegativity, we first bound the loss frequency $\nu_G$ in \eqref{eq:gainlossdefinitions} without assuming its sign. The Gaussian bound and the proof of \eqref{eq:averagedfrequencybound}, with $e^{-a|x|^2/2}$ in place of $\rho$, imply
\[
\begin{aligned}
|\nu_G(t,x,v)|&\leq C_a\sup_{s\leq T}\|G(s)\|_{X_{a(s)}}e^{-a|x|^2/2}\langle v\rangle,\\
\sup_z\int_0^T e^{-a|x_s|^2/2}\langle v_s\rangle\dd s&\leq C_{r,a}(1+T).
\end{aligned}
\]
We may therefore apply a scalar integrating factor to \eqref{eq:localcharacteristicidentity} and obtain
\begin{equation}\label{eq:localgainlossmap}
\begin{aligned}
G(t,z)&=D_G(t,0;z)G_0(\Phi_{-t}^rz)
+\int_0^t D_G(t,s;z)\kappa(s)Q^+(G,G)(s,\Phi_{s-t}^rz)\dd s,\\
D_G(t,s;z)&:=\exp\left[-\int_s^t\kappa(\ell)\nu_G(\ell,\Phi_{\ell-t}^rz)\dd\ell\right],
\qquad 0<D_G\leq C_T.
\end{aligned}
\end{equation}
Write $G=G_+-G_-$, where $G_\pm\geq0$. By positivity of the gain kernel, we have
\[
Q^+(G,G)\geq-Q^+(G_+,G_-)-Q^+(G_-,G_+).
\]
If $G_0\geq0$, \eqref{eq:localgainlossmap} and \eqref{eq:localgainlossbounds} therefore imply
\[
\|G_-(t)\|_{X_{a(t)}}
\leq C_T\sup_{s\leq T}\|G(s)\|_{X_{a(s)}}
\int_0^t\{1+(t-s)^{-1/2}\}\|G_-(s)\|_{X_{a(s)}}\dd s.
\]
The same short-interval argument proves $G_-=0$ on $[0,T]$.

To prove \eqref{eq:localnormincrement}, set $f=G-\mathcal M$ and fix $[0,T]$ within the lifespan. Restarting the characteristic formula \eqref{eq:localcharacteristicidentity} at time $s$ and using $\mathcal U_r(t-s)\mathcal M=\mathcal M$, we obtain, for $0\leq s\leq t\leq T$,
\[
\begin{aligned}
G(t)&=\mathcal U_r(t-s)G(s)
+\int_s^t\mathcal U_r(t-\ell)\kappa(\ell)Q(G(\ell),G(\ell))\dd\ell,\\
f(t)&=\mathcal U_r(t-s)f(s)
+\int_s^t\mathcal U_r(t-\ell)\kappa(\ell)Q(G(\ell),G(\ell))\dd\ell.
\end{aligned}
\]
Since the free flow preserves $\mathcal E$ and $a(t)\leq a(s)$, the first term satisfies
\[
\|\mathcal U_r(t-s)f(s)\|_{X_{a(t)}}
=\|f(s)\|_{X_{a(t)}}\leq\|f(s)\|_{X_{a(s)}}.
\]
For the integral term, \eqref{eq:localgainlossbounds} and the local boundedness of $G$ imply
\[
\begin{aligned}
&\left\|\int_s^t\mathcal U_r(t-\ell)\kappa(\ell)Q(G(\ell),G(\ell))\dd\ell\right\|_{X_{a(t)}}\\
&\quad\leq C_T\kappa_+\int_s^t\{1+(t-\ell)^{-1/2}\}\|G(\ell)\|_{X_{a(\ell)}}^2\dd\ell\\
&\quad\leq C_T\kappa_+\left(\sup_{0\leq\ell\leq T}\|G(\ell)\|_{X_{a(\ell)}}\right)^2
\bigl((t-s)+2\sqrt{t-s}\bigr)\\
&\quad\leq C_T\bigl((t-s)+\sqrt{t-s}\bigr).
\end{aligned}
\]
Here the last constant absorbs the finite local bound, and we used
$\int_s^t(t-\ell)^{-1/2}\dd\ell=2\sqrt{t-s}$.
Combining the two estimates proves \eqref{eq:localnormincrement} and completes (ii).

\emph{Step 3. The moments.}
Gaussian decay justifies integration of \eqref{eq:localcharacteristicidentity} against $p(\Phi_{-t}^rz)$. Changing variables, we obtain
\[
\int G(t,z)p(\Phi_{-t}^rz)\dd z
=\int G_0p\dd z+
\int_0^t\kappa(s)\int Q(G(s),G(s))(z)p(\Phi_{-s}^rz)\dd z\dd s.
\]
The last integral vanishes by \eqref{eq:structuralcollisioncancellation}, since $\mathscr P_r$ is invariant under $\mathcal U_r$ and consists of velocity collision invariants at fixed $x$. This proves \eqref{eq:localmomentidentities} and hence (iii).

\emph{Step 4. Continuation.}
Suppose $T_{\max}<\infty$ and $\sup_{t<T_{\max}}\|G(t)\|_{X_{a(t)}}<\infty$. By (i), the solution can be restarted at any $s_0<T_{\max}$ with a common positive lifespan. Taking $s_0$ sufficiently close to $T_{\max}$ therefore extends the solution beyond $T_{\max}$, contradicting maximality. Nonnegativity and the moment identities persist by the preceding steps. This proves \eqref{eq:continuationcriterion} and hence (iv).
\end{proof}

\appendix

\section{Collision estimates}\label{sec:collisionestimates}

In this appendix, we collect the collision identities and Gaussian estimates used above. We use $Q$ from \eqref{eq:collision} and $L,\nu,K$ from \eqref{eq:linearizedcollisionintro}.
Write $f=f(v)$, $f_*=f(v_*)$, $f'=f(v')$, and $f_*'=f(v_*')$, and use the same convention for $g$. All collision integrals below use $v,v_*\in\R^3$ and $\vartheta\in\Sph^2$.
We split $Q(f,g)=Q^+(f,g)-Q^-(f,g)$, where
\begin{equation}\label{eq:gainlossdefinitions}
\begin{aligned}
Q^+(f,g)(v)&=\int Bf_*'g'\dd\vartheta\dd v_*\geq0
\quad(f,g\geq0),\\
Q^-(f,g)(v)&=\nu_f(v)g(v),\qquad
\nu_f(v)=\int Bf_*\dd\vartheta\dd v_*.
\end{aligned}
\end{equation}

\subsection{Gaussian convolution and the collision frequency}

For the standard collision-frequency estimate with $d=1$, see \cite{LY} for $-3<\gamma<0$ and \cite{Guo2010} for $0\leq\gamma\leq1$. The general case follows by scaling $u$ and $v$ by $\sqrt d$.

\begin{lem}\label{lem:gaussianconvolution}
For $d>0$ and $-3<\gamma\leq1$ there are positive constants $c_d,C_d$ such that
\begin{equation}\label{eq:gaussianconvolution}
c_d\lr v^\gamma\leq
\int_{\R^3}|v-u|^\gamma e^{-d|u|^2/2}\dd u
\leq C_d\lr v^\gamma.
\end{equation}
In particular, integrating the angular factor, we obtain
\begin{equation}\label{eq:frequencycomparison}
\begin{aligned}
\nu(v)&=(2\pi)^{-1/2}\left(\int_{-1}^1b_0(s)\dd s\right)
\int_{\R^3}|v-u|^\gamma e^{-|u|^2/2}\dd u
\sim\lr v^\gamma.
\end{aligned}
\end{equation}
\end{lem}

\subsection{Gaussian conjugation of the integral operator}

The first identity in \eqref{eq:conjugatedK} defines $K_a$ for $0<a<1$. In particular, $K_{1/2}=K_0$ by \eqref{eq:naturallinearization}.

\begin{lem}[An explicit weighted formula]\label{lem:weightedK}
For $0<a<1$, we have
\begin{equation}\label{eq:Kaexpanded}
\begin{aligned}
K_au(v)=(2\pi)^{-3/2}\int B\big\{&
e^{-a|v_*|^2/2-(1-a)|v_*'|^2/2}u(v')\\
&+e^{-a|v_*|^2/2-(1-a)|v'|^2/2}u(v_*')\\
&-e^{-a|v_*|^2/2-(1-a)|v|^2/2}u(v_*)\big\}\dd\vartheta\dd v_*.
\end{aligned}
\end{equation}
\end{lem}

\begin{proof}
Applying the Gaussian conjugation in \eqref{eq:conjugatedK} to the first gain term of $K$ in \eqref{eq:linearizedcollisionintro}, we use conservation of energy to obtain
\[
\frac a2|v|^2-\frac12|v_*'|^2-\frac a2|v'|^2
=-\frac a2|v_*|^2-\frac{1-a}{2}|v_*'|^2.
\]
Treating the other two terms similarly proves \eqref{eq:Kaexpanded}.
\end{proof}

\subsection{Kernel bounds and compact velocity approximation}

To apply \cite{LY,Guo2010}, write $e=(v-v_*)/|v-v_*|$ and $\vartheta=e-2(e\cdot\omega)\omega$ in \eqref{eq:collision}. Each hemisphere $\pm e\cdot\omega>0$ maps bijectively onto $\Sph^2\setminus\{e\}$ with $\dd\vartheta=4|e\cdot\omega|\dd\omega$. Dividing by two to account for this double covering, we obtain the angular factor on the full $\omega$-sphere
\[
2|e\cdot\omega|\,b_0\bigl(1-2(e\cdot\omega)^2\bigr)\leq2b^*|e\cdot\omega|\qquad\text{for a.e. }\omega\in\Sph^2.
\]
For $0<\varepsilon_{\rm rel}\leq1$, take $0\leq\chi_{\varepsilon_{\rm rel}}\leq1$ equal to zero on $[0,\varepsilon_{\rm rel}]$ and one on $[2\varepsilon_{\rm rel},\infty)$. Replacing $B$ by $\chi_{\varepsilon_{\rm rel}}(|v-v_*|)B$ gives $K_0^\chi$ with kernel $k_0^\chi=k_{0,2}^\chi-k_{0,1}^\chi$ (gain minus loss). The complementary part uses $(1-\chi_{\varepsilon_{\rm rel}})B$. For soft potentials see \cite[pp.~473--474, equations~(2.2), (2.7)--(2.8)]{LY}. For $-3<\gamma\leq1$, we use the hard-sphere bound in \cite[p.~727, Lemma~3, equation~(44)]{Guo2010}. Since
\[
\chi_{\varepsilon_{\rm rel}}(|v-v_*|)|v-v_*|^\gamma
\leq\varepsilon_{\rm rel}^{\gamma-1}|v-v_*|,\qquad\gamma\leq1,
\]
comparison of the positive gain kernels gives
\begin{equation}\label{eq:carlemankernelinput}
|k_{0,2}^\chi(v,u)|\leq
C_{\varepsilon_{\rm rel}}(|v-u|+|v-u|^{-1})
\exp\left[-\frac18\left(|v-u|^2+
\frac{(|v|^2-|u|^2)^2}{|v-u|^2}\right)\right].
\end{equation}
The loss kernel is explicitly
\begin{equation}\label{eq:cutofflosskernel}
k_{0,1}^\chi(v,u)
=2\pi\left(\int_{-1}^1b_0(s)\dd s\right)
\chi_{\varepsilon_{\rm rel}}(|v-u|)|v-u|^\gamma\sqrt{\mu(v)\mu(u)}.
\end{equation}
We use these formulas to control the kernel and its truncation errors.
\begin{lem}\label{lem:kernelrows}
For $0\leq\theta<1/4$, there are $c_\theta,C_\theta>0$ such that
\begin{equation}\label{eq:smallrelative}
\left|e^{\theta|v|^2}(K_0-K_0^\chi)(e^{-\theta|\cdot|^2}u)(v)\right|
\leq C_\theta\varepsilon_{\rm rel}^{\gamma+3}e^{-c_\theta|v|^2}\|u\|_{L^\infty_v}.
\end{equation}
For fixed $\varepsilon_{\rm rel}$, possibly decreasing $c_\theta$, one also has
\begin{equation}\label{eq:velocityrow}
\int|k_0^\chi(v,u)|e^{\theta(|v|^2-|u|^2)}
e^{c_\theta|v-u|^2}\dd u
\leq C_{\theta,\varepsilon_{\rm rel}}
\begin{cases}
\lr v^{\gamma-2},&-3<\gamma<0,\\
\lr v^{-1},&0\leq\gamma\leq1.
\end{cases}
\end{equation}
Moreover, the cutoff kernel $k_0^\chi$ associated with $\chi_{\varepsilon_{\rm rel}}(|v-v_*|)B$ satisfies, for $|v|,|u|\leq N$ and $v\ne u$,
\[
\bigl|e^{\theta|v|^2}k_0^\chi(v,u)e^{-\theta|u|^2}\bigr|
\leq C_{N,\varepsilon_{\rm rel},\theta}\bigl(|v-u|^{-1}+1\bigr).
\]
In particular, the full integral operator $K_0$ is bounded on $L^2_v$, with
\[
\|K_0\|_{L^2_v\to L^2_v}\leq C.
\]
\end{lem}

\begin{proof}
We first prove \eqref{eq:smallrelative} directly for $-3<\gamma\leq1$. Write $a=1/2+2\theta\in[1/2,1)$. On the support of $1-\chi_{\varepsilon_{\rm rel}}$, we have
\[
|v-v_*|\leq2\varepsilon_{\rm rel}\leq2,
\qquad |v_*|^2\geq\frac{|v|^2}{2}-|v-v_*|^2
\geq\frac{|v|^2}{2}-4.
\]
Each term in \eqref{eq:Kaexpanded} contains $e^{-a|v_*|^2/2}$, and its remaining Gaussian factor is at most one. Hence
\[
\begin{aligned}
&\left|e^{\theta|v|^2}(K_0-K_0^\chi)
(e^{-\theta|\cdot|^2}u)(v)\right|\\
&\quad\leq C_a\|u\|_{L^\infty_v}
\int_{|v-v_*|\leq2\varepsilon_{\rm rel}}
|v-v_*|^\gamma e^{-a|v_*|^2/2}\dd v_*\\
&\quad\leq C_a e^{-a|v|^2/4}\|u\|_{L^\infty_v}
\int_{|v-v_*|\leq2\varepsilon_{\rm rel}}|v-v_*|^\gamma\dd v_*\\
&\quad\leq C_a\varepsilon_{\rm rel}^{\gamma+3}
 e^{-a|v|^2/4}\|u\|_{L^\infty_v},
\end{aligned}
\]
where we used
\[
\int_{|v-v_*|\leq2\varepsilon_{\rm rel}}|v-v_*|^\gamma\dd v_*
=\frac{4\pi(2\varepsilon_{\rm rel})^{\gamma+3}}{\gamma+3}.
\]
This proves \eqref{eq:smallrelative}.

For $-3<\gamma<0$ and $0<\theta<1/4$, set $l=0$, $h\equiv1$ and $q=4\theta$, with velocity exponent $2$ and time exponent $0$, in \cite[p.~474, Lemma~2.2, equation~(2.8)]{LY}. The weight is then $e^{q|v|^2/4}=e^{\theta|v|^2}$, which gives \eqref{eq:velocityrow}. For $\theta=0$ use the same argument without the weight. For $0\leq\gamma\leq1$, the hard-sphere majorant in \eqref{eq:carlemankernelinput} and \cite[p.~727, Lemma~3, equations~(44)--(45)]{Guo2010} give the bound $C_{\theta,\varepsilon_{\rm rel}}\lr v^{-1}$ for the gain term even with the factor $e^{c_\theta|v-u|^2}$ in the integrand, provided $c_\theta>0$ is sufficiently small. By \eqref{eq:cutofflosskernel} and \eqref{eq:gaussianconvolution}, the weighted row integral of $k_{0,1}^\chi$ is bounded by $C_\theta e^{-c_\theta|v|^2}\lr v^\gamma$. This gives \eqref{eq:velocityrow} in both ranges of $\gamma$. The local kernel bound follows directly from \eqref{eq:carlemankernelinput}--\eqref{eq:cutofflosskernel} and $e^{\theta(|v|^2-|u|^2)}\leq e^{\theta N^2}$.

Finally, fix $\varepsilon_{\rm rel}\in(0,1]$ and split $K_0=(K_0-K_0^\chi)+K_0^\chi$. Since both branches of \eqref{eq:velocityrow} are bounded by $C_{\theta,\varepsilon_{\rm rel}}\lr v^{-1}$, we obtain
\[
|K_a\varphi(v)|
\leq\left(C_\theta\varepsilon_{\rm rel}^{\gamma+3}e^{-c_\theta|v|^2}
+C_{\theta,\varepsilon_{\rm rel}}\lr v^{-1}\right)
\|\varphi\|_{L^\infty_v}.
\]
Consequently,
\begin{equation}\label{eq:integraloperatorbounded}
\|K_a\|_{L^\infty_v\to L^\infty_v}\leq C_a,
\qquad 1/2\leq a<1.
\end{equation}
The constants are uniform for $a$ in a compact subinterval of $[1/2,1)$, since $a\geq1/2$ and $1-4\theta=2(1-a)$ stays bounded away from zero.

To prove the $L^2_v$ bound, take $a=1/2$, so that $\theta=0$, and split
\[
\begin{aligned}
\int_{\R^3}|k_0(v,u)|\dd u
&\leq\int_{\R^3}|k_0(v,u)-k_0^\chi(v,u)|\dd u
+\int_{\R^3}|k_0^\chi(v,u)|\dd u.
\end{aligned}
\]
For the first term, we estimate the positive gain and loss contributions separately in \eqref{eq:Kaexpanded}. As in the proof of \eqref{eq:smallrelative}, we obtain
\[
\begin{aligned}
\int_{\R^3}|k_0(v,u)-k_0^\chi(v,u)|\dd u
&\leq C\int_{|v-v_*|\leq2\varepsilon_{\rm rel}}
|v-v_*|^\gamma e^{-|v_*|^2/4}\dd v_*\\
&\leq Ce^{-|v|^2/8}\int_{|z|\leq2\varepsilon_{\rm rel}}|z|^\gamma\dd z\\
&\leq C\varepsilon_{\rm rel}^{\gamma+3}e^{-|v|^2/8}.
\end{aligned}
\]
Here we used $|v_*|^2\geq |v|^2/2-4$ on the integration region and
$\int_{|z|\leq2\varepsilon_{\rm rel}}|z|^\gamma\dd z
=4\pi(2\varepsilon_{\rm rel})^{\gamma+3}/(\gamma+3)$.
For the second term, \eqref{eq:velocityrow} with $\theta=0$ gives
\[
\int_{\R^3}|k_0^\chi(v,u)|\dd u
\leq C_{\varepsilon_{\rm rel}}\lr v^{-1},
\]
since $\lr v^{\gamma-2}\leq\lr v^{-1}$ when $\gamma<0$.
Fixing $\varepsilon_{\rm rel}\in(0,1]$ and combining these bounds, we obtain the row estimate below. The symmetry $k_0(v,u)=k_0(u,v)$ then supplies the column estimate:
\[
\sup_v\int_{\R^3}|k_0(v,u)|\dd u\leq C,
\qquad
\sup_u\int_{\R^3}|k_0(v,u)|\dd v\leq C.
\]
For $\varphi\in C_c^\infty(\R^3)$, Cauchy--Schwarz and Fubini's theorem therefore imply
\[
\begin{aligned}
\|K_0\varphi\|_{L^2_v}^2
&\leq\int_{\R^3}
\left(\int_{\R^3}|k_0(v,u)|\dd u\right)
\left(\int_{\R^3}|k_0(v,u)||\varphi(u)|^2\dd u\right)\dd v\\
&\leq C\int_{\R^3}|\varphi(u)|^2
\left(\int_{\R^3}|k_0(v,u)|\dd v\right)\dd u
\leq C^2\|\varphi\|_{L^2_v}^2.
\end{aligned}
\]
By density, $K_0$ extends to a bounded operator on $L^2_v$.
\end{proof}

These kernel bounds allow the velocity approximations used in Sections~\ref{sec:observation} and~\ref{sec:linearproof}.

\begin{lem}\label{lem:velocitykernels}
Let $K_0$ and $K_a$ be the operators defined in \eqref{eq:naturallinearization} and \eqref{eq:conjugatedK}, respectively. 
For every $\eps>0$, there is a self-adjoint operator $K_{0,N}$ with a bounded kernel supported in $|v|,|u|\leq N$ such that
\begin{equation}\label{eq:velocityL2approx}
\|\nu^{-1/2}(K_0-K_{0,N})\nu^{-1/2}\|_{L^2_v\to L^2_v}\leq\eps.
\end{equation}
For $1/2<a<1$, there is also an integral operator $K_{a,N}$ with a bounded, compactly supported kernel such that
\begin{equation}\label{eq:velocityLinftyapprox}
|(K_a-K_{a,N})\phi(v)|\leq\eps\nu(v)\|\phi\|_{L^\infty_v}.
\end{equation}
More precisely, using $\chi_{\varepsilon_{\rm rel}}$ and $k_0^\chi$ introduced at the beginning of this subsection, choose a velocity radius $N\geq1$ and a diagonal cutoff $0<\delta\leq1$, and define
\begin{equation}\label{eq:truncatedvelocitykernel}
\begin{aligned}
k_{0,N}(v,u)
&=\mathbf 1_{\{|v|\leq N\}}\mathbf 1_{\{|u|\leq N\}}
\mathbf 1_{\{|v-u|\geq\delta\}}\,k_0^\chi(v,u),\\
k_{a,N}(v,u)&=e^{(2a-1)(|v|^2-|u|^2)/4}k_{0,N}(v,u).
\end{aligned}
\end{equation}
The kernel $k_{0,N}$ satisfies
\begin{equation}\label{eq:truncatedvelocitykernelbound}
\|k_{0,N}\|_{L^\infty_{v,u}}\leq C_{\varepsilon_{\rm rel},N}(1+\delta^{-1})<\infty.
\end{equation}
Here $\varepsilon_{\rm rel}$ is the relative-speed cutoff, whereas $\eps$ is the prescribed approximation error. We choose $\varepsilon_{\rm rel}$ first, then $N$, and finally $\delta$, suppressing the two cutoff parameters in $K_{0,N}$ and $K_{a,N}$.

%To obtain the prescribed error $\eps$, choose $\varepsilon_{\rm rel}$ sufficiently small, then $N$ sufficiently large, and finally $\delta$ sufficiently small with $\varepsilon_{\rm rel},N$ fixed. The two approximations may use different cutoff parameters. We suppress $\varepsilon_{\rm rel},\delta$ in the notation $K_{0,N},K_{a,N}$; once the approximation is chosen, these parameters remain fixed. The constant $C_{\varepsilon_{\rm rel},N}$ in \eqref{eq:truncatedvelocitykernelbound} is independent of $\delta$.
\end{lem}

\begin{proof}
We combine the truncation argument in \cite[Section~2]{LevermoreSun2010} with Lemma~\ref{lem:kernelrows}. We divide the proof into three steps. Fix $1/2<a<1$ and write
\[
\theta=\frac{2a-1}{4},\qquad
K_a^\chi\phi=e^{\theta|v|^2}K_0^\chi(e^{-\theta|\cdot|^2}\phi).
\]

\emph{Step 1. Small relative velocities.}
We first control the complementary part $K_a-K_a^\chi$. Its Gaussian decay compensates for division by the collision frequency, so \eqref{eq:smallrelative} and \eqref{eq:frequencycomparison} imply
\[
\begin{aligned}
\|\nu^{-1}(K_a-K_a^\chi)\phi\|_{L^\infty_v}
&\leq C_a\varepsilon_{\rm rel}^{\gamma+3}
\sup_v\frac{e^{-c_a|v|^2}}{\nu(v)}\|\phi\|_{L^\infty_v}\\
&\leq C_a\varepsilon_{\rm rel}^{\gamma+3}\|\phi\|_{L^\infty_v}.
\end{aligned}
\]
To obtain the corresponding $L^2$ estimate, we use the collision form for $(1-\chi_{\varepsilon_{\rm rel}})B$. Denote its frequency and nonnegative linearized operator by $\nu_{\rm sm}$ and $L_{v,\rm sm}$. The restriction $|v-v_*|\leq2\varepsilon_{\rm rel}$ and the upper bound in Lemma~\ref{lem:naturalcollision} imply
\[
\begin{gathered}
K_0-K_0^\chi=\nu_{\rm sm}-L_{v,\rm sm},\qquad
\nu_{\rm sm}(v)\leq C\varepsilon_{\rm rel}^{\gamma+3}e^{-c|v|^2}
\leq C\varepsilon_{\rm rel}^{\gamma+3}\nu(v),\\
0\leq\langle L_{v,\rm sm}g,g\rangle
\leq C\int\nu_{\rm sm}(v)|g(v)|^2\dd v.
\end{gathered}
\]
For the quadratic form of $K_0-K_0^\chi$, we obtain
\[
\begin{aligned}
|\langle(K_0-K_0^\chi)g,g\rangle|
&\leq\int\nu_{\rm sm}|g|^2\dd v+\langle L_{v,\rm sm}g,g\rangle\\
&\leq C\varepsilon_{\rm rel}^{\gamma+3}\|\sqrt\nu g\|_{L^2_v}^2,\\
\|\nu^{-1/2}(K_0-K_0^\chi)\nu^{-1/2}\|_{L^2_v\to L^2_v}
&\leq C\varepsilon_{\rm rel}^{\gamma+3},
\end{aligned}
\]
Here self-adjointness converts the quadratic-form bound into the last operator-norm estimate. Since $\gamma+3>0$, we choose $\varepsilon_{\rm rel}$ sufficiently small that both errors are at most $\eps/3$, and keep this cutoff fixed below.

\emph{Step 2. Large velocities.}
We next restrict both velocity arguments to the ball of radius $N$. Since $\nu(v)\sim\lr v^\gamma$, division by $\nu(v)$ in \eqref{eq:velocityrow} gives $\lr v^{-2}$ for soft potentials and $\lr v^{-1-\gamma}$ for $0\leq\gamma\leq1$. Both are bounded by $\lr v^{-1}$, so we use the common estimate
\[
\frac1{\nu(v)}\int |k_0^\chi(v,u)|
e^{\theta(|v|^2-|u|^2)+c_a|v-u|^2}\dd u
\leq C_{\varepsilon_{\rm rel},a}\lr v^{-1}.
\]
For the $L^2$ estimate, use $\lr u^{-\gamma/2}\leq C\lr v^{-\gamma/2}\lr{v-u}^{|\gamma|/2}$ and $\lr{v-u}^{|\gamma|/2}e^{c|v-u|^2}\leq C_c e^{2c|v-u|^2}$. Choosing $c>0$ so that \eqref{eq:velocityrow} holds with exponent $2c$ at $\theta=0$, we obtain
\[
\begin{aligned}
\int \frac{|k_0^\chi(v,u)|}{\sqrt{\nu(v)\nu(u)}}e^{c|v-u|^2}\dd u
&\leq C\lr v^{-\gamma}
\int |k_0^\chi(v,u)|\lr{v-u}^{|\gamma|/2}e^{c|v-u|^2}\dd u\\
&\leq C_{\varepsilon_{\rm rel}}\lr v^{-\gamma}\nu(v)\lr v^{-1}
\leq C_{\varepsilon_{\rm rel}}\lr v^{-1}.
\end{aligned}
\]
The discarded region has two parts: when $|v|>N/2$, the row decay is sufficient; otherwise, $|u|>N$ forces the two velocities to be separated. More precisely,
\[
\begin{gathered}
1-\mathbf1_{\{|v|\leq N\}}\mathbf1_{\{|u|\leq N\}}
\leq\mathbf1_{\{|v|>N/2\}}
+\mathbf1_{\{|v|\leq N/2,\ |u|>N\}},\\
|v|\leq N/2,\quad |u|>N\quad\Longrightarrow\quad |v-u|>N/2.
\end{gathered}
\]
Using the row bound for $|v|>N/2$ and $e^{-c|v-u|^2}\leq e^{-cN^2/4}$ on the second region, we obtain
\[
\begin{aligned}
&\sup_v\int\bigl(1-\mathbf1_{\{|v|\leq N\}}\mathbf1_{\{|u|\leq N\}}\bigr)
\frac{|k_0^\chi(v,u)|}{\sqrt{\nu(v)\nu(u)}}\dd u\\
&\quad\leq C_{\varepsilon_{\rm rel}}\sup_{|v|>N/2}\lr v^{-1}
+C_{\varepsilon_{\rm rel}} e^{-cN^2/4}\sup_{|v|\leq N/2}\lr v^{-1}\\
&\quad\leq C_{\varepsilon_{\rm rel}}(N^{-1}+e^{-cN^2/4}),
\end{aligned}
\]
Since $k_0^\chi(v,u)=k_0^\chi(u,v)$, the same bound holds for columns. Schur's test therefore controls the normalized $L^2$ truncation error.

The same decomposition applied to the Gaussian-conjugated kernel controls the weighted $L^\infty$ error:
\[
\begin{aligned}
&\sup_v\frac1{\nu(v)}\int
\bigl(1-\mathbf1_{\{|v|\leq N\}}\mathbf1_{\{|u|\leq N\}}\bigr)
|k_0^\chi(v,u)|e^{\theta(|v|^2-|u|^2)}\dd u\\
&\quad\leq C_{\varepsilon_{\rm rel},a}(N^{-1}+e^{-c_aN^2/4}).
\end{aligned}
\]
Both bounds tend to zero as $N\to\infty$ with $\varepsilon_{\rm rel}$ fixed. We choose $N$ so that each bound is at most $\eps/3$ and keep $N$ fixed in the last step.

\emph{Step 3. Truncation near the diagonal.}
It remains to remove the singularity at $v=u$. On the fixed velocity ball, $\inf_{|v|\leq N}\nu(v)>0$ and the Gaussian conjugation is bounded. Hence Lemma~\ref{lem:kernelrows} implies, for $|v|,|u|\leq N$ and $v\ne u$,
\begin{equation*}
\begin{aligned}
\frac{|k_0^\chi(v,u)|}{\sqrt{\nu(v)\nu(u)}}&\leq C_{\varepsilon_{\rm rel},N}\bigl(|v-u|^{-1}+1\bigr),\\
\frac{e^{\theta(|v|^2-|u|^2)}|k_0^\chi(v,u)|}{\nu(v)}
&\leq C_{\varepsilon_{\rm rel},N,a}\bigl(|v-u|^{-1}+1\bigr).
\end{aligned}
\end{equation*}
The singularity $|v-u|^{-1}$ is locally integrable in three dimensions. Thus the rows discarded by the diagonal cutoff satisfy
\[
\begin{aligned}
&\sup_{|v|\leq N}\int_{\substack{|u|\leq N\\|v-u|<\delta}}
\left(\frac{|k_0^\chi(v,u)|}{\sqrt{\nu(v)\nu(u)}}+
\frac{e^{\theta(|v|^2-|u|^2)}|k_0^\chi(v,u)|}{\nu(v)}\right)\dd u\\
&\quad\leq C_{\varepsilon_{\rm rel},N,a}\int_{|z|<\delta}(|z|^{-1}+1)\dd z\\
&\quad=C_{\varepsilon_{\rm rel},N,a}(2\pi\delta^2+4\pi\delta^3/3)
\leq C_{\varepsilon_{\rm rel},N,a}\delta^2.
\end{aligned}
\]
The normalized $L^2$ kernel $k_0^\chi(v,u)/\sqrt{\nu(v)\nu(u)}$ is symmetric, so its column integrals satisfy the same bound. Schur's test gives the $L^2$ estimate. With $\varepsilon_{\rm rel},N$ fixed, choose $0<\delta\leq1$ so that $C_{\varepsilon_{\rm rel},N,a}\delta^2\leq\eps/3$. The three estimates yield
\[
\begin{aligned}
&\|\nu^{-1/2}(K_0-K_{0,N})\nu^{-1/2}\|_{L^2_v\to L^2_v}\\
&\quad\leq C\varepsilon_{\rm rel}^{\gamma+3}
+C_{\varepsilon_{\rm rel}}(N^{-1}+e^{-cN^2/4})
+C_{\varepsilon_{\rm rel},N}\delta^2\leq\eps,\\
&\|\nu^{-1}(K_a-K_{a,N})\phi\|_{L^\infty_v}\\
&\quad\leq\bigl[C_a\varepsilon_{\rm rel}^{\gamma+3}
+C_{\varepsilon_{\rm rel},a}(N^{-1}+e^{-c_aN^2/4})
+C_{\varepsilon_{\rm rel},N,a}\delta^2\bigr]\|\phi\|_{L^\infty_v}\\
&\quad\leq\eps\|\phi\|_{L^\infty_v}.
\end{aligned}
\]
These are \eqref{eq:velocityL2approx} and \eqref{eq:velocityLinftyapprox}.

It remains to check the properties of the kernels in \eqref{eq:truncatedvelocitykernel}. The restriction $|v-u|\geq\delta$ removes their singularity, while bounded velocity support controls the conjugating factors. By \eqref{eq:carlemankernelinput} and \eqref{eq:cutofflosskernel}, we have
\[
\begin{aligned}
|k_{0,N}(v,u)|
&\leq C_{\varepsilon_{\rm rel},N}\mathbf1_{\{|v-u|\geq\delta\}}
\bigl(|v-u|^{-1}+1\bigr)
\leq C_{\varepsilon_{\rm rel},N}(1+\delta^{-1}),\\
e^{\theta(|v|^2-|u|^2)}|k_{0,N}(v,u)|
&\leq e^{\theta N^2}C_{\varepsilon_{\rm rel},N}(1+\delta^{-1}).
\end{aligned}
\]
Both kernels are supported in $|v|,|u|\leq N$. Since the cutoffs are symmetric in the two velocity arguments, we also have
\[
k_{0,N}(v,u)=k_{0,N}(u,v),\qquad K_{0,N}^*=K_{0,N}.
\]
This proves \eqref{eq:truncatedvelocitykernelbound} and completes the proof.
\end{proof}

\subsection{Nonlinear Gaussian estimates}

We next turn to the quadratic collision term. Use the formulas for $w_a,X_a$ in \eqref{eq:Xa} for every $a>0$, and recall $Q^\pm,\nu_f$ from \eqref{eq:gainlossdefinitions} and $\mathcal E=|x|^2+|v|^2$ from Subsection~\ref{subsec:notation}.

\begin{lem}\label{lem:nonlinearGaussian}
Let $a>0$ and $f,g\in X_a$. Then
\begin{equation}\label{eq:sourceenvelope}
w_a(x,v)|Q(f,g)(x,v)|
\leq C_a\|f\|_{X_a}\|g\|_{X_a}e^{-a|x|^2/2}\lr v^\gamma.
\end{equation}
The same bound holds for $|Q^+(f,g)|+|Q^-(f,g)|$. Also
\begin{equation*}
|\nu_f(x,v)|\leq C_a\|f\|_{X_a}e^{-a|x|^2/2}\lr v^\gamma.
\end{equation*}
\end{lem}

\begin{proof}
By conservation of kinetic energy and the definition of $w_a$, we have
\[
\begin{gathered}
|v_*'|^2+|v'|^2=|v_*|^2+|v|^2,\\
\frac{w_a(x,v)}{w_a(x,v_*')w_a(x,v')}
=\frac{w_a(x,v)}{w_a(x,v_*)w_a(x,v)}
=e^{-a|x|^2/2}e^{-a|v_*|^2/2}.
\end{gathered}
\]
Consequently, by \eqref{eq:gainlossdefinitions} and \eqref{eq:gaussianconvolution}, we have
\[
\begin{aligned}
w_a(x,v)\bigl(|Q^+(f,g)(x,v)|+|Q^-(f,g)(x,v)|\bigr)
&\leq w_a(x,v)\int B\bigl(|f_*'g'|+|f_*g|\bigr)\dd\vartheta\dd v_*\\
&\leq2\|f\|_{X_a}\|g\|_{X_a}e^{-a|x|^2/2}
\int B e^{-a|v_*|^2/2}\dd\vartheta\dd v_*\\
&\leq
C_a\|f\|_{X_a}\|g\|_{X_a}e^{-a|x|^2/2}\lr v^\gamma.
\end{aligned}
\]
This proves \eqref{eq:sourceenvelope}, since $|Q|\leq|Q^+|+|Q^-|$. Similarly, applying \eqref{eq:gaussianconvolution} to the loss frequency, we obtain
\begin{align*}
|\nu_f(x,v)|
&\leq\int B|f(x,v_*)|\dd\vartheta\dd v_*\\
&\leq\|f\|_{X_a}e^{-a|x|^2/2}\int B e^{-a|v_*|^2/2}\dd\vartheta\dd v_*\\
&\leq C_a\|f\|_{X_a}e^{-a|x|^2/2}\lr v^\gamma. \qedhere
\end{align*}
\end{proof}

\subsection{Collision covariance under the affine normalization}

Composing velocity translations, orthogonal maps, and dilations, and using bilinearity, we obtain the following identity.

\begin{lem} \cite[Lemma~3.1]{HJL2026}\label{lem:collisioncovariance}
Let $\alpha>0$, let $O$ be orthogonal, and let $u_0\in\R^3$. If
$F(u_0+\alpha Ov)=d_1f(v)$ and $G(u_0+\alpha Ov)=d_2g(v)$, then
\begin{equation*}
Q(F,G)(u_0+\alpha Ov)=d_1d_2\alpha^{\gamma+3}Q(f,g)(v).
\end{equation*}
\end{lem}

\section{Equivalence of the mild formulations}\label{app:mildequivalence}

Here $t$ and $\tau$ denote physical and normalized time, respectively.

\begin{prop}\label{prop:mildequivalence}
Assume \eqref{eq:kernelassumptions}, fix $M\in\mM$ and $T>0$, and let $F,G,f$ be related by
\begin{equation}\label{eq:mildthreefunctions}
G(\tau(t),x,v)
=\frac{F(t,X(t,x),V(t,x,v))}{m\det S_M},
\qquad f(\tau,x,v)=G(\tau,x,v)-\mathcal M(x,v).
\end{equation}
Suppose $f$ is jointly measurable and $\sup_{0\leq\tau\leq\tau(T)}\|f(\tau)\|_{X_a}<\infty$ for some $1/2<a<1$. For corresponding initial data, the following are equivalent, with mild solutions understood as in Definition~\ref{def:mild}.
\begin{enumerate}[(i)]
\item $F$ solves \eqref{eq:physicalproblem} on $[0,T]$.
\item $G$ solves \eqref{eq:generalnormalized} on $[0,\tau(T)]$.
\item $f$ solves $\pa_\tau f=T_rf+\kappa_M(\tau)\{\rho Lf+Q(f,f)\}$ on $[0,\tau(T)]$.
\item $f$ satisfies the Duhamel formula \eqref{eq:nonlinearDuhamel}, with $t=\tau$, $\kappa=\kappa_M$, and $f_0=f(0)$.
\end{enumerate}
On any finite interval in normalized time, \textup{(iii)} and \textup{(iv)} remain equivalent under the same $X_a$ bound if $\kappa_M$ is replaced in both by any measurable $\kappa$ with $0<\kappa_-\leq\kappa\leq\kappa_+$.
\end{prop}

\begin{proof}

We first prove \textup{(i)}$\Longleftrightarrow$\textup{(ii)}. For $Z=(X,V)\in\R^3_X\times\R^3_V$, the physical mild formulation is
\begin{equation}\label{eq:physicalmildappendix}
F(t,Z)=F(s,\Phi_{s-t}^0Z)
+\int_s^t Q(F,F)(\ell,\Phi_{\ell-t}^0Z)\dd\ell,
\qquad 0\leq s\leq t\leq T.
\end{equation}
For $z=(x,v)$ and $(x_\sigma,v_\sigma)=\Phi_\sigma^r z$, \eqref{eq:generalcharacteristics} and \eqref{eq:normalizedtime} give
\begin{equation}\label{eq:mildflowconjugacy}
\bigl(X(\ell,x_{\tau(\ell)-\tau(t)}),
V(\ell,x_{\tau(\ell)-\tau(t)},v_{\tau(\ell)-\tau(t)})\bigr)
=\Phi_{\ell-t}^0\bigl(X(t,x),V(t,x,v)\bigr).
\end{equation}
Moreover, Lemma~\ref{lem:collisioncovariance} gives
\begin{equation}\label{eq:mildcollisioncovariance}
Q(F,F)\bigl(\ell,X(\ell,x),V(\ell,x,v)\bigr)
=(m\det S_M)^2C(\ell)^{-(\gamma+3)/2}
Q(G,G)(\tau(\ell),x,v).
\end{equation}
By \eqref{eq:normalizedtime} and $\det S_M=(\mathfrak a\mathfrak c-\mathfrak b^2)^{3/2}\det\Sr$, we have
\begin{equation}\label{eq:mildcoefficientidentity}
\kappa_M(\tau(\ell))\frac{\dd\tau}{\dd\ell}
=m\det S_M\,C(\ell)^{-(\gamma+3)/2}.
\end{equation}
Taking $Z=(X(t,x),V(t,x,v))$ in \eqref{eq:physicalmildappendix}, we therefore obtain from \eqref{eq:mildthreefunctions} and \eqref{eq:mildflowconjugacy}, \eqref{eq:mildcollisioncovariance}, and \eqref{eq:mildcoefficientidentity}
\begin{equation*}
\begin{aligned}
G(\tau(t),z)-G(\tau(s),\Phi_{\tau(s)-\tau(t)}^rz)
&=\frac{F(t,Z)-F(s,\Phi_{s-t}^0Z)}{m\det S_M}\\
&=\frac1{m\det S_M}\int_s^t Q(F,F)(\ell,\Phi_{\ell-t}^0Z)\dd\ell\\
&=\int_s^t m\det S_M\,C(\ell)^{-(\gamma+3)/2}
Q(G,G)(\tau(\ell),\Phi_{\tau(\ell)-\tau(t)}^rz)\dd\ell\\
&=\int_{\tau(s)}^{\tau(t)}\kappa_M(\theta)
Q(G,G)(\theta,\Phi_{\theta-\tau(t)}^rz)\dd\theta,
\end{aligned}
\end{equation*}
where $\theta=\tau(\ell)$. This is the mild formula for $G$, and the substitutions are reversible.

For \textup{(ii)}$\Longleftrightarrow$\textup{(iii)}, we use $\mathcal M(\Phi_\sigma^rz)=\mathcal M(z)$ and $Q(\mathcal M,\mathcal M)=\rho^2Q(\mu,\mu)=0$ to write
\begin{equation*}
Q(G,G)=Q(\mathcal M+f,\mathcal M+f)
=Q(\mathcal M,f)+Q(f,\mathcal M)+Q(f,f)
=\rho Lf+Q(f,f).
\end{equation*}
Subtracting the transported Gaussian gives, for $0\leq\eta\leq\tau\leq\tau(T)$,
\begin{equation}\label{eq:perturbationmildappendix}
\begin{aligned}
f(\tau,z)-f(\eta,\Phi_{\eta-\tau}^rz)
&=G(\tau,z)-G(\eta,\Phi_{\eta-\tau}^rz)\\
&=\int_\eta^\tau\kappa_M(\theta)Q(G,G)(\theta,\Phi_{\theta-\tau}^rz)\dd\theta\\
&=\int_\eta^\tau\kappa_M(\theta)
[\rho Lf+Q(f,f)](\theta,\Phi_{\theta-\tau}^rz)\dd\theta.
\end{aligned}
\end{equation}
Adding $\mathcal M$ back reverses the calculation.

We prove \textup{(iii)}$\Longleftrightarrow$\textup{(iv)} with $\kappa$ in place of $\kappa_M$ in \eqref{eq:perturbationmildappendix}. Since $L=-\nu+K$ and $\lambda=\rho\nu$, absorbing $-\kappa\lambda f$ into the integrating factor in \eqref{eq:backwarddamping}--\eqref{eq:dampedtransport} gives
\begin{equation}\label{eq:dampedmildappendix}
f(\tau)=\mathcal S^0_{r,\kappa}(\tau,\eta)f(\eta)
+\int_\eta^\tau\mathcal S^0_{r,\kappa}(\tau,\theta)\kappa(\theta)
 [\rho Kf(\theta)+Q(f(\theta),f(\theta))]\dd\theta.
\end{equation}
Conversely, fix $\eta\leq\tau$. Applying \eqref{eq:dampedmildappendix} at $(s,\Phi_{s-\tau}^rz)$ and multiplying by $D_\kappa(\tau,s;z)$ gives, for $\eta\leq s\leq\tau$ and a.e. $z$,
\[
\begin{aligned}
&D_\kappa(\tau,s;z)f(s,\Phi_{s-\tau}^rz)
-D_\kappa(\tau,\eta;z)f(\eta,\Phi_{\eta-\tau}^rz)\\
&\qquad=\int_\eta^sD_\kappa(\tau,\theta;z)\kappa(\theta)
[\rho Kf+Q(f,f)](\theta,\Phi_{\theta-\tau}^rz)\dd\theta.
\end{aligned}
\]
By \eqref{eq:integraloperatorbounded}, \eqref{eq:sourceenvelope} and Fubini's theorem, for a.e. $z$ the right-hand side is absolutely continuous in $s$ and the identity holds for a.e. $s$ and at both endpoints. Using this representative and \eqref{eq:backwarddamping}, we obtain for a.e. $s$
\[
\begin{aligned}
\frac{\dd}{\dd s}D_\kappa(\tau,s;z)
&=\kappa(s)\lambda(\Phi_{s-\tau}^rz)D_\kappa(\tau,s;z),\\
\frac{\dd}{\dd s}f(s,\Phi_{s-\tau}^rz)
&=\kappa(s)[-\lambda f+\rho Kf+Q(f,f)](s,\Phi_{s-\tau}^rz)\\
&=\kappa(s)[\rho Lf+Q(f,f)](s,\Phi_{s-\tau}^rz).
\end{aligned}
\]
Integrating the last identity from $\eta$ to $\tau$ recovers \eqref{eq:perturbationmildappendix}. Therefore, \eqref{eq:perturbationmildappendix} is equivalent to \eqref{eq:dampedmildappendix}.

To pass from \eqref{eq:dampedmildappendix} to the linearized Duhamel formula 
\begin{equation}\label{eq:nonlinearDuhamelappendix}
	f(\tau)=\mathcal S_{r,\kappa}(\tau,\eta)f(\eta)
	+\int_\eta^\tau\mathcal S_{r,\kappa}(\tau,\theta)\kappa(\theta)
	Q(f(\theta),f(\theta))\dd\theta,
\end{equation}
denote its right-hand side by $\widetilde f(\tau)$, keeping the source $Q(f,f)$ fixed. Work in a fixed space $X_b$ with $1/2<b<a$. By \eqref{eq:sourceenvelope},
\[
\|Q(f,f)\|_{X_b}
\leq C_a\left(\sup_v e^{-(a-b)|v|^2/2}\langle v\rangle^\gamma\right)\|f\|_{X_a}^2
\leq C_{a,b}\|f\|_{X_a}^2.
\]
Thus $Q(f,f)$ is bounded in $X_b$ on this interval. The bound for $K_b$ in \eqref{eq:integraloperatorbounded} and $\rho\in L^\infty_x$ imply that $\rho K$ is bounded on $X_b$. Hence the Duhamel series converges and Fubini's theorem applies below. The linear evolution satisfies
\[
\mathcal S_{r,\kappa}(\tau,\eta)
=\mathcal S^0_{r,\kappa}(\tau,\eta)
+\int_\eta^\tau\mathcal S^0_{r,\kappa}(\tau,s)\kappa(s)
\rho K\mathcal S_{r,\kappa}(s,\eta)\dd s.
\]
Substituting this identity into both terms defining $\widetilde f$ and interchanging the integrals over $\eta\leq\theta\leq s\leq\tau$, we obtain
\[
\begin{aligned}
\widetilde f(\tau)
={}&\mathcal S^0_{r,\kappa}(\tau,\eta)f(\eta)
+\int_\eta^\tau\mathcal S^0_{r,\kappa}(\tau,s)\kappa(s)Q(f(s),f(s))\dd s\\
&+\int_\eta^\tau\mathcal S^0_{r,\kappa}(\tau,s)\kappa(s)\rho K
\biggl[\mathcal S_{r,\kappa}(s,\eta)f(\eta)\\
&\hspace{38mm}+\int_\eta^s\mathcal S_{r,\kappa}(s,\theta)\kappa(\theta)
Q(f(\theta),f(\theta))\dd\theta\biggr]\dd s\\
={}&\mathcal S^0_{r,\kappa}(\tau,\eta)f(\eta)
+\int_\eta^\tau\mathcal S^0_{r,\kappa}(\tau,s)\kappa(s)
[\rho K\widetilde f(s)+Q(f(s),f(s))]\dd s.
\end{aligned}
\]
Subtracting this identity from \eqref{eq:dampedmildappendix} cancels the source. Since $0<D_\kappa\leq1$ and $w_b\circ\Phi_{s-\tau}^r=w_b$, \eqref{eq:dampedtransport} and \eqref{eq:integraloperatorbounded} give
\[
\|\mathcal S^0_{r,\kappa}(\tau,s)u\|_{X_b}\leq\|u\|_{X_b},\qquad
\|\rho Ku\|_{X_b}\leq C_b\|u\|_{X_b}.
\]
Thus
\[
\|f(\tau)-\widetilde f(\tau)\|_{X_b}
\leq C_b\kappa_+\int_\eta^\tau\|f(s)-\widetilde f(s)\|_{X_b}\dd s.
\]
Gronwall's inequality gives $f=\widetilde f$, proving 
\eqref{eq:nonlinearDuhamelappendix}. Taking $\eta=0$ in \eqref{eq:nonlinearDuhamelappendix} gives \eqref{eq:nonlinearDuhamel}. 

Conversely, the evolution property and the same calculation with $\widetilde f=f$ recover \eqref{eq:dampedmildappendix} on each subinterval, hence \eqref{eq:perturbationmildappendix} with coefficient $\kappa$. This proves \textup{(iii)}$\Longleftrightarrow$\textup{(iv)} and completes the proof upon taking $\kappa=\kappa_M$.
\end{proof}

\section*{Acknowledgements}
The research of L.-B. He was supported by the National Natural Science
Foundation of China (Grant No.~11771236) and the New Cornerstone
Investigator Program (No.~100001127). Jie Ji was supported by the
Young Scientists Fund (Category C) of the National Natural Science
Foundation of China (Grant No.~12601411), the Jiangsu Funding Program
for Excellent Postdoctoral Talent, and the Basic Research Program of
Jiangsu (Grant No.~BK20251376).

\section*{Declaration of AI use}
The authors obtained the results of this paper through a series of
exchanges with OpenAI's GPT model. GPT's main mathematical contribution
was to suggest the weight $\mathfrak{w}_r^{-\sigma}$ for the initial data
in the linear decay estimate of Theorem~\ref{thm:linear}. 
The authors also used OpenAI Codex (GPT-6.2 Astra) to assist with drafting
and revising mathematical arguments, checking calculations and the
consistency of proofs, and editing the \LaTeX{} source.
The authors take full responsibility for the mathematical results,
proofs, references, and final content of the manuscript.

\end{document}